\documentclass[reqno]{amsart}
\title[Threshold resolvent expansions and dispersive estimates]{Threshold resolvent expansions and dispersive estimates for Two-Dimensional Discrete Schr\"odinger Operators}
\author{Yanhong Chen, Sisi Huang and Xiaohua Yao}

\address{Yanhong Chen, Department of Mathematics, Central China Normal University, Wuhan, 430079, P.R. China}\email{cyh23@mails.ccnu.edu.cn}

\address{Sisi Huang, Department of Mathematics, Central China Normal University, Wuhan, 430079, P.R. China}\email{hss@mails.ccnu.edu.cn}

\address{Xiaohua Yao, Department of Mathematics, Key Laboratory of Nonlinear Analysis and Applications (Ministry of Education), and Hubei Key Laboratory of Mathematical Sciences, Central China Normal University, Wuhan, 430079, P.R. China}\email{yaoxiaohua@ccnu.edu.cn}

\date{\today}
\usepackage{color}
\usepackage{amsmath}
\usepackage{amssymb}
\usepackage[mathscr]{euscript}
\usepackage{mathrsfs}
\usepackage{paralist}
\usepackage{amsthm}
\usepackage{ulem}
\usepackage{bm}
\usepackage{extarrows}
\usepackage{diagbox}
\usepackage{multirow}
\usepackage{makecell}
\usepackage{threeparttable}
\usepackage{tikz}
\usetikzlibrary{patterns}
\usetikzlibrary{arrows.meta, decorations.markings}
\usetikzlibrary{decorations.markings}
\usepackage{caption}
\usepackage{verbatim}
\usepackage{cite}
\usepackage{hyperref}
\hypersetup{pdfauthor={Yanhong Chen, Sisi Huang and Xiaohua Yao},pdftitle={Dispersive Estimates for 2D Lattice Schrödinger Operators}}
\usepackage{esint}
\newtheorem{definition}{Definition}[section]
\newtheorem{theorem}[definition]{Theorem}
\newtheorem{lemma}[definition]{Lemma}
\newtheorem{remark}[definition]{Remark}
\newtheorem{proposition}[definition]{Proposition}

\newtheorem{corollary}[definition]{Corollary}
\newcommand\R{\mathbb{R}}
\newcommand\Z{\mathbb{Z}}
\newcommand\A{\mathbb{A}}

\newcommand\B{\mathbb{B}}

\newcommand\C{\mathbb{C}}

\newcommand\T{\mathbb{T}}

\newcommand\mcaF{\mathcal{F}}
\newcommand\mcaI{\mathcal{I}}
\newcommand\mcaJ{\mathcal{J}}
\newcommand\mcaM{\mathcal{M}}
\newcommand\mcaA{\mathcal{A}}
\newcommand\mcaB{\mathcal{B}}
\newcommand\mcaC{\mathcal{C}}
\newcommand\mcaG{\mathcal{G}}
\newcommand\mcaD{\mathcal{D}}
\newcommand\mcaK{\mathcal{K}}
\newcommand\mcaH{\mathcal{H}}
\newcommand\mcaR{\mathcal{R}}

\newcommand\mcaO{\mathcal{O}}
\newcommand\mcaP{\mathcal{P}}
\newcommand\mcaQ{\mathcal{Q}}
\newcommand\mcaL{\mathcal{L}}
\newcommand\mcaS{\mathcal{S}}
\newcommand\mcaT{\mathcal{T}}
\newcommand\mcaE{\mathcal{E}}
\newcommand\mcaU{\mathcal{U}}

\newcommand{\producthat}[1]{%
  \begingroup
  \setbox0=\hbox{$\textstyle #1$}\edef\hatwidth{\the\wd0}%
  \mathord{\vbox{\offinterlineskip
    \hbox{\tikz[x=\hatwidth,y=1pt]{\draw[line width=.36pt] (0,0)--(.5,2.1)--(1,0);}}%
    \kern.8pt\box0}}%
  \endgroup}

\numberwithin{equation}{section}

\begin{document}

\begin{abstract}
This paper studies the threshold spectral structure and dispersive properties
of the discrete Schr\"odinger operator $H=-\Delta+V$ on $\Z^2$, where
$\Delta$ denotes the discrete Laplacian on $\Z^2$ and $V(n)$ is a
real-valued decaying potential. We first give a complete classification
of threshold states, distinguishing two types of resonance at the elliptic
thresholds $0$ and $8$ and one at the hyperbolic threshold $4$.
We then derive the corresponding resolvent expansions and establish
Jensen--Kato type weighted $\ell^2$ decay estimates even in the presence
of resonances or threshold eigenvalues.
Moreover, if $V$ has finite support and all three thresholds are regular, we prove
that $e^{-itH}P_{ac}(H)$ retains the free $\ell^1\to\ell^\infty$ decay
rate $O(|t|^{-2/3})$.
\end{abstract}
\maketitle

\begingroup
\linespread{1.00}\selectfont
\tableofcontents
\endgroup

\section{Introduction and main results}
\begingroup
\linespread{1.00}\selectfont
\abovedisplayskip=3pt plus 2pt minus 2pt
\belowdisplayskip=3pt plus 2pt minus 2pt
\abovedisplayshortskip=2pt plus 1pt minus 1pt
\belowdisplayshortskip=3pt plus 1pt minus 1pt
\subsection{Introduction}
Let $\Delta$ denote the discrete Laplacian on the lattice $\Z^2$, defined by
\begin{equation}\label{defin of laplacian}
\big(\Delta\phi\big)(n)=\sum\limits_{j=1}^{2}\big(\phi(n+e_j)+\phi(n-e_j)-2\phi(n)\big),\qquad n=(n_1,n_2)
\in\Z^2,
\end{equation}
where $e_1=(1,0)$ and $e_2=(0,1)$.
In this paper, we study the long-time behavior of the evolution $e^{-itH}$
generated by the discrete Schr\"odinger operator $H=-\Delta+V$, where $V(n)$
is a real-valued decaying potential.

Under the discrete Fourier transform $\mcaF$: $\ell^2(\Z^2)\to L^2(\T^2)$, 
\begin{equation}\label{fourier transform}
(\mcaF\phi)(\xi):=(2\pi)^{-1}\sum_{n\in\Z^2}^{}e^{-in\cdot \xi}\phi(n), \qquad \xi=(\xi_1,\xi_2)\in\T^2=(-\pi,\pi]^2,
\end{equation}
the free operator $-\Delta$ is unitarily equivalent to multiplication by the symbol
$$
h(\xi)=4-2\cos\xi_1-2\cos\xi_2.
$$
It follows that the spectrum of $-\Delta$ is purely absolutely continuous and equals to
$[0,8].$ The critical values 0, 4, 8 of $h(\xi)$ are called the {\it thresholds} of $-\Delta$. 
The endpoints $0$ and $8$ are {\it elliptic thresholds},
whereas the interior point $4$ is a {\it hyperbolic threshold}.
\vskip0.1cm
It is well known that for the continuous Schr\"odinger operator
$H_c=-\Delta_{\R^d}+V(x)$, the only spectral threshold is zero.
Near the threshold $0$, the resolvent may develop singularities in the
presence of resonant states or eigenfunctions, and these singularities
directly influence the long-time behavior of the evolution
$e^{-itH_c}P_{ac}(H_c)$. In this respect, Jensen and Kato \cite{JK79} first
established the connection between threshold spectral
properties, resolvent expansions, and time-decay estimates
for $d=3$. Their work was subsequently developed in other dimensions
(see, e.g., \cite{Jen80,Jen84,JN01,Mur82}). The role of threshold
singularities in dispersive estimates and the $L^p$ theory
of wave operators has also been extensively studied
\cite{Mur82,JSS91,GS04,Sch05,ES04,ES06,EG13,
EGG14,GG15,GG17,RS04,Sch07,Yaj06}. More recently,
these ideas have been extended to higher-order
Schr\"odinger operators (see, e.g.,
\cite{FSWY20,CHHZ27} and the references therein).
\vskip0.1cm
Unlike in the continuous setting, discrete Schr\"odinger operators $H_d=-\Delta_{\Z^d}+V(n)$
on $\Z^d$ exhibit multiple spectral thresholds.
The study of threshold spectral properties and their
influence on dispersive behavior has therefore become
an important topic in the analysis of discrete
Schr\"odinger operators.
For $d=1$, the explicit formula for the free resolvent
kernel has facilitated substantial progress in
threshold analysis and dispersive estimates; see,
e.g., \cite{KKK06,CT09,EKT15}.
 In higher dimensions, the analysis becomes more involved. In particular, we recently developed a
Jensen--Kato type theory for three-dimensional
discrete Schr\"odinger operators in \cite{CHY26}.
\vskip0.1cm
The two-dimensional case, however, presents its own
challenges. On the one hand, the free resolvent exhibits
logarithmic singularities, as in the continuous
two-dimensional setting \cite{Mur82,JN01}. On the other
hand, the discrete operator has three distinct
thresholds, namely $0$, $4$, and $8$, with different
elliptic and hyperbolic structures. In particular,
the interior hyperbolic threshold $4$ has no counterpart
in the continuous setting. In this direction, Komech, Kopylova, and Vainberg
\cite{KKV08} established weighted time-decay estimates
for compactly supported potentials in the nonsingular
case:
\begin{equation*}
    \|e^{-itH}P_{ac}(H)\|_{\mcaB(s,-s)}=O(t^{-1}(\ln t)^{-2}), \qquad  t\rightarrow+\infty,
\end{equation*} 
for any $s>3$, where $P_{ac}(H)$ denotes the spectral projection onto the absolutely continuous spectrum of $H$.
A complete analysis of non-regular threshold cases, however, requires further investigation.
\vskip0.1cm
Motivated by this, in this paper, we consider the two-dimensional discrete
Schr\"odinger operator $H=-\Delta+V$, where $V(n)$ is a real-valued decaying potential satisfying 
$$|V(n)|\lesssim \langle n\rangle^{-\beta},\qquad \langle n\rangle=(1+|n|^2)^{1/2},$$ for some $\beta>0$. Our main contributions are threefold.

\begin{itemize}
\item[(1)] \textbf{Complete classification of threshold states.}
We provide a complete classification of the possible threshold states at all three spectral thresholds $0$, $4$, and $8$, including regular points, first- and second-kind
resonances, and eigenvalues at the elliptic thresholds
$0$ and $8$, as well as regular point, resonance,
and eigenvalue at the hyperbolic threshold $4$ (see also Table \ref{tab:threshold-classification} below). 
\item[(2)] \textbf{Resolvent expansions at all thresholds.}
We derive the perturbed resolvent expansions near all three thresholds, covering both regular and non-regular cases under suitable polynomial decay assumptions on $V$ (see Theorem \ref{Main theorem}). 
This extends the results
of \cite{KKV08}, which are restricted to the generic
case with compactly supported potentials. 
\item[(3)] \textbf{Dispersive estimates.}
We establish two types of dispersive estimates for
$e^{-itH}P_{ac}(H)$. The first consists of Jensen--Kato
type weighted $\ell^2$-decay estimates, 
covering non-regular
threshold cases (see Theorem \ref{weighted decay theorem}). The second is an $\ell^1\to\ell^\infty$
dispersive estimate for finitely supported potentials
with all three thresholds regular (see Theorem \ref{pointwise decay theorem}). To the best of our
knowledge, this is the first such result for the
perturbed two-dimensional discrete Schr\"odinger
evolution, with the same $t^{-2/3}$ decay rate as in
the free case \cite{SK05}. 
\end{itemize}

\subsection{Main results}\label{sec of main result}
To state the two decay estimates, we first distinguish the possible
threshold states at the spectral edges $0$ and $8$ and at the
interior threshold $4$.
\begin{definition}\label{defi of resonance of elliptic value}{\rm{\bf (Resonant types at the elliptic thresholds $\lambda=0,8$).}} Let $H=-\Delta+V$, where $V(n)$ is real-valued and $|V(n)|\lesssim \left<n\right>^{-\beta}$ for some $\beta>0$. Then, for $\lambda \in \{0,8\}$, we say that 
\begin{itemize}
\item [{\rm(i)}] $\lambda$ is a first kind resonance of $H$ if $H\phi=\lambda\phi$ has a non-zero solution in $\ell^{\infty}(\Z^2)$ but only the zero solution in $\underset{2<p\leq\infty} {\bigcap}\ell^{p}(\Z^2)$ and
\begin{equation*}
\phi(n)=\begin{cases}
c+\varphi_1(n),&\lambda=0\\
d(-1)^{n_1+n_2}+\varphi_2(n),&\lambda=8
\end{cases},
\qquad c,d\in\C,\quad\varphi_1,\varphi_2\in\underset{2<p\leq\infty} {\bigcap}\ell^{p}(\Z^2).
\end{equation*}
\item [{\rm(ii)}] $\lambda$ is a second kind resonance of $H$ if $H\phi=\lambda\phi$ has a non-zero solution in $\underset{2<p\leq\infty} {\bigcap}\ell^{p}(\Z^2)$ but only the zero solution in $\ell^2(\Z^2)$.
\item [{\rm(iii)}] $\lambda$ is an eigenvalue of $H$ if $H\phi=\lambda\phi$ has a non-zero solution in $\ell^2(\Z^2)$.
\item [{\rm(iv)}] $\lambda$ is a regular point of $H$ if $\lambda$ is neither a resonance nor an eigenvalue of $H$.
\end{itemize}
\end{definition}

\begin{definition}\label{defi of resonance at 4}{\rm{\bf (Resonant types at the hyperbolic threshold $\lambda=4$).}} Let $H=-\Delta+V$, where $V(n)$ is real-valued and $|V(n)|\lesssim \left<n\right>^{-\beta}$ for some $\beta>0$. We say that 
\begin{itemize}
    \item [{\rm(i)}] $4$ is a resonance of $H$ if $H\phi=4\phi$ has a non-zero solution in $\ell^{\infty}(\Z^2)$ but only the zero solution in $\ell^2(\Z^2)$ and
    \begin{equation*}
\phi(n)=c_1(-1)^{n_1}+c_2(-1)^{n_2}+\varphi(n),\qquad c_1,c_2\in\C,\quad \varphi\in\ell^2(\Z^2).
    \end{equation*}
    \item [{\rm(ii)}] $4$ is an eigenvalue of $H$ if $H\phi=4\phi$ has a non-zero solution in $\ell^2(\Z^2)$.
    \item [{\rm(iii)}] $4$ is a regular point of $H$ if $4$ is neither a resonance nor an eigenvalue of $H$.
\end{itemize}
\end{definition} 
\begin{table}[htbp]
    \centering
    \caption{Classification of threshold states at $0$, $4$ and $8$ of $H$.}
    \label{tab:threshold-classification}
    \renewcommand{\arraystretch}{1.2}
    \begin{tabular}{|c|c|c|}
        \hline
        \multicolumn{3}{|c|}{Thresholds} \\
        \hline
        $0$ & $4$ & $8$ \\
        \hline
        Regular point & Regular point & Regular point \\
        \hline
        First-kind resonance
            & \multirow{2}{*}{Resonance}
            & First-kind resonance \\
        \cline{1-1}\cline{3-3}
        Second-kind resonance
            &
            & Second-kind resonance \\
        \hline
        Eigenvalue & Eigenvalue & Eigenvalue \\
        \hline
    \end{tabular}
\end{table}
\begin{remark}\label{remark of definition}
 {\rm When $V=0$, both $0$ and $8$ are first-kind resonances, while $4$ is also a resonance of $H$. Moreover, we note that the classification at the elliptic thresholds 0 and 8 is analogous to that in the two-dimensional Euclidean setting. However, the additional hyperbolic threshold 4 gives rise to a different classification  structure. This distinction is also reflected in the eigenvalue problem. 

In a recent work, Ganguly and Liu \cite{GL26} established sharp decay thresholds for the existence of eigenvalues of discrete Schrödinger operators on $\Z^2$. They showed that the existence of eigenvalues at the spectral edges 0 and 8 depends on the support size of the potential, whereas at the interior critical energy 4, it is governed by the decay exponent $\beta$ of the polynomially decaying potentials above. More precisely, they proved that 0 and 8 cannot be eigenvalues of $H$ if $\operatorname{supp}V$ contains at most two lattice points, whereas 4 is not an eigenvalue provided that $\beta>2$.
}
\end{remark}
Since the decay assumption on $V$ imposed throughout this paper is stronger than $\beta>2$, the above remark rules out $4$ as an eigenvalue of $H$. Thus, all the main results below concern the case where $4$ is not an eigenvalue of $H$.
\vskip0.1cm
Denote by $\mcaB(s,-s)$ the set of all bounded linear operators from $\ell^{2,s}(\Z^2)$ to $\ell^{2,-s}(\Z^2)$, where 
$$\ell^{2,s}(\Z^2):=\big\{\{\phi(n)\}_{n\in\Z^2}:\sum\limits_{n\in\Z^2}\left<n\right>^{2s}|\phi(n)|^2<\infty\big\}.$$
Our first main result gives Jensen--Kato type weighted $\ell^2$
decay estimates for the absolutely continuous part of the solution
to the discrete Schr\"odinger equation
\begin{equation*}
\left\{
\begin{aligned}
&i\partial_t u=(-\Delta+V)u, \\
&u(0, n) = u_0(n),
\end{aligned}
\right. \qquad (t, n) \in {\R} \times {\Z^2}.
\end{equation*}
\par\endgroup
\begin{theorem}\label{weighted decay theorem}{\rm\bf(Weighted-$\ell^2$ decay estimates)}
Let $H=-\Delta+V$, where $V(n)$ is real-valued and $|V(n)|\lesssim \left<n\right>^{-\beta}$ for some $\beta>2$, and let $P_{ac}(H)$ denote the spectral projection onto the absolutely continuous spectrum space of $H$. Then the following statements hold.
\vskip0.1cm
\begin{itemize}
    \item [{\rm (i)}] If each of $0$ and $8$ is either a regular point or a first-kind resonance of $H$, and if $\beta>6$, then for $s>3$,
\begin{equation*}
    \|e^{-itH}P_{ac}(H)\|_{\mcaB(s,-s)}=O(t^{-1}), \qquad t\rightarrow+\infty.
\end{equation*}
In particular, if $0$, $4$ and $8$ are all regular points of $H$, then
\begin{equation*}
    \|e^{-itH}P_{ac}(H)\|_{\mcaB(s,-s)}=O(t^{-1}(\ln t)^{-2}), \qquad t\rightarrow+\infty.
\end{equation*}
    \item [{\rm (ii)}] If at least one of $0$ and $8$ is a second-kind resonance or an eigenvalue of $H$ and $\beta>10$, then for $s>5$,
\begin{equation*}
    \|e^{-itH}P_{ac}(H)\|_{\mcaB(s,-s)}=O((\ln t)^{-1}), \qquad t\rightarrow+\infty.
\end{equation*}
\end{itemize}
\end{theorem}
Our second main result gives an $\ell^1\to\ell^\infty$ estimate
with the same decay rate as the free evolution.
\begin{theorem}\label{pointwise decay theorem}{\rm\bf($\ell^1-\ell^{\infty}$ decay estimates)}
Let $H=-\Delta+V$, where $V(n)$ is a real-valued, finitely supported
potential. Suppose that all three thresholds
$0$, $4$, and $8$ are regular points of $H$. Then
 \begin{equation*}
     \|e^{-itH}P_{ac}(H)\|_{\ell^1(\Z^2)\to\ell^{\infty}(\Z^2)}=O(t^{-2/3}),\qquad t\rightarrow+\infty.
 \end{equation*}
\end{theorem}
\begin{remark}
{\rm 
(1) The weighted $\ell^2$-decay estimate in Theorem~\ref{weighted decay theorem}
extends the result of Komech, Kopylova, and Vainberg
\cite{KKV08}, who established the decay rate 
$$
\|e^{-itH}P_{ac}(H)\|_{\mathcal B(s,-s)}
=O(t^{-1}(\ln t)^{-2}),\qquad  t\to+\infty
$$
for any $s>3$ and finitely supported potentials when all three thresholds
$0$, $4$, and $8$ are regular points of $H$.
Our result recovers the same decay rate in this case and
further extends the weighted $\ell^2$-decay estimates to
non-regular threshold cases and general polynomially
decaying potentials. 
\vskip0.1cm
(2) In the free case $V=0$, it is known that  the $\ell^1\to\ell^\infty$
dispersive estimate on $\Z^2$ exhibits a decay rate
of $t^{-2/3}$, see e.g. \cite{SK05}. Theorem~\ref{pointwise decay theorem}
shows that this decay rate persists for finitely supported
potentials when all three thresholds are regular.
To the best of our knowledge, this is the first
$\ell^1\to\ell^\infty$ dispersive estimate for the
perturbed two-dimensional discrete Schr\"odinger evolution.

}    
\end{remark}
\begin{remark}\label{remark of embedded eigenvalue}
{\rm (Embedded eigenvalue problem) 
It is known that the absence of embedded eigenvalues in the absolutely continuous spectrum is usually required in establishing time-decay estimates.

For discrete Schr\"{o}dinger operators $-\Delta_{\Z^d}+V$, this problem has attracted
considerable attention (see, e.g., \cite{HHNO16,HMK22,HSSS12,IM14,Liu22,LMT25}
and the references therein). For instance, Isozaki and Morioka \cite{IM14} established
the absence of embedded eigenvalues for compactly supported
potentials on $\mathbb Z^d$ for $d\geq2$, while Mandich
\cite[Theorem~1.3]{Man19} obtained the corresponding
one-dimensional result. Liu \cite{Liu22} subsequently extended
this conclusion to super-exponentially decaying perturbations
in arbitrary dimensions $d\geq1$:
$$
|V(n)|\lesssim e^{-|n|^\gamma}
\qquad\text{for some }\gamma>1.
$$
This decay condition was further relaxed in \cite{LMT25} to decay faster than every
exponential:
$$
\limsup_{|n|\to\infty}\frac{\ln|V(n)|}{|n|}<-\gamma
\qquad\text{for every }\gamma>0.
$$
More recently, Ganguly and Liu \cite{GL26} established
sharp decay thresholds for the absence of embedded eigenvalues on $\Z^2$. They proved that
$H$ has no eigenvalues in $(0,4)\cup(4,8)$ provided that
$$
|V(n)|\lesssim\langle n\rangle^{-\beta},
\qquad \beta>1.
$$
Consequently, under the decay assumption of Theorems \ref{weighted decay theorem} and \ref{pointwise decay theorem}, the absence of embedded eigenvalues in $(0,4)\cup(4,8)$
is automatically guaranteed. 
}   
\end{remark}

\subsection{Outline of the proofs}\label{sec:proof-outline}
Set $\mcaI=(0,4)\cup(4,8)$ and let $R_V(\omega)=(H-\omega)^{-1}$ denote the resolvent of $H$.
The proofs of Theorems~\ref{weighted decay theorem} and~\ref{pointwise decay theorem}
both start from Stone's formula
$$
e^{-itH}P_{ac}(H)
=\frac{1}{2\pi i}\int_{\mcaI} e^{-it\lambda}
\big(\mcaR_V^+(\lambda)-\mcaR_V^-(\lambda)\big)\,d\lambda,
$$
where
$$
\mcaR_V^\pm(\lambda):=\lim\limits_{\varepsilon\downarrow0}
R_V(\lambda\pm i\varepsilon),\qquad \lambda\in\mcaI.
$$
By Lemma~\ref{LAP-theorem}(ii) and Remark~\ref{remark of embedded eigenvalue},
these limits exist in the operator norm of $\mcaB(\sigma,-\sigma)$
for every $\sigma>1/2$.

The boundary values $\mcaR_V^\pm(\lambda)$ may become singular
as $\lambda$ approaches $0$, $4$ or $8$.
To isolate the contribution of each threshold, fix $\delta>0$ sufficiently small
and choose a smooth partition of unity $\xi_1+\xi_2+\xi_3=1$ on $[0,4]$ such that
$$
\operatorname{supp}\xi_1\subseteq[0,2\delta),\qquad
\operatorname{supp}\xi_2\subseteq[\delta,4-\delta],\qquad
\operatorname{supp}\xi_3\subseteq(4-2\delta,4].
$$
Write $\mcaR_V:=\mcaR_V^+-\mcaR_V^-$. On $[4(k-1),4k]$, $k=1,2$,
we insert this partition with $u=4k-\lambda$.
Replacing $u$ by $4-u$ in the terms involving $\xi_3$ gives
\begin{equation}\label{eq:outline-decomp}
e^{-itH}P_{ac}(H)
=\frac{1}{2\pi i}\Bigl(\mcaG(t)+\sum_{j=0}^2\mcaD_j(t)\Bigr),
\end{equation}
where $\xi_1^+(u):=\xi_3(4-u)$, $\xi_1^-(u):=\xi_1(u)$, and
$$
\begin{aligned}
\mcaG(t)&=\sum_{k=1}^2\int_0^4 e^{-it(4k-u)}
\xi_2(u)\mcaR_V(4k-u)\,du,\\
\mcaD_0(t)&=\int_0^4 e^{-itu}\xi_1^+(u)\mcaR_V(u)\,du,\qquad
\mcaD_2(t)=\int_0^4 e^{-it(8-u)}\xi_1^-(u)\mcaR_V(8-u)\,du,\\
\mcaD_1(t)&=\sum_{\pm}\int_0^4 e^{-it(4\pm u)}\xi_1^\pm(u)
\mcaR_V(4\pm u)\,du.
\end{aligned}
$$
Thus, $\mcaG(t)$ accounts for energies away from the thresholds and
$\mcaD_j(t)$ for energies near $4j$, $j=0,1,2$.
To prove the desired decay estimates, it suffices to bound
$\mcaG(t)$ and each $\mcaD_j(t)$ separately.

Although the two decay estimates are based on the same spectral
representation, they require different information about the resolvent.
For the weighted $\ell^2$ estimates, we need the threshold expansions
of $R_V(\omega)$ in weighted operator norms. The $\ell^1\to\ell^\infty$
estimate, however, requires a more detailed analysis of the spatial
dependence of the resolvent kernel.

\subsubsection{\bf The asymptotic analysis of \texorpdfstring{$R_V$}{RV} at thresholds}\label{outline:thresholds}
\begingroup
\abovedisplayskip=7pt plus 3pt minus 2pt
\belowdisplayskip=7pt plus 3pt minus 2pt
\abovedisplayshortskip=4pt plus 2pt minus 1pt
\belowdisplayshortskip=6pt plus 2pt minus 1pt
To analyze the behavior of $R_V(\omega)$ near the thresholds
$\omega=0,4,8$,
we write $V=vUv$, where $v(n)=|V(n)|^{1/2}$ and
$U(n)=\operatorname{sgn}V(n)$, i.e. $U(n)=1$ if $V(n)\geq0$, and $U(n)=-1$ if $V(n)<0$.
Let $R_0(\omega)=(-\Delta-\omega)^{-1}$ denote the free resolvent and set
$$
M(\omega):=U+vR_0(\omega)v.
$$
Using the symmetric resolvent identity for $\operatorname{Im}\omega\neq0$, we obtain
$$
R_V(\omega)=R_0(\omega)-R_0(\omega)vM^{-1}(\omega)vR_0(\omega).
$$
Since Komech, Kopylova and Vainberg \cite{KKV08} established the threshold
expansions of $R_0(\omega)$ in $\mcaB(\sigma,-\sigma)$
(see Lemma~\ref{free resolvent expan at 0}), it thus reduces the threshold analysis
of $R_V(\omega)$ to that of $M^{-1}(\omega)$.
Moreover, the unitary operator $(\mcaU f)(n)=(-1)^{n_1+n_2}f(n)$ gives
$$
R_0(8-\omega)=-\mcaU R_0(\omega)\mcaU.
$$
Hence, we only need to consider the thresholds $0$ and $4$,
since the analysis at $8$ is analogous to that at $0$.
\par\endgroup

Such inversion problems can be traced back to the classical work of
Jensen and Kato \cite{JK79} on the continuous Schr\"odinger operator
$H_c=-\Delta_{\R^d}+V(x)$ for $d=3$. Jensen and Nenciu
\cite{JN01,JN04} subsequently developed a systematic method for
solving these problems by successive reductions. This method has
since been widely used \cite{EG13,EGG14,ES04}.
An essential ingredient in this approach is detailed information on
the asymptotic expansions of the free resolvent kernel near the thresholds.

For the discrete Schr\"odinger operator $H_d=-\Delta_{\Z^d}+V(n)$,
the analysis involves $d+1$ thresholds, $0,4,\ldots,4d$, whereas
$H_c$ has only one threshold at zero. More importantly, for $d\geq2$
the required kernel expansions are harder to obtain on $\Z^d$ than
on $\R^d$. The difference is already apparent in the Fourier symbols
of the two Laplacians. In the Euclidean case, the rotational
invariance of $|\xi|^2$ reduces the Fourier integral for the free
resolvent kernel to a radial integral involving a Bessel function.
For $d\geq2$, the lattice symbol $2\sum_{j=1}^d(1-\cos\xi_j)$
lacks this symmetry, so the same reduction is unavailable.
The representations obtained by Ito and Jensen \cite{IJ19,IJ21}
in arbitrary dimension $d$ involve hypergeometric functions, making
it difficult to extract the coefficients needed for the inversion.

In our recent work on $\Z^3$ \cite{CHY26}, we refined Kopylova's
analysis \cite{Kop09} to compute the required kernel coefficients
and then applied the Jensen--Nenciu reduction to derive expansions
of the perturbed resolvent at all four thresholds. A similar argument
yields the corresponding coefficients on $\Z^2$. Here, however,
the logarithmic singularities of the free resolvent at all three
thresholds \cite{IJ19,IJ21,KKV08} make the inversion of
$M(\omega)$ more involved than in three dimensions.
The expansions of $M^{-1}(\omega)$ at $0$ and $4$ are given in
Propositions~\ref{propo of inver of M at 0} and~\ref{propo of inverse of M at 4}, respectively.
For more details, see Section~\ref{sec of resol expan}.

\subsubsection{\bf Weighted \texorpdfstring{$\ell^2$}{ℓ²} decay estimates}\label{outline:weighted}
\begingroup
\abovedisplayskip=3pt plus 1pt minus 1pt
\belowdisplayskip=3pt plus 1pt minus 1pt
\abovedisplayshortskip=2pt plus 1pt minus 1pt
\belowdisplayshortskip=3pt plus 1pt minus 1pt
The estimate for $\mcaG(t)$ is straightforward.
By the limiting absorption principle (Lemma~\ref{LAP-theorem}(ii)),
$\mcaR_V^\pm(4k-\cdot)$ is $C^2$ on $\operatorname{supp}\xi_2\subseteq[\delta,4-\delta]$
$(k=1,2)$. Integrating twice by parts gives
\begin{equation}\label{eq:outline-G}
\|\mcaG(t)\|_{\mcaB(s,-s)}=O(t^{-2}),\qquad s>5/2.
\end{equation}
We focus on $\mcaD_0(t)$ and $\mcaD_1(t)$, since the case of $\mcaD_2(t)$ is similar.
Theorem~\ref{Main theorem} and Lemma~\ref{LAP-theorem} give the expansions in
Lemma~\ref{lema of resol expan at 0 and 4}. For the jumps
$\mcaR_V(\lambda)$ and $\mcaR_V(4\pm\lambda)$ as $\lambda\downarrow0$,
see the proof of Proposition~\ref{propo of estimate of G and Dj}.

The estimate for $\mcaD_0(t)$ reduces to bounding
$I_0^+(t)$, $I_1^+(t)$ and $\mcaI_0^+(t)$, where
$$
I_k^\pm(t)=\int_0^{2\delta}e^{\mp it\lambda}\xi_1^\pm(\lambda)
\lambda^{-k}(\ln\lambda)^{-2}\,d\lambda,\quad k=0,1,\qquad
\mcaI_0^\pm(t)=\int_0^{2\delta}e^{\mp it\lambda}\xi_1^\pm(\lambda)\,d\lambda.
$$
The estimate for $\mcaD_1(t)$, in turn, reduces to bounding $I_0^\pm(t)$, $\mcaI_0^\pm(t)$ and the paired integrals
$$
\mcaI_j(t)=\sum_{\pm}\int_0^{2\delta}e^{\mp it\lambda}\xi_1^\pm(\lambda)
(\ln\lambda)^j\,d\lambda,\qquad j=-1,0,1.
$$

The logarithmic singularities of the two-dimensional free resolvent make
these integrals harder to estimate than their three-dimensional
counterparts, whose amplitudes involve only powers of $\lambda$
\cite[Proposition~3.2]{CHY26}. In Lemma~\ref{decay lemma}, we establish
the required decay estimates through a more refined analysis of the
logarithmic weights and the cancellations in the paired integrals.
We thus obtain, as $t\to+\infty$,
\begin{equation}\label{eq:outline-D0}
\|\mcaD_0(t)\|_{\mcaB(s,-s)}=
\begin{cases}
O(t^{-1}(\ln t)^{-2}), & 0\text{ is regular},\\
O(t^{-1}), & 0\text{ is a first-kind resonance},\\
O((\ln t)^{-1}), & 0\text{ is a second-kind resonance or an eigenvalue},
\end{cases}
\end{equation}
with $s>3$ in the first two cases and $s>5$ in the third.
For $s>3$, we also obtain
\begin{equation}\label{eq:outline-D1}
\|\mcaD_1(t)\|_{\mcaB(s,-s)}=
\begin{cases}
O(t^{-1}(\ln t)^{-2}), & 4\text{ is regular},\\
O(t^{-1}), & 4\text{ is a resonance}.
\end{cases}
\end{equation}
Applying \eqref{eq:outline-G}--\eqref{eq:outline-D1} and the analogue of
\eqref{eq:outline-D0} for $\mcaD_2(t)$ to the decomposition
\eqref{eq:outline-decomp} proves Theorem~\ref{weighted decay theorem}.
\par\endgroup

\begin{theorem}\label{Main theorem} {\rm(\textbf{Resolvent expansions})}
{\rm
Let $H=-\Delta+V$, where $V(n)$ is real-valued and $|V(n)|\lesssim \left<n\right>^{-\beta}$ for some $\beta>2$. Let $0<\lambda_0\ll1$. Then the following statements hold.
\vskip0.2cm
\noindent{\rm\textbf{(1) (Elliptic thresholds 0 and 8.)}} 
Let $k\in\{0,2\}$ and $\arg\omega\in(0,2\pi)$.
\begin{itemize}
\item[{\rm(i)}] If $\beta>6$, then for any $s>3$,
the following expansions hold in $\mcaB(s,-s)$
for $0<|\omega|<\lambda_0$:
\begin{equation*}
R_V(4k+(-1)^{\frac{k}{2}}\omega)=
\begin{cases}
\A^{k}_0+\A^k_1f_k(\omega)+O(\omega (\ln\omega)^2),&4k~\text{is a regular point of}~H\\
\A^k_2\ln\omega+\A^k_3+\A^k_4f_k(\omega)+O(\omega (\ln\omega)^3),&4k~\text{is a first kind resonance of}~H
\end{cases}.
\end{equation*}
\vskip0.1cm
\item [{\rm(ii)}] If $\beta>10$, then for any $s>5$,
the following expansions hold in $\mcaB(s,-s)$
for $0<|\omega|<\lambda_0$:
\begin{equation*}
R_V(4k+(-1)^{\frac{k}{2}}\omega)=
\begin{cases}
\frac{\A^k_5}{\omega\ln\omega}+O(\omega^{-1}(\ln\omega)^{-2}),&4k~\text{is a second kind resonance of}~H\\
(-1)^{\frac{k}{2}+1}\frac{\mcaP_{4k}}{\omega}+\frac{\A^k_6}{\omega\ln\omega}+O(\omega^{-1}(\ln\omega)^{-2}),&4k~\text{is an eigenvalue of}~H
\end{cases}.
\end{equation*}
\end{itemize}
Here $f_k(\omega)=(a_k\ln\omega+b_k)^{-1}$ with $a_k,b_k\in\C$. The operators $\A^k_j$ are independent of $\omega$, and
$\mcaP_{4k}$ denotes the orthogonal projection onto the eigenspace
of $H$ corresponding to the eigenvalue $4k$.
\vskip0.2cm
\noindent{\rm\textbf{(2) (Hyperbolic threshold 4.)}} For $\pm\operatorname{Im}\omega>0$, we use the notation
\[
R_V^\pm(4+\omega):=R_V(4+\omega).
\]
If $\beta>6$, then for any $s>3$,
the following expansions hold in $\mcaB(s,-s)$
for
$0<|\omega|<\lambda_0$, $\arg\omega\in(-\pi,\pi)$,
and $\pm\operatorname{Im}\omega>0$:
\begin{equation*}
    R^\pm_V(4+\omega)=\begin{cases}
\B^\pm_0+\B^\pm_1(\ln\omega)^{-1}+O((\ln\omega)^{-2}),& 4~\text{is a regular point of}~H\\
        \B^\pm_2\ln\omega+\B^\pm_3+\B^\pm_4(\ln\omega)^{-1}+O((\ln\omega)^{-2}),&4~\text{is a resonance of}~H
    \end{cases}.
\end{equation*}
Here the operators $\B^\pm_j$ are independent of $\omega$. 
Moreover, all the above expansions, at both elliptic and hyperbolic thresholds, can be differentiated twice in the same sense. 
}
\end{theorem}

At $0$ and $4$, we insert the expansions of $R_0$ (Lemma~\ref{free resolvent expan at 0})
and $M^{-1}$ (Propositions~\ref{propo of inver of M at 0} and~\ref{propo of inverse of M at 4})
into the symmetric resolvent identity~\eqref{rela betw RV and inver of Mw}.

\begin{remark}
{\rm We remark that, in the free case $V=0$, the corresponding resolvent expansions were obtained by Komech et al. \cite{KKV08}; see Lemma \ref{free resolvent expan at 0}. They also established these expansions for compactly supported potentials, provided that all three spectral thresholds $0$, $4$, and $8$ are regular points of $H$. In contrast, our results cover both regular and non-regular threshold cases and apply to a more general class of decaying potentials.
}
\end{remark}

\subsubsection{\bf The \texorpdfstring{$\ell^1\to\ell^\infty$}{ℓ¹ to ℓ∞} dispersive estimate}\label{outline:pointwise}
\begingroup
\abovedisplayskip=4pt plus 1pt minus 2pt
\belowdisplayskip=4pt plus 1pt minus 2pt
\abovedisplayshortskip=2pt plus 1pt minus 1pt
\belowdisplayshortskip=3pt plus 1pt minus 1pt
Throughout this subsubsection, we assume that $V$ is real-valued with finite support
$\Lambda:=\operatorname{supp}V$ and that $0$, $4$, and $8$ are regular points of $H$.
We shall prove that
$$
\mcaG(t,n,m)=O(|t|^{-5/6}),\qquad
\mcaD_j(t,n,m)=O(|t|^{-1})\quad(j=0,2),\qquad
\mcaD_1(t,n,m)=O(|t|^{-2/3})
$$
as $|t|\to\infty$, uniformly in $n,m\in\Z^2$. Together with \eqref{eq:outline-decomp},
these estimates imply Theorem~\ref{pointwise decay theorem}.

For the free evolution, these rates arise naturally from the geometry of the dispersion relation $h$.
Indeed, for $\psi\in C_0^\infty(\R)$, Stone's formula gives
$$
\frac{1}{2\pi i}\int_{\mcaI} e^{-it\lambda}\psi(\lambda)
(\mcaR_0^+-\mcaR_0^-)(\lambda,n,m)\,d\lambda
=\frac{1}{(2\pi)^2}\int_{\T^2}e^{i(n-m)\cdot\xi-ith(\xi)}\psi(h(\xi))\,d\xi.
$$
The phase separates as
$$
(n-m)\cdot\xi-th(\xi)
=-4t+\Phi_{n_1-m_1}(\xi_1)+\Phi_{n_2-m_2}(\xi_2),
\qquad \Phi_\ell(u):=\ell u+2t\cos u.
$$
After smooth localization to small rectangles,
we integrate by parts in the iterated integral, once in each variable.
This reduces each local estimate to a product of two bounds for the same
one-dimensional model. For any interval $J\subseteq[-\pi,\pi]$, $c>0$, and $t\ne0$,
van der Corput's lemma gives, uniformly in $\ell\in\Z$,
$$
\left|\int_J e^{i\Phi_\ell(u)}\,du\right|\lesssim_c
\begin{cases}
|t|^{-1/2},& |\cos u|\geq c\ \text{on }J,\\
|t|^{-1/3},& |\sin u|\geq c\ \text{on }J.
\end{cases}
$$
The first bound uses $\Phi_\ell''(u)=-2t\cos u$. Near $u=\pm\pi/2$,
we use $\Phi_\ell'''(u)=2t\sin u$ instead.

Since $h(\xi)=4-2(\cos\xi_1+\cos\xi_2)$, the support of $\psi$ determines
how these bounds combine. If $\psi$ is supported near $0$ or $8$, both
cosines stay away from zero, giving the exponent $1/2+1/2=1$.
More generally, if $4\notin\operatorname{supp}\psi$, at least one cosine
stays away from zero on each rectangle, giving $1/2+1/3=5/6$.
If $4\in\operatorname{supp}\psi$, both cosines can vanish simultaneously
at $(\pm\pi/2,\pm\pi/2)$, giving $1/3+1/3=2/3$.

The main difficulty is to show that, when all three thresholds are regular, the perturbation
terms satisfy the same estimates uniformly in $n,m$. We treat each energy region in turn.
\par\endgroup

\medskip
\begingroup
\abovedisplayskip=4pt plus 1pt minus 2pt
\belowdisplayskip=4pt plus 1pt minus 2pt
\abovedisplayshortskip=2pt plus 1pt minus 1pt
\belowdisplayshortskip=3pt plus 1pt minus 1pt
\noindent\textbf{(1) Away from the thresholds.}
Setting $\lambda=4k-u$ in the $k$-th integral defining $\mcaG(t)$, we obtain
$$
\mcaG(t,n,m)=\int_{\mcaI}e^{-it\lambda}\chi_g(\lambda)
(\mcaR_V^+-\mcaR_V^-)(\lambda,n,m)\,d\lambda,
$$
where $\chi_g\in C_0^\infty([\delta,4-\delta]\cup[4+\delta,8-\delta])$ is the cutoff
used in \eqref{eq:G-spectral}.
Using the resolvent identity
$\mcaR_V^\pm(\lambda)=\mcaR_0^\pm(\lambda)-\mcaR_0^\pm(\lambda)\big(V-V\mcaR_V^\pm(\lambda)V\big)\mcaR_0^\pm(\lambda)$,
we separate the free term from the perturbation terms,
$$
\mcaG(t,n,m)=\big(\mcaG_1+\mcaG_2^--\mcaG_2^+\big)(t,n,m),
$$
where
$$
\begin{aligned}
\mcaG_1(t,n,m)&=\int_{\mcaI}e^{-it\lambda}\chi_g(\lambda)
(\mcaR_0^+-\mcaR_0^-)(\lambda,n,m)\,d\lambda,\\
\mcaG_2^\pm(t,n,m)&=\int_{\mcaI}e^{-it\lambda}\chi_g(\lambda)
\big[\mcaR_0^\pm(\lambda)\big(V-V\mcaR_V^\pm(\lambda)V\big)
\mcaR_0^\pm(\lambda)\big](n,m)\,d\lambda.
\end{aligned}
$$
On $\operatorname{supp}(\chi_g\circ h)$ we have $|h(\xi)-4|\geq\delta$, and hence
$\max\limits_{j=1,2}|\cos\xi_j|\geq\delta/4$. Applying the preceding phase analysis
with $\psi=\chi_g$, we obtain
$$
\mcaG_1(t,n,m)=O(|t|^{-5/6})\qquad\text{uniformly in }n,m.
$$

To estimate $\mcaG_2^\pm$, choose $\eta\in C_0^\infty(\mcaI)$ with
$\eta\equiv1$ on $\operatorname{supp}\chi_g$. Using $\chi_g\eta^2=\chi_g$, the finite support of $V$,
and the convolution formula
$\widehat{f_1f_2f_3}=(2\pi)^{-2}\widehat f_1*\widehat f_2*\widehat f_3$,
we further obtain
$$
\begin{aligned}
\mcaG_2^\pm(t,n,m)
&=\sum\limits_{j,k\in\Lambda}\int_{\mcaI}e^{-it\lambda}
\underbrace{\eta(\lambda)\mcaR_0^\pm(\lambda,n-j)}\,
\underbrace{\big\langle\chi_g(\lambda)(V-V\mcaR_V^\pm(\lambda)V)\delta_k,\delta_j\big\rangle}\,
\underbrace{\eta(\lambda)\mcaR_0^\pm(\lambda,k-m)}\,d\lambda\\
&=\frac{1}{(2\pi)^2}\sum_{j,k\in\Lambda}
\Big(\mcaR_{0,\eta}^\pm(\cdot,n-j)
*\big\langle b_g^\pm(\cdot)\delta_k,\delta_j\big\rangle
*\mcaR_{0,\eta}^\pm(\cdot,k-m)\Big)(t),
\end{aligned}
$$
\endgroup
\begingroup
\abovedisplayskip=5pt plus 1pt minus 2pt
\belowdisplayskip=5pt plus 1pt minus 2pt
\abovedisplayshortskip=2pt plus 1pt minus 1pt
\belowdisplayshortskip=4pt plus 1pt minus 1pt
\begin{samepage}
where
$$
\begin{aligned}
\mcaR_{0,\eta}^\pm(u,n)&:=\widehat{\eta\,\mcaR_0^\pm}(u,n)
=\int_{\mcaI}e^{-iu\lambda}\eta(\lambda)\mcaR_0^\pm(\lambda,n)\,d\lambda,\\
b_g^\pm(u)&:=\int_{\mcaI}e^{-iu\lambda}\chi_g(\lambda)\big(V-V\mcaR_V^\pm(\lambda)V\big)\,d\lambda.
\end{aligned}
$$
We remark that inserting $\eta$ localizes both free resolvent factors away from the thresholds
and ensures that $\mcaR_{0,\eta}^\pm$ satisfies the following pointwise decay and $L^1$ estimates
(see Lemma~\ref{lem:G-localized-free}):
$$
\sup_{n\in\Z^2}|\mcaR_{0,\eta}^\pm(u,n)|
\lesssim_\eta\langle u\rangle^{-\frac56},
\qquad
\sup_{n\in\Z^2}\int_\R|\mcaR_{0,\eta}^\pm(u,n)|\,du
\lesssim_\eta 1.
$$
\end{samepage}
Thus, applying Fourier inversion and Fubini's theorem to each summand,
we rewrite $\mcaG_2^\pm(t,n,m)$ as
$$
\mcaG_2^\pm(t,n,m)=\frac{1}{(2\pi)^2}\sum_{j,k\in\Lambda}\int_{\R^2}
\mcaR_{0,\eta}^\pm(r,n-j)\,
\big\langle b_g^\pm(t-r-s)\delta_k,\delta_j\big\rangle\,
\mcaR_{0,\eta}^\pm(s,k-m)\,dr\,ds.
$$
Since $\Lambda$ is finite, it suffices to show that each summand is $O(|t|^{-5/6})$ uniformly in $n,m$.
To this end, we make two observations.
First, $b_g^\pm$ decays rapidly. Since $V$ has finite support, Lemma~\ref{LAP-theorem}(ii)
and Remark~\ref{remark of embedded eigenvalue} imply that $V\mcaR_V^\pm(\lambda)V$ is smooth on
$\operatorname{supp}\chi_g$. Repeated integration by parts gives
$\|b_g^\pm(u)\|_{\mcaB(\ell^2(\Lambda))}\lesssim_N\langle u\rangle^{-N}$ for every $N\geq1$.
Second, $t=r+s+(t-r-s)$ implies $\max\{|r|,|s|,|t-r-s|\}\geq |t|/3$.

These observations inspire us to split the $(r,s)$-plane into three regions.
In each, we use the $|t|^{-5/6}$ decay of the factor whose time argument is largest
in absolute value and the $L^1$ bounds for the other two.
For instance, when $|r|$ is largest, we use $|\mcaR_{0,\eta}^\pm(r,n-j)|\lesssim_\eta |t|^{-5/6}$
and integrate in $s$ and $u=t-r-s$. The case where $|s|$ is largest is symmetric.
When $|t-r-s|$ is largest, we use the rapid decay of $b_g^\pm$ and the uniform $L^1$ bounds
for both free factors. This gives the desired estimate for each summand.
\par\endgroup

\medskip
\noindent\textbf{(2) Spectral edges.}
We consider only $\mcaD_0(t)$, since the estimate for $\mcaD_2(t)$ follows
by symmetry with $V$ replaced by $-V$. Recall that
$$
\mcaD_0(t)=\int_0^4 e^{-it\lambda}\xi_1^+(\lambda)
(\mcaR_V^+-\mcaR_V^-)(\lambda)\,d\lambda,\qquad
\operatorname{supp}\xi_1^+\subset[0,2\delta).
$$
We first decompose the integral into dyadic intervals $\lambda\asymp2^N$.
Choose $\phi\in C_0^\infty((1/2,2))$ such that
$$
\sum_{N\in\Z}\phi_N(\lambda)=1\quad(\lambda>0),\qquad
\phi_N(\lambda):=\phi(2^{-N}\lambda),\qquad
\operatorname{supp}\phi_N\subset[2^{N-1},2^{N+1}].
$$
Set $\chi_N(\lambda)=\xi_1^+(\lambda)\phi_N(\lambda)$.
Since $\operatorname{supp}\xi_1^+\subset[0,2\delta)$, only indices with $2^N<4\delta$ contribute. Thus,
\begin{equation}\label{eq:outline-zero-dyadic}
\mcaD_0(t)=\sum_{2^N<4\delta}\mcaD_{0,N}(t),\qquad
\mcaD_{0,N}(t):=\int_0^4e^{-it\lambda}\chi_N(\lambda)
(\mcaR_V^+-\mcaR_V^-)(\lambda)\,d\lambda.
\end{equation}
For each fixed $N$, $\operatorname{supp}\chi_N$ stays away from zero.
One may therefore try to estimate $\mcaD_{0,N}(t)$ as we did for
$\mcaG(t)$ by using the symmetric resolvent identity
\begin{equation}\label{eq:outline-symmetric}
\mcaR_V^\pm(\lambda)=\mcaR_0^\pm(\lambda)
-\mcaR_0^\pm(\lambda)v\big(\mcaM^\pm(\lambda)\big)^{-1}v\mcaR_0^\pm(\lambda),
\qquad \mcaM^\pm(\lambda):=U+v\mcaR_0^\pm(\lambda)v.
\end{equation}
The free terms sum to $O(|t|^{-1})$ uniformly in $n,m$ by the preceding phase analysis.
In the perturbation terms, however, the argument for $\mcaG_2^\pm$ requires a uniform
$L^1$ bound in time for each free factor separately. To see why this fails, let
$\vartheta_N(\lambda)=\vartheta(2^{-N}\lambda)$ with
$\vartheta\in C_0^\infty((1/4,4))$ equal to one on $[1/2,2]$.
Fourier inversion at $\lambda=2^N$ gives
$$
\int_\R|\mcaR_{0,\vartheta_N}^\pm(u,0)|\,du
\geq 2\pi|\mcaR_0^\pm(2^N,0,0)|\gtrsim |N|
\qquad(N\to-\infty).
$$
For fixed $n,m$ and $\lambda\asymp2^N$, observe that $\mcaR_0^\pm(\lambda,n,m)$ and $R_0(-2^N,n,m)$
have the same leading term $-(4\pi)^{-1}N\ln2$.
To cancel this term for both signs, set
\mbox{$D_N^\pm(\lambda):=\mcaR_0^\pm(\lambda)-R_0(-2^N)$}.

\begingroup
\abovedisplayskip=4pt plus 1pt minus 2pt
\belowdisplayskip=4pt plus 1pt minus 2pt
\abovedisplayshortskip=2pt plus 1pt minus 1pt
\belowdisplayshortskip=3pt plus 1pt minus 1pt
\begin{samepage}
For small $\delta$, $(-4\delta,0)\subset\rho(H)$. To obtain $D_N^\pm$ in both free factors
without changing the jump, we subtract $R_V(-2^N)$ from each perturbed boundary value.
By \eqref{R0-Rv}--\eqref{rela betw RV and inver of Mw} and the limiting absorption principle,
$$
\mcaR_V^\pm(\lambda)-R_V(-2^N)=(I-R_V(-2^N)V)
\big[D_N^\pm(\lambda)-D_N^\pm(\lambda)v(\mcaM^\pm(\lambda))^{-1}v
D_N^\pm(\lambda)\big](I-VR_V(-2^N)).
$$
\end{samepage}

We substitute the difference of these two identities into \eqref{eq:outline-zero-dyadic}.
Since $\vartheta_N=1$ on $\operatorname{supp}\chi_N$, we have
$\vartheta_N\chi_N=\vartheta_N^2\chi_N=\chi_N$ and can rewrite $\mcaD_{0,N}(t)$ as
$$
\mcaD_{0,N}(t)=(I-R_V(-2^N)V)
\underbrace{\big(\mcaD_{01,N}(t)+\mcaD_{02,N}^-(t)-\mcaD_{02,N}^+(t)\big)}
_{=:\,\widetilde{\mcaD}_{0,N}(t)}
(I-VR_V(-2^N)),
$$
where
$$
\begin{aligned}
\mcaD_{01,N}(t)&:=\int_0^4 e^{-it\lambda}\chi_N(\lambda)\,\vartheta_N(\lambda)
\big(D_N^+(\lambda)-D_N^-(\lambda)\big)\,d\lambda,\\
\mcaD_{02,N}^\pm(t)&:=\int_0^4 e^{-it\lambda}\vartheta_N(\lambda)D_N^\pm(\lambda)\,
\chi_N(\lambda)v(\mcaM^\pm(\lambda))^{-1}v\,\vartheta_N(\lambda)D_N^\pm(\lambda)\,d\lambda.
\end{aligned}
$$

Note that $(I-VR_V(-2^N))\delta_m$ is supported in
$\Lambda_m:=\Lambda\cup\{m\}$. Since $0$ is regular,
Lemma~\ref{lem:zero-columns} gives
$$
\sup_{2^N<4\delta}\sup_{m\in\Z^2}\sum_{k\in\Z^2}
|(I-VR_V(-2^N))(k,m)|<\infty.
$$
Combining this estimate with the adjoint relation $(I-R_V(-2^N)V)^*=I-VR_V(-2^N)$, we obtain
$$
|\mcaD_{0,N}(t,n,m)|\lesssim
\sum_{j\in\Lambda_n}\sum_{k\in\Lambda_m}|\widetilde{\mcaD}_{0,N}(t,j,k)|
\leq\sum_{j\in\Lambda_n}\sum_{k\in\Lambda_m}
\Big(|\mcaD_{01,N}(t,j,k)|+\sum\limits_{\pm}|\mcaD_{02,N}^\pm(t,j,k)|\Big).
$$
The sets $\Lambda_n$ and $\Lambda_m$ are independent of $N$ and each has at most
$|\Lambda|+1$ elements. Thus, we may sum over $N$ at fixed $j,k$.
It suffices to prove that, for $|t|\geq1$,
\begin{equation}\label{eq:outline-zero-sums}
\sup_{j,k\in\Z^2}\sum_{2^N<4\delta}|\mcaD_{01,N}(t,j,k)|\lesssim |t|^{-1},
\qquad
\sup_{j,k\in\Z^2}\sum_{2^N<4\delta}|\mcaD_{02,N}^\pm(t,j,k)|\lesssim |t|^{-1}.
\end{equation}

For each $N$, the same convolution argument as for $\mcaG_2^\pm$ gives
$$
\begin{aligned}
\mcaD_{01,N}(t,j,k)
&=\frac1{2\pi}\int_\R\widehat{\chi_N}(t-s)
\big(D_{N,\vartheta}^+-D_{N,\vartheta}^-\big)(s,j-k)\,ds,\\
\mcaD_{02,N}^\pm(t,j,k)
&=\frac1{(2\pi)^2}\sum_{x,y\in\Lambda}\int_{\R^2}
D_{N,\vartheta}^\pm(r,j-x)\,
\big\langle b_N^\pm(t-r-s)\delta_y,\delta_x\big\rangle\,
D_{N,\vartheta}^\pm(s,y-k)\,dr\,ds,
\end{aligned}
$$
where\strut
$$
\begin{aligned}
D_{N,\vartheta}^\pm(u,x)
&:=\int_0^\infty e^{-iu\lambda}\vartheta_N(\lambda)
D_N^\pm(\lambda,x)\,d\lambda,\qquad x\in\Z^2,\\
b_N^\pm(u)
&:=\int_0^4 e^{-iu\lambda}\chi_N(\lambda)
v(\mcaM^\pm(\lambda))^{-1}v\,d\lambda.
\end{aligned}
$$

We thus recover the uniform $L^1$ bound.
Indeed, let $q_N(x)=2^{-N}+2^{-N/2}|x|$. We have (see Lemma~\ref{lem:D0-free-difference})
$$
|D_{N,\vartheta}^\pm(u,x)|\lesssim_\vartheta W_{q_N(x)}(u),\qquad
\sup_{x\in\Z^2}\int_\R |D_{N,\vartheta}^\pm(u,x)|\,du\lesssim_\vartheta 1,\qquad
W_q(u):=\frac{q}{(q+|u|)^2}.
$$
Moreover, the support and derivative bounds for $\chi_N$, together with the expansion
\eqref{asy expan of regular 0} of $M^{-1}(\omega)$ at the regular threshold $0$, yield
$|\widehat{\chi_N}(u)|+\|b_N^\pm(u)\|_{\mcaB(\ell^2(\Lambda))}\lesssim W_{2^{-N}}(u)$
(see \eqref{eq:zero-middle-bound}).
Combining these estimates with $q_N(x)\geq 2^{-N}$ and the properties of $W_q$ in
Lemma~\ref{lem:time-weights} of Appendix~\ref{app:time-weights}, we obtain
$$
|\mcaD_{01,N}(t,j,k)|\lesssim W_{q_N(j-k)}(t),\qquad
|\mcaD_{02,N}^\pm(t,j,k)|\lesssim\sum_{x,y\in\Lambda}
W_{\max\{q_N(j-x),q_N(y-k)\}}(t).
$$
Since $q_N(x)$ grows geometrically as $N$ decreases, summing at fixed $j,k$ gives
\eqref{eq:outline-zero-sums} and hence the desired $O(|t|^{-1})$ bound for $\mcaD_0(t)$.
\par\endgroup

\medskip
\begingroup
\abovedisplayskip=3pt plus 2pt minus 2pt
\belowdisplayskip=3pt plus 2pt minus 2pt
\abovedisplayshortskip=2pt plus 1pt minus 1pt
\belowdisplayshortskip=3pt plus 1pt minus 1pt
\noindent\textbf{(3) Interior threshold.}
Combining the contributions from the two sides of $4$, we write
$$
\mcaD_1(t)=\int_\R e^{-it\lambda}\chi(\lambda)
(\mcaR_V^+-\mcaR_V^-)(\lambda)\,d\lambda,\qquad
\chi(4\pm u)=\xi_1^\pm(u)\quad(0<u<4),
$$
where $\chi\in C_0^\infty((0,8))$ equals $1$ near $4$. As in part~(2), we use the symmetric resolvent
identity~\eqref{eq:outline-symmetric} to write
$$
\mcaD_1(t,n,m)=\big(\mcaD_{11}+\mcaD_{12}^--\mcaD_{12}^+\big)(t,n,m),
$$
where
$$
\begin{aligned}
\mcaD_{11}(t,n,m)
&:=\int_\R e^{-it\lambda}\chi(\lambda)
(\mcaR_0^+-\mcaR_0^-)(\lambda,n,m)\,d\lambda,\\
\mcaD_{12}^\pm(t,n,m)
&:=\int_\R e^{-it\lambda}\chi(\lambda)
\big[\mcaR_0^\pm(\lambda)v\big(\mcaM^\pm(\lambda)\big)^{-1}
v\mcaR_0^\pm(\lambda)\big](n,m)\,d\lambda.
\end{aligned}
$$

Applying the phase analysis at the beginning of Subsection~\ref{outline:pointwise} with $\psi=\chi$ gives $\mcaD_{11}(t,n,m)=O(|t|^{-2/3})$ uniformly in $n,m$.
For $\mcaD_{12}^\pm$, the logarithmic singularity of the free resolvent again precludes
the $L^1$ bound in time used for $\mcaG_2^\pm$.
Recall that at zero, subtracting $R_0(-2^N)$ removes the leading logarithm from both boundary values on $\lambda\asymp 2^N$.
At $4$ the logarithmic coefficients have opposite signs
(compare \eqref{free expansion at 0} and \eqref{R0 expan at 4}).
The logarithm therefore persists in the free jump, so no common subtraction can remove it
from both boundary values.

To see how the sign affects the decay, we return to the free evolution and write
$$
R_0(\lambda\pm i\varepsilon)=\pm i\int_0^\infty
e^{-\varepsilon r\pm ir\lambda}e^{\pm ir\Delta}\,dr,\qquad \varepsilon>0.
$$
Applying this formula to both free factors, we obtain
\begin{equation}\label{eq:outline-d12-time}
\mcaD_{12}^\pm(t,n,m)
=-\lim_{\varepsilon\downarrow0}\int_{(0,\infty)^2}e^{-\varepsilon(r+s)}
\big\langle b^\pm\big(t\mp(r+s)\big)e^{\pm is\Delta}\delta_m,
e^{\mp ir\Delta}\delta_n\big\rangle_{\ell^2(\Lambda)}\,ds\,dr,
\end{equation}
where
$$
b^\pm(u):=\int_\R e^{-iu\lambda}\chi(\lambda)
v(\mcaM^\pm(\lambda))^{-1}v\,d\lambda.
$$
To estimate $\mcaD_{12}^\pm$, it is key to analyze $b^\pm$.
For this purpose, we set $\lambda=4+\omega$ and use the expansion of
$(\mcaM^\pm(4+\omega))^{-1}$ in Proposition~\ref{propo of inverse of M at 4}(1)
to decompose $b^\pm$ into two parts:
$$
b^\pm(u)=e^{-4iu}\big(C^\pm\widehat{\chi_4}(u)+\producthat{\chi_4\mcaE^\pm}(u)\big)
=:e^{-4iu}\big(b_c^\pm(u)+b_{\mcaE}^\pm(u)\big),
$$
where $\chi_4(\omega):=\chi(4+\omega)$, $C^\pm:=v\mcaQ\mcaD_0^\pm\mcaQ v$ and
$$
\mcaE^\pm(\omega):=v(\mcaM^\pm(4+\omega))^{-1}v-C^\pm
\quad(0<|\omega|<2\delta),\qquad \mcaE^\pm(0):=0.
$$
The rapid decay of $b_c^\pm$ and the estimates for $b_{\mcaE}^\pm$ in Lemma~\ref{lem:d12-threshold} give
\begin{equation}\label{eq:outline-b}
\int_\R\|b^\pm(u)\|_{\mcaB(\ell^2(\Lambda))}\,du\lesssim1,\qquad
\|b^\pm(u)\|_{\mcaB(\ell^2(\Lambda))}\lesssim\langle u\rangle^{-1},\qquad u\in\R.
\end{equation}

Since $\mcaD_{12}^\pm(-t)=(\mcaD_{12}^\mp(t))^*$, it suffices to consider $t\geq2$.

\smallskip
\noindent\makebox[\parindent][c]{$\bullet$}\underline{\textbf{The estimate for \boldmath$\mcaD_{12}^-$.}}
Since $t+r+s>0$ for $r,s\geq0$, \eqref{eq:outline-b} gives
$$
\|b^-(t+r+s)\|_{\mcaB(\ell^2(\Lambda))}\lesssim\frac{1}{t+r+s}
\leq\frac{1}{\sqrt{t+r}\sqrt{t+s}}.
$$
Applying the Cauchy--Schwarz inequality in $\ell^2(\Lambda)$ to \eqref{eq:outline-d12-time}, we obtain
$$
|\mcaD_{12}^-(t,n,m)|
\lesssim\left(\int_0^\infty\frac{\|e^{-is\Delta}\delta_m\|_{\ell^2(\Lambda)}}{\sqrt{t+s}}\,ds\right)
\left(\int_0^\infty\frac{\|e^{ir\Delta}\delta_n\|_{\ell^2(\Lambda)}}{\sqrt{t+r}}\,dr\right).
$$
For $j\in\Lambda$, $|(e^{\pm is\Delta}\delta_m)(j)|=|\mcaK_1(s,m-j)|$, where $\mcaK_1$ is the free kernel in \eqref{eq:app-Ka}.
Hence, it follows from Lemma~\ref{lem:app-Ka}(1) and unitarity that, uniformly in $m\in\Z^2$,
\begin{equation}\label{eq:outline-time-bounds}
\int_0^t\frac{\|e^{\pm is\Delta}\delta_m\|_{\ell^2(\Lambda)}}{\sqrt{t+s}}\,ds\lesssim\frac{\ln(2+t)}{\sqrt t},\qquad
\int_t^\infty\frac{\|e^{\pm is\Delta}\delta_m\|_{\ell^2(\Lambda)}}{\sqrt{t+s}}\,ds\lesssim t^{-1/2},
\end{equation}
and so $\sup\limits_{n,m\in\Z^2}|\mcaD_{12}^-(t,n,m)|\lesssim t^{-1}\ln^2(2+t)\lesssim t^{-2/3}$.

\abovedisplayskip=10pt plus 4pt minus 2pt
\belowdisplayskip=10pt plus 4pt minus 2pt
\abovedisplayshortskip=6pt plus 3pt minus 2pt
\belowdisplayshortskip=8pt plus 3pt minus 2pt
\medskip
\noindent\makebox[\parindent][c]{$\bullet$}\underline{\textbf{The estimate for \boldmath$\mcaD_{12}^+$.}}
To estimate $\mcaD_{12}^+$, we repeatedly use the free dispersive estimate~\mbox{\cite[Theorem~3]{SK05}}
\begin{equation}\label{eq:outline-free}
\|e^{it\Delta}\|_{\ell^1(\Z^2)\to\ell^\infty(\Z^2)}
\lesssim\langle t\rangle^{-2/3},\qquad t\in\R.
\end{equation}
The argument $t-r-s$ of $b^+$ vanishes on $r+s=t$. We therefore introduce
$$
E_t:=\big\{(r,s)\in(0,\infty)^2:t/2\leq r+s\leq2t\big\}
$$
and split the integral in \eqref{eq:outline-d12-time} over $E_t^c$ and $E_t$. On $E_t^c$, we have $|t-r-s|\geq(t+r+s)/3$,
so \eqref{eq:outline-b} and the argument for $\mcaD_{12}^-$ give an $O(t^{-2/3})$ bound on this region. On $E_t$, we have $t/4\leq\max\{r,s\}\leq 2t$.
By symmetry, it suffices to consider $E_t^{(1)}:=\{(r,s)\in E_t:r\geq s\}$, where $t/4\leq r\leq2t$ and $0<s\leq t$.
We divide the argument into two cases.

\smallskip
\noindent\textbf{Case (i) \boldmath$s\geq t/8$.}
Then $r,s\asymp t$. Since $\Lambda$ is finite, \eqref{eq:outline-free} gives
$$
\|e^{-ir\Delta}\delta_n\|_{\ell^2(\Lambda)}
\leq |\Lambda|^{1/2}\|e^{-ir\Delta}\delta_n\|_{\ell^\infty(\Z^2)}
\lesssim_\Lambda r^{-2/3}\lesssim t^{-2/3}.
$$
Hence, applying Lemma~\ref{lem:app-Ka}(1) on $[t/8,t/4]$, $[t/4,t/2]$ and $[t/2,t]$ and using \eqref{eq:outline-b}, we obtain
$$
\begin{aligned}
&\left|\int_{E_t^{(1)}\cap\{s\geq t/8\}}
\langle b^+(t-r-s)e^{is\Delta}\delta_m,e^{-ir\Delta}\delta_n\rangle_{\ell^2(\Lambda)}\,dr\,ds\right|\\
&\quad\lesssim t^{-2/3}
\left(\int_{t/8}^t\|e^{is\Delta}\delta_m\|_{\ell^2(\Lambda)}\,ds\right)
\left(\int_\R\|b^+(u)\|_{\mcaB(\ell^2(\Lambda))}\,du\right)
\lesssim t^{-2/3}.
\end{aligned}
$$

\smallskip
\begin{samepage}
\noindent\textbf{Case (ii) \boldmath$0<s<t/8$.}
In this case $t/2-s\leq r\leq2t-s$, so $3t/8\leq r\leq2t$.
The argument in (i) would now give an extra factor of $\ln(2+t)$.
To avoid this loss, we write
$$
\int_{E_t^{(1)}\cap\{0<s<t/8\}}
\langle b^+(t-r-s)e^{is\Delta}\delta_m,e^{-ir\Delta}\delta_n\rangle_{\ell^2(\Lambda)}\,dr\,ds
=\mcaI_t(b_c^+)+\mcaI_t(b_{\mcaE}^+),
$$
where $b_c^+$ and $b_{\mcaE}^+$ are defined above and
$$
\mcaI_t(q):=\int_0^{t/8}\int_{t/2-s}^{2t-s}e^{-4i(t-r-s)}
\langle q(t-r-s)e^{is\Delta}\delta_m,e^{-ir\Delta}\delta_n\rangle_{\ell^2(\Lambda)}\,dr\,ds.
$$

\end{samepage}
\abovedisplayskip=6pt plus 2pt minus 1pt
\belowdisplayskip=6pt plus 2pt minus 1pt
\abovedisplayshortskip=3pt plus 1pt minus 1pt
\belowdisplayshortskip=5pt plus 1pt minus 1pt
\noindent\textbf{(a) For \boldmath$\mcaI_t(b_c^+)$,} we introduce $\zeta\in C_0^\infty((1/4,3))$ with $0\leq\zeta\leq1$
and $\zeta=1$ on $[3/8,2]$. Then $\zeta(r/t)=1$ for $t/2-s\leq r\leq2t-s$.
Outside this interval, $|t-r-s|\geq(t+r+s)/3$.
Since $b_c^+(u)=C^+\widehat{\chi_4}(u)$ and $\chi_4\in C_0^\infty(\R)$, we have
$\|b_c^+(u)\|_{\mcaB(\ell^2(\Lambda))}\lesssim\langle u\rangle^{-1}$.
Extending the $r$-integration as in the estimate on $E_t^c$ and using the Fourier translation formula, we obtain
$$
\mcaI_t(b_c^+)=\int_0^{t/8}\int_0^\infty\zeta(r/t)\widehat\chi(t-r-s)
\langle C^+e^{is\Delta}\delta_m,e^{-ir\Delta}\delta_n\rangle_{\ell^2(\Lambda)}\,dr\,ds
+O(t^{-1}\ln^2(2+t)).
$$
We may also extend the $s$-integration to $(0,\infty)$.
For $t/8\leq s\leq4t$, the argument in (i) gives $O(t^{-2/3})$ since $r\asymp t$
on the support of $\zeta(r/t)$ and $\widehat\chi\in L^1(\R)$.
For $s>4t$, the estimate on $E_t^c$ gives $O(t^{-1}\ln^2(2+t))$. Thus,
$$
\mcaI_t(b_c^+)=\int_0^\infty\zeta(r/t)
\langle T_m(t-r),e^{-ir\Delta}\delta_n\rangle_{\ell^2(\Lambda)}\,dr+O(t^{-2/3}),\;\text{where}\;
T_m(u):=C^+\left(\int_0^\infty\widehat\chi(u-s)e^{is\Delta}\,ds\right)\delta_m.
$$
We can prove that (see Subsection~\ref{sec:interior-D1} for a detailed proof)
$$
\sup_{m\in\Z^2}\int_\R\|T_m(u)\|_{\ell^2(\Lambda)}\,du\lesssim1.
$$
This estimate, together with $\|e^{-ir\Delta}\delta_n\|_{\ell^2(\Lambda)}\lesssim t^{-2/3}$ on the support of $\zeta(r/t)$, gives $|\mcaI_t(b_c^+)|\lesssim t^{-2/3}$.

\abovedisplayskip=7pt plus 2pt minus 1pt
\belowdisplayskip=7pt plus 2pt minus 1pt
\abovedisplayshortskip=4pt plus 1pt minus 1pt
\belowdisplayshortskip=6pt plus 1pt minus 1pt
\bigskip
\noindent\textbf{(b) For \boldmath$\mcaI_t(b_{\mcaE}^+)$,} set $\rho_t=t^{-1/12}$ and $\mu=20\rho_t$. For $t$ sufficiently large, $2\mu<\delta$.
Let $\varphi_\mu(\omega):=\varphi(\omega/\mu)$, where
$\varphi\in C_0^\infty((-2,2))$, $0\leq\varphi\leq1$ and $\varphi=1$ on $[-1,1]$.
By Lemma~\ref{lem:d12-threshold},
$$
\mcaI_t(b_{\mcaE}^+)=\mcaI_t(b_{\rm near}^+)+\mcaI_t(b_{\rm far}^+),
\qquad b_\nu^+=\widehat{A_\nu^+},\quad \nu\in\{{\rm near},{\rm far}\},
$$
where $A_{\rm near}^+:=\varphi_\mu\mcaE^+$ and $A_{\rm far}^+:=(\chi_4-\varphi_\mu)\mcaE^+=(1-\varphi_\mu)\chi_4\mcaE^+$.
Since $\chi_4=1$ on $\operatorname{supp}\varphi_\mu$, we have
$$
\operatorname{supp} A_{\rm near}^+\subseteq\{|\omega|\leq2\mu\},\qquad
\operatorname{supp} A_{\rm far}^+\subseteq\{\mu\leq|\omega|<2\delta\}.
$$
Since $\sqrt{t+s}\asymp\sqrt t$ for $0\leq s\leq t/8$, the first bound in \eqref{eq:outline-time-bounds} and the estimate for $b_{\rm near}^+$ in Lemma~\ref{lem:d12-threshold} give
$$
|\mcaI_t(b_{\rm near}^+)|\lesssim t^{-2/3}
\left(\int_0^{t/8}\|e^{is\Delta}\delta_m\|_{\ell^2(\Lambda)}\,ds\right)
\left(\int_\R\|b_{\rm near}^+(u)\|_{\mcaB(\ell^2(\Lambda))}\,du\right)
\lesssim t^{-2/3}\frac{\ln(2+t)}{-\ln\mu}
\lesssim t^{-2/3}.
$$

For the far term, we use the bound $\|b_{\rm far}^+(u)\|_{\mcaB(\ell^2(\Lambda))}\lesssim\langle u\rangle^{-1}$ from Lemma~\ref{lem:d12-threshold}
to extend the $r$-integration as for $\mcaI_t(b_c^+)$. This gives
$$
\mcaI_t(b_{\rm far}^+)=\int_0^{t/8}\int_0^\infty\zeta(r/t)e^{-4i(t-r-s)}
\langle b_{\rm far}^+(t-r-s)e^{is\Delta}\delta_m,e^{-ir\Delta}\delta_n\rangle_{\ell^2(\Lambda)}\,dr\,ds
+O(t^{-1}\ln^2(2+t)).
$$
\par
\noindent Combining $\|b_{\rm far}^+\|_{L^1}\lesssim1$ from the same lemma with \eqref{eq:outline-free} alone would still cost a factor of $\ln(2+t)$.
To gain decay in $r$, set $\gamma(\theta)=\varphi(\cos\theta/\rho_t)$ and $\gamma_k=\gamma(\xi_k)$. We write
$$
1=\underbrace{(1-\gamma_1)}_{\alpha_1}
 +\underbrace{\gamma_1(1-\gamma_2)}_{\alpha_2}
 +\underbrace{\gamma_1\gamma_2}_{\alpha_3}.
$$
\par
\noindent Since $\overline{(e^{-ir\Delta}\delta_n)(j)}=\mcaK_1(r,j-n)$, \eqref{eq:app-Ka} gives
$\mcaI_t(b_{\rm far}^+)=\mcaJ_1+\mcaJ_2+\mcaJ_3+O(t^{-1}\ln^2(2+t))$, where
$$
\mcaJ_\ell:=\sum_{j\in\Lambda}\int_0^{t/8}\int_0^\infty
\zeta(r/t)e^{-4i(t-r-s)}\big(b_{\rm far}^+(t-r-s)e^{is\Delta}\delta_m\big)(j)
\mcaK_{\alpha_\ell}(r,j-n)\,dr\,ds.
$$
\par
\begin{samepage}
\noindent For $r\asymp t$, separating variables as in Subsection~\ref{app:Ka} gives
$$
\mcaK_{\alpha_1}(r,k)=e^{-4ir}K_{k_1}^{1-\gamma}(r)K_{k_2}^{1}(r),\qquad
\mcaK_{\alpha_2}(r,k)=e^{-4ir}K_{k_1}^{\gamma}(r)K_{k_2}^{1-\gamma}(r),
$$
where $K_p^b(r):=\frac1{2\pi}\int_{-\pi}^{\pi}e^{-ip\theta+2ir\cos\theta}b(\theta)\,d\theta$.
\end{samepage}
\noindent Applying Lemma~\ref{lem:app-vdc} to these factors, we obtain, for $\ell=1,2$,
$$
\sup_{k\in\Z^2}|\mcaK_{\alpha_\ell}(r,k)|\lesssim(r\rho_t)^{-1/2}r^{-1/3}
\lesssim t^{-19/24}.
$$
Since $r\asymp t$ on the support of $\zeta(r/t)$, it follows from \eqref{eq:outline-time-bounds} that
$$
|\mcaJ_1|+|\mcaJ_2|\lesssim t^{-19/24}\ln(2+t)
\int_\R\|b_{\rm far}^+(u)\|_{\mcaB(\ell^2(\Lambda))}\,du\lesssim t^{-2/3}.
$$

For $\mcaJ_3$, we use $b_{\rm far}^+=\widehat{A_{\rm far}^+}$, \eqref{eq:app-Ka} and Fubini's theorem to obtain
$$
\begin{aligned}
\mcaJ_3
&=\frac{1}{(2\pi)^2}\sum_{j\in\Lambda}
\int_0^{t/8}\int_\R\int_{\T^2}
e^{-i(t-s)(4+\omega)+i(n-j)\cdot\xi}
\big(A_{\rm far}^+(\omega)e^{is\Delta}\delta_m\big)(j)\,\alpha_3(\xi)\\
&\qquad\qquad{}\times
\left(\int_0^\infty e^{ir(4+\omega-h(\xi))}\zeta(r/t)\,dr\right)
\,d\xi\,d\omega\,ds.
\end{aligned}
$$
We note that for $\omega\in\operatorname{supp}A_{\rm far}^+$ and $\xi\in\operatorname{supp}\alpha_3$, we have
$|\omega|\geq\mu=20\rho_t$ and $\max_k|\cos\xi_k|\leq2\rho_t$, and~so
$$
|h(\xi)-4|\leq2(|\cos\xi_1|+|\cos\xi_2|)\leq8\rho_t,\qquad
|4+\omega-h(\xi)|\geq|\omega|-|h(\xi)-4|\geq12\rho_t.
$$
The rapid decay of $\widehat\zeta$ therefore gives, for every integer $N\geq1$,
$$
\left|\int_0^\infty e^{ir(4+\omega-h(\xi))}\zeta(r/t)\,dr\right|
=\big|t\,\widehat\zeta\big(t(h(\xi)-4-\omega)\big)\big|
\lesssim_N t(1+t|4+\omega-h(\xi)|)^{-N}\lesssim_N t(t\rho_t)^{-N}.
$$
Taking $N=2$ and using $\|A_{\rm far}^+\|_{L^1}\leq\|\chi_4\mcaE^+\|_{L^1}\lesssim1$ and \eqref{eq:outline-time-bounds}, we obtain
$$
|\mcaJ_3|\lesssim t^{-5/6}\ln(2+t)
\int_\R\|A_{\rm far}^+(\omega)\|_{\mcaB(\ell^2(\Lambda))}\,d\omega
\lesssim t^{-2/3}.
$$
This proves $|\mcaI_t(b_{\rm far}^+)|\lesssim t^{-2/3}$ and completes (ii).
Combining the estimates for (i), (ii), and $E_t^c$, we obtain
\begin{equation*}
\sup_{n,m\in\Z^2}|\mcaD_{12}^+(t,n,m)|\lesssim t^{-2/3},
\qquad t\geq2.
\end{equation*}

\noindent Combining the three energy regions in \eqref{eq:outline-decomp} proves Theorem~\ref{pointwise decay theorem}.
\par\endgroup

\subsection{Organization of the paper}\label{sec:organization}
Section~\ref{sec of resol expan} proves Theorem~\ref{Main theorem} on the resolvent expansions at $0$, $4$ and $8$.
Sections~\ref{sec of proof of main-theo} and~\ref{sec:pointwise-decay} prove the weighted $\ell^2$ decay estimates of Theorem~\ref{weighted decay theorem} and the $\ell^1\to\ell^\infty$ dispersive estimate of Theorem~\ref{pointwise decay theorem}, respectively.
Section~\ref{sec of charac} characterizes the threshold states at $0$ and $4$ in terms of the ranges of the projections $S_j$ and $\mcaS_j$.
Appendix~\ref{app:auxiliary} collects the estimates for oscillatory integrals and time weights used in Section~\ref{sec:pointwise-decay}.

\section{Proof of asymptotic expansions of $R_V(\omega)$}\label{sec of resol expan}
This section is devoted to establishing the asymptotic expansions of $R_V(\omega)$ near the spectral thresholds
$\omega=0,4,8$, as stated in Theorem \ref{Main theorem}. Since the corresponding expansions in the free case
$V=0$ were established in \cite{KKV08} (see also Lemma \ref{free resolvent expan at 0} below), we assume
$V\neq0$ throughout this section.

To this end, following the approach of Jensen and Nenciu \cite{JN01}, we introduce $U(n)=\operatorname{sgn}V(n)$, i.e. $U(n)=1$ if $V(n)\geq0$, and $U(n)=-1$ if $V(n)<0$. Let $ v(n)=|V(n)|^{\frac{1}{2}}$ and define
 $M(\omega):=U+vR_0(\omega)v.$
Let $R_0(\omega)=(-\Delta-\omega)^{-1}$ be the free resolvent. Since $U^2=I$ (the identity operator), the resolvent identity 
\begin{equation}\label{R0-Rv}
    R_0(\omega)-R_V(\omega)=R_0(\omega)VR_V(\omega)=R_V(\omega)VR_0(\omega),
\end{equation}
gives 
$M^{-1}(\omega)=U-UvR_V(\omega)vU,$
which shows that $M(\omega)$ is invertible on $\ell^2(\mathbb Z^2)$ whenever $\omega$ belongs to the resolvent sets of both $-\Delta$ and $H$. Moreover, using \eqref{R0-Rv} together with $V=vUv$, we obtain
\begin{equation}\label{rela betw RV and inver of Mw}
R_V(\omega)=R_0(\omega)-R_0(\omega)vM^{-1}(\omega)vR_0(\omega).
\end{equation}
Thus, it suffices to analyze $M^{-1}(\omega)$. Moreover, the unitary operator 
\begin{equation*}
    (\mcaU\phi)(n)=(-1)^{n_1+n_2}\phi(n)
\end{equation*}
yields $R_0(8-\omega)=-\mcaU R_0(\omega)\mcaU$. Hence, we only need to consider the thresholds $0$ and $4$,
since the analysis at $8$ is analogous to that at $0$.
\subsection{Preliminaries} To derive the expansions of $M^{-1}(\omega)$, in this subsection, we first recall the free resolvent expansions, then introduce a family of
orthogonal projections, and finally characterize the threshold states at $0$ and $4$ in terms of these projections.
\subsubsection{\bf Free resolvent expansion} Denote by $K$ the operator with kernel $K(n,m)$, namely,
$$(Kf)(n):=\sum\limits_{m\in\Z^2}^{}K(n,m)f(m).$$
 For $\pm\operatorname{Im}\omega>0$, we use the notation $R_0^{\pm}(4+\omega):=R_0(4+\omega)$. The free expansions are as follows.
\begin{lemma}\label{free resolvent expan at 0}{\rm(\cite[Propositions 2.4, 2.6 and Remark 2.8]{KKV08})}
For any integer $N\geq0$, the expansions
\begin{equation} \label{free expansion at 0}
R_0(\omega)=\sum\limits_{k=0}^{N}A_k\omega^k\ln\omega+\sum\limits_{k=0}^{N}B_k\omega^k+O(\omega^{N+1}\ln\omega),\quad |\omega|\rightarrow 0,\ \ \arg\omega\in(0,2\pi)
\end{equation}
and 
\begin{equation}\label{R0 expan at 4} R^\pm_0(4+\omega)=\sum\limits_{k=0}^{N}E^\pm_k\omega^k\ln\omega+\sum\limits_{k=0}^{N}F^\pm_k\omega^k+O(\omega^{N+1}\ln\omega),\quad |\omega|\rightarrow 0,\quad  \pm\operatorname{Im}\omega>0,\ \  \arg\omega\in(-\pi,\pi)
\end{equation}
hold in the norm of $\mcaB(\sigma,-\sigma)$ with $\sigma>2N+3$. Here $A_k,B_k,E^\pm_k,F^\pm_k\in\mcaB(s,-s)$ with $s>2k+1$ are the operators with kernels $A_k(n-m),B_k(n-m),E^\pm_k(n-m),F^\pm_k(n-m)$, respectively. In particular, $E^-_k=(E^+_k)^*,F^-_k=(F^+_k)^*,$ and
$$A_0(n)=-\frac{1}{4\pi},\qquad E^\pm_{0}(n)=\frac{\mp i}{4\pi}((-1)^{n_1}+(-1)^{n_2}),\qquad n=(n_1,n_2)\in\Z^2.$$
Furthermore, both \eqref{free expansion at 0} and \eqref{R0 expan at 4} can be differentiated $2N+2$ times in $\omega$ in the same sense.
\end{lemma} 
\begin{remark}\label{remark of free resolvent expansion}
{\rm (1) In the regular-threshold case considered in \cite{KKV08},
the explicit kernel formulas for $A_0$ and
$E^\pm_0$ suffice for the resolvent expansions.
For the non-regular cases considered here, however,
we also need the explicit kernel formulas for
$A_1$ and $E^\pm_1$. These can be computed by adapting
the method used in the three-dimensional case \cite[Appendix B]{CHY26}.
More precisely, a closer examination of the proofs in
\cite{KKV08} yields
\begin{equation}\label{A1 and E1}
A_{1}(n)=\frac{1}{32\pi}\left(2(n^2_1+n^2_2)-1\right),\qquad 
 E^\pm_{1}(n)=\frac{\mp i}{16\pi}\left(n_1^2-n_2^2\right)((-1)^{n_1}-(-1)^{n_2}).
\end{equation}
Similarly, the same approach allows us to identify $B_0$ and $F^\pm_0$ as fundamental solutions of $-\Delta$ and $-\Delta-4$, respectively, i.e. $(-\Delta)B_0=\delta_0$ and $ (-\Delta-4)F^\pm_0=\delta_0$, where $\delta_0$ denotes the Kronecker delta function on $\mathbb Z^2$. 
\vskip0.1cm
(2) As in our earlier work \cite{CHY26} on $\Z^3$, the zero-energy Green function $B_0(n)$ arising in the free resolvent expansion, plays
an essential role in the subsequent analysis of the
threshold subspaces and the characterization of resonances
at $\lambda=0$. However, a significant difficulty arises
in two dimensions. Unlike the three-dimensional case,
$(h(\theta))^{-1}\sim|\theta|^{-2}$
now is not locally integrable near $\theta=0$. Consequently, the formal Fourier integration 
\begin{equation*}
(2\pi)^{-2}\int_{\T^2}\frac{e^{in\cdot\theta}}{h(\theta)}d\theta
\end{equation*}
of $B_0(n)$ is not well-defined in the usual Lebesgue sense. 

To overcome this difficulty, we introduce the renormalized Green function 
\begin{equation*}
    \mathscr{B}(n)=(2\pi)^{-2}\int_{\T^2}\frac{e^{in\cdot\theta}-1}{h(\theta)}d\theta,
\end{equation*}
which is absolutely convergent and satisfies $-\Delta\mathscr B=\delta_0$. Moreover, by \cite[Theorem 3.4 and Remark 5.1]{MR02}, 
\begin{equation}\label{relation of mathscrB and g0}
    |\mathscr{B}(n)-G_d(n)|\lesssim \frac{1}{|n|^2},\qquad G_d(n)=-\frac{1}{2\pi}\big(\ln|n|+\gamma+\frac{1}{2}\ln8\big),\qquad n\neq0,
\end{equation}
where $\gamma$ is the Euler constant and $G_d(n)$ can be regarded as the discretization of the fundamental solution of $-\Delta_{\R^2}$. Hence, $\Delta(B_0-\mathscr{B})=0$. Since both $B_0(n)$ and $\mathscr{B}(n)$ belong to $\ell^{2,-\sigma}(\Z^2)$ for every $\sigma>1$, it follows that there exists a constant $C$ such that $B_0(n)=\mathscr{B}(n)+C$. This relation, together with the asymptotic estimate
\eqref{relation of mathscrB and g0}, provides the
necessary information on $B_0$ for the subsequent
characterization of the threshold subspaces and
resonances at $\lambda=0$.
}
\end{remark}
\subsubsection{\bf Projections $\{S_j\}^3_{j=1}$ and
 characterization of threshold states at $0$} Let 
\begin{equation*}
P:=\left\|V\right\|^{-1}_{\ell^1}\left<\cdot,v\right>v,\qquad Q:=I-P,\qquad T:=U+vB_0v.
\end{equation*}
For $k=1,2$, let $J_k$ denote the multiplication operator
by $n_k$, i.e. $(J_kf)(n)=n_kf(n)$. We define the subspaces $S_j\ell^2(\Z^2)$ recursively and denote by $S_j$ the corresponding orthogonal projections:
\begin{align}\label{space Sj}
\begin{split}
 S_1\ell^2(\Z^2)&:={\rm Ker}QTQ|_{Q\ell^2(\Z^2)}=\{f\in Q\ell^2(\Z^2): QTf=0\};\\
S_2\ell^2(\Z^2)&:={\rm Ker}S_1TPTS_1|_{S_1\ell^2(\Z^2)}=\{f\in S_1\ell^2(\Z^2): Tf=0\};\\
S_3\ell^2(\Z^2)&:={\rm Ker}S_2vA_1vS_2|_{S_2\ell^2(\Z^2)}=\{f\in S_2\ell^2(\Z^2):\left<f,J_kv\right>=0,\ k=1,2\}.
\end{split}
\end{align}
A detailed verification of these kernel characterizations is provided at the end of this subsection. 
\begin{remark}\label{remark of QTQ}
{\rm By construction, these subspaces satisfy the following inclusions:
\begin{equation*}
S_3\ell^2(\Z^2)\subseteq S_2\ell^2(\Z^2)\subseteq S_1\ell^2(\Z^2)\subseteq Q\ell^2(\Z^2).
\end{equation*}
Moreover, $S_1\ell^2(\Z^2)$ is finite-dimensional, and hence so are all $S_j\ell^2(\mathbb Z^2)$. Indeed, using $U^2=I$, we can write
\begin{equation*}
    QTQ=(I-P)T(I-P)=U+vB_0v-PT-TP+PTP=:U(I+K),
\end{equation*}
where $K=U(vB_0v-PT-TP+PTP).$
For $\beta>2$, $vB_0v$ is compact on $\ell^2(\mathbb Z^2)$.
Since $P$ is a rank-one projection, $PT$, $TP$, and $PTP$
are finite-rank operators. Consequently, $K$ is compact,
and hence $QTQ$ is Fredholm of index zero on
$\ell^2(\mathbb Z^2)$. In particular, $\dim(S_1\ell^2(\Z^2))=\dim({\rm Ker}QTQ|_{Q\ell^2(\Z^2)})<\infty$ is proved. 
}
\end{remark}
The following lemma further shows that these subspaces $S_j\ell^2(\Z^2)$ characterize the threshold states
at $0$.
\begin{lemma}\label{another chara of zero reson}
{\rm Let $H=-\Delta+V$ with $|V(n)|\lesssim \left<n\right>^{-\beta}$ for some $\beta>6$. Then the following statements hold.
\begin{itemize}
\item [{\rm(1)}] $f\in S_1\ell^2(\Z^2)\Longleftrightarrow$  $\exists~\phi=c+\varphi$ with $c\in\C$ and $\varphi\in \underset{2<p\leq\infty} {\bigcap}\ell^{p}(\Z^2)$ such that $H\phi=0$. Moreover, $f=Uv\phi$ and $\phi=c_0-B_0vf$ with  
\begin{equation}\label{B0vf}
(B_0vf)(n)=\sum\limits_{j=1}^{2}c_j\frac{n_j}{\left<n\right>^2}+\psi(n),\qquad \psi\in \underset{2\leq p\leq\infty} {\bigcap}\ell^{p}(\Z^2),
\end{equation}
where
\begin{equation}\label{cj}
c_0=\|V\|^{-1}_{\ell^1}\left<Tf,v\right>,\quad c_j=\frac{1}{2\pi}\left<f,J_jv\right>\ (j=1,2).
\end{equation}
\vskip0.15cm
\item [{\rm(2)}]$f\in S_2\ell^2(\Z^2)\Longleftrightarrow \exists\ \phi\in \underset{2<p\leq\infty} {\bigcap}\ell^{p}(\Z^2)$ such that $H\phi=0$. Moreover, $f=Uv\phi$ and
    $\phi=-B_0vf.$
\vskip0.15cm
\item [{\rm(3)}] $f\in S_3\ell^2(\Z^2)\Longleftrightarrow \exists\ \phi\in \ell^2(\Z^2)$ such that $H\phi=0$. Moreover, $f=Uv\phi$ and $\phi=-B_0vf$.
\end{itemize}
    }
\end{lemma}
\begin{remark}\label{remark of char from oper at 0}
{\rm Combining this lemma and Definition \ref{defi of resonance of elliptic value}, we obtain
\begin{itemize}
    \item 0 is a regular point of $H\Longleftrightarrow S_1\ell^2(\Z^2)=\{0\}\Longleftrightarrow QTQ$ is invertible in $Q\ell^2(\Z^2)$.
    \vskip0.1cm
    \item 0 is a first kind resonance of $H \Longleftrightarrow S_1\ell^2(\Z^2)\neq\{0\}$ but $S_2\ell^2(\Z^2)=\{0\}\Longleftrightarrow QTQ$ is not invertible in $Q\ell^2(\Z^2)$ but $S_1TPTS_1$ is invertible in $S_1\ell^2(\Z^2)$.
    \vskip0.1cm
    \item 0 is a second kind resonance of $H\Longleftrightarrow S_2\ell^2(\Z^2)\neq\{0\}$ but $S_3\ell^2(\Z^2)=\{0\}\Longleftrightarrow S_1TPTS_1$ is not invertible in $S_1\ell^2(\Z^2)$ but $S_2vA_1vS_2$ is invertible on $S_2\ell^2(\Z^2)$.
    \vskip0.1cm
    \item 0 is an eigenvalue of $H\Longleftrightarrow S_3\ell^2(\Z^2)\neq\{0\}\Longleftrightarrow S_2vA_1vS_2$ is not invertible on $S_2\ell^2(\Z^2)$. 
\end{itemize}
}    
\end{remark}
We observe that the projections $S_j$ connect the resonance
classification with the invertibility of the corresponding
reduced operators, which will facilitate the successive
application of the Neumann series in deriving the asymptotic
expansions of $M^{-1}(\omega).$
The proof of Lemma~\ref{another chara of zero reson}
is postponed to Subsection~\ref{subsec of cha at 0}.
\subsubsection{\bf Projections $\{\mcaS_j\}^3_{j=1}$ and
 characterization of threshold states at $4$} For $k=1,2$, define
$$ v_k(n):=(-1)^{n_k}v(n),\qquad P_k:=\left\|V\right\|^{-1}_{\ell^1}\left<\cdot,v_k\right>v_k.$$
Let $\mcaP$ denote the orthogonal projection onto
$\operatorname{span}\{v_1,v_2\}$.
We define 
$$G=(P_1+P_2)^{-1}$$
on
$\mcaP\ell^2(\mathbb Z^2)$.  This inverse is well-defined. Indeed, for any $f\in\mcaP\ell^2(\mathbb Z^2)$,
\begin{equation*}
  \left< (P_1+P_2)f,f\right>=\|V\|^{-1}_{\ell^1}\big(|\left<f,v_1\right>|^2+|\left<f,v_2\right>|^2\big).
\end{equation*}
Thus, if $(P_1+P_2)f=0$, then $\left<f,v_k\right>=0$ for all $k=1,2$, we must have $f=0$. Hence, $P_1+P_2$ is injective and therefore invertible on $\mcaP\ell^2(\mathbb Z^2)$, since this space is finite-dimensional. Let 
$$\mcaQ=I-\mcaP,\qquad \mcaT^\pm=U+vF^\pm_0v.$$
 We define the subspaces $\mcaS_j\ell^2(\Z^2)$ recursively and denote by $\mcaS_j$ the corresponding orthogonal projections:
\begin{align}
    \mcaS_1\ell^2(\Z^2)&:={\rm Ker}\mcaQ\mcaT^\pm\mcaQ|_{\mcaQ\ell^2(\Z^2)}=\{f\in \mcaQ\ell^2(\Z^2): \mcaQ\mcaT^\pm f=0\};\notag\\
\mcaS_2\ell^2(\Z^2)&:={\rm Ker}\mcaS_1\mcaT^\pm \mcaP G\mcaP\mcaT^{\pm}\mcaS_1|_{\mcaS_1\ell^2(\Z^2)}=\{f\in \mcaS_1\ell^2(\Z^2): \mcaT^\pm f=0\};\label{space mcaSj}\\
\mcaS_3\ell^2(\Z^2)&:={\rm Ker}\mcaS_2vE^\pm_1v\mcaS_2|_{\mcaS_2\ell^2(\Z^2)}\notag\\
&=\{f\in \mcaS_2\ell^2(\Z^2):\left<f,J_1v_2\right>\mcaS_2J_1v_2+\left<f,J_2v_1\right>\mcaS_2J_2v_1=\left<f,J_1v_1\right>\mcaS_2J_1v_1+\left<f,J_2v_2\right>\mcaS_2J_2v_2\}.\notag
\end{align}
\begin{remark}
{\rm (1) It can be shown that the subspaces
$\mcaS_1\ell^2(\mathbb Z^2)$ and
$\mcaS_2\ell^2(\mathbb Z^2)$ are independent of the choice
of sign ``$\pm$".
A detailed proof of the kernel characterizations in
\eqref{space mcaSj} is given at the end of this subsection.
\vskip0.1cm
(2) As in the analysis at the threshold $0$, the projections
$\mcaS_j$ are finite-rank and satisfy 
\begin{equation*}
\mcaS_3\ell^2(\Z^2)\subseteq \mcaS_2\ell^2(\Z^2)\subseteq \mcaS_1\ell^2(\Z^2)\subseteq \mcaQ\ell^2(\Z^2).
\end{equation*}
In particular, it follows from Lemma \ref{lemma of further property of S1} and Remark \ref{remark of more cancelation} that $\mcaS_3\ell^2(\Z^2)=\mcaS_2\ell^2(\Z^2)$.
}
\end{remark}
We now characterize the threshold states at $4$ in terms of $\mcaS_j\ell^2(\mathbb Z^2)$. To this end, we introduce
\begin{equation*}
    \mcaB=\{\phi\in\ell^{\infty}(\Z^2)\mid \phi(n)=c_1(-1)^{n_1}+c_2(-1)^{n_2}+u(n),\ c_1,c_2\in\C,
\ u\in\ell^2(\Z^2)\}.
\end{equation*}
\begin{lemma}\label{anothe char of 4 resonan}
{\rm Let $H=-\Delta+V$ with $|V(n)|\lesssim \left<n\right>^{-\beta}$ for some $\beta>6$. Then the following statements hold.
\begin{itemize}
\item [{\rm(1)}] $f\in \mcaS_1\ell^2(\Z^2)\Longleftrightarrow$  $\exists~\phi\in\mcaB$ such that $H\phi=4\phi$. Moreover, $f=Uv\phi$ and $\phi(n)=c_1(-1)^{n_1}+c_2(-1)^{n_2}-(F^\pm_0vf)(n)$ with  
\begin{equation}\label{F0vf}
c_1=\|V\|^{-1}_{\ell^1}\big(\left<\mcaP\mcaT^{\pm}f,v_1\right>-c_2\left<v_2,v_1\right>\big),\qquad c_2=\|\widetilde{v}_2\|^{-2}_{\ell^2}\left<\mcaP\mcaT^{\pm}f,\widetilde{v}_2\right>,
\end{equation}
where $\widetilde{v}_2=v_2-\|V\|_{\ell^1}^{-1}\left<v_2,v_1\right>v_1$.
\vskip0.15cm
\item [{\rm(2)}]$f\in \mcaS_2\ell^2(\Z^2)\Longleftrightarrow \exists\ \phi\in \ell^{2}(\Z^2)$ such that $H\phi=4\phi$. Moreover, $f=Uv\phi$ and
    $\phi=-F^\pm_0vf.$
\end{itemize}
    }
\end{lemma}
\begin{remark}
{\rm Recall from Remark \ref{remark of definition} that $4$ is not an eigenvalue of $H$ if $\beta>2$. Therefore, as a consequence of Lemma \ref{anothe char of 4 resonan}, we have $\mcaS_2\ell^2(\Z^2)=\{0\}$. Moreover, combining Lemma \ref{anothe char of 4 resonan} with
Definition \ref{defi of resonance at 4}, we obtain the following
characterizations. 
\begin{itemize}
    \item 4 is a regular point of $H\Longleftrightarrow \mcaS_1\ell^2(\Z^2)=\{0\}\Longleftrightarrow \mcaQ\mcaT^\pm\mcaQ$ is invertible in $\mcaQ\ell^2(\Z^2)$.
    \vskip0.1cm
    \item 4 is a resonance of $H \Longleftrightarrow \mcaS_1\ell^2(\Z^2)\neq\{0\}\Longleftrightarrow \mcaQ\mcaT^\pm\mcaQ$ is not invertible in $\mcaQ\ell^2(\Z^2)$.
\end{itemize}
These characterizations are independent of the choice
of sign ``$\pm$", and hence of the half-plane
from which the threshold is approached.
}    
\end{remark}
\vskip0.1cm
\begin{proof}[\bf Proof of \eqref{space Sj}]
The characterization of $S_1\ell^2$ is immediate by definition. For $S_2\ell^2$, it suffices to
prove the inclusion ``$\subseteq$''. We first observe that $T^*S_1=TS_1$.
Indeed, since $B_0(n)=\mathscr{B}(n)+C$, together with the self-adjointness of $v\mathscr{B}v$ and $\left<v,S_1f\right>=0$, we derive
\begin{equation}\label{Tstar S1=TS1}
T^*S_1f=\big(U+v(\mathscr{B}+\overline{C})v\big)S_1f=\big(U+v(\mathscr{B}+C)v\big)S_1f=TS_1f,\qquad f\in\ell^2(\Z^2).
\end{equation}
Now let $f\in S_1\ell^2(\Z^2)$ satisfy $S_1TPTS_1f=0$. By $T^*S_1=TS_1$,
\begin{equation*}
0=\left<S_1TPTS_1f,f\right>=\left<PTf,Tf\right>=\|V\|^{-1}_{\ell^1}|\left<Tf,v\right>|^2.
\end{equation*}
Thus, $PTf=0$. Together with $QTf=0$, this gives $Tf=0$. 
It remains to verify the characterization of $S_3\ell^2$. Let $f\in S_2\ell^2(\Z^2)$. Using \eqref{A1 and E1},
together with $\langle f,v\rangle=0$ and $S_2v=0$,
we obtain 
$$S_2vA_1vS_2f=-\frac{1}{8\pi}\sum\limits_{j=1}^{2}\left<f,J_jv\right>S_2J_jv,\quad \left<S_2vA_1vS_2f,f\right>=-\frac{1}{8\pi}\big(|\left<f,J_1v\right>|^2+|\left<f,J_2v\right>|^2\big).$$
These identities show that $S_2vA_1vS_2f=0\Longleftrightarrow\langle f,J_jv\rangle=0$ for $j=1,2$. We complete the
proof of \eqref{space Sj}.
\end{proof}
\begin{proof}[\bf Proof of \eqref{space mcaSj}]
Since the characterization of $\mcaS_3\ell^2$ follows
by the same argument as that of $S_3\ell^2$ above,
we only verify those of $\mcaS_1\ell^2$ and
$\mcaS_2\ell^2$. Let $\mcaA^\pm=\mcaQ\mcaT^\pm\mcaQ$. We first establish
\begin{equation}\label{kernel verify mcaSj key identity}
     {\rm Ker}\mcaA^+|_{\mcaQ\ell^2(\Z^2)}={\rm Ker}\mcaA^-|_{\mcaQ\ell^2(\Z^2)},\qquad \mcaT^+\mcaS_1=\mcaT^-\mcaS_1.
 \end{equation}  
These identities imply that $\mcaS_1$ and $\mcaS_2$
are independent of the sign ``$\pm$". Moreover, for $f\in\mcaS_1\ell^2(\Z^2)$ satisfying $\mcaS_1\mcaT^\pm \mcaP G\mcaP\mcaT^{\pm}\mcaS_1f=0$, combining with $(F_0^\pm)^*=F^{\mp}_0$, we have
\begin{equation*}
   0=\left<\mcaS_1\mcaT^\pm \mcaP G\mcaP\mcaT^{\pm}\mcaS_1f,f\right>=\left<G\mcaP\mcaT^\pm f,\mcaP\mcaT^\pm f\right>=\left<G\mcaP\mcaT^\pm f,(P_1+P_2)G\mcaP\mcaT^\pm f\right>.
\end{equation*}
Since $P_1+P_2$ is positive definite on $\mcaP\ell^2$,
we obtain $\mcaP\mcaT^\pm f=0$. Together with
$\mcaQ\mcaT^\pm f=0$, this yields $\mcaT^\pm f=0$,
proving \eqref{space mcaSj}.

To derive \eqref{kernel verify mcaSj key identity}, since $(F^+_0)^*=F^-_0$, we write $\mcaA^+=\mcaA^+_{R}+i\mcaA^+_I$, where $\mcaA^+_{R}$ and $\mcaA^+_I$ are the real and imaginary parts of $\mcaA^+$, respectively:
\begin{equation*}
    \mcaA^+_R=\frac{\mcaA^++\mcaA^-}{2},\qquad \mcaA^+_I=\frac{\mcaA^+-\mcaA^-}{2i}.
\end{equation*}
We first
show that $\mcaA^+_I$
is positive on $\mcaQ\ell^2$. Indeed, for $f\in\mcaQ\ell^2(\Z^2)$, using the self-adjointness of $U$, we have 
\begin{equation}\label{ImT posiff}
\left<\mcaA^+_If,f\right>=\operatorname{Im}\left<\mcaA^+f,f\right>=\operatorname{Im}\left<\mcaT^+f,f\right>=\operatorname{Im}\left<vF^+_0vf,f\right>.
\end{equation}
On the other hand, since $E^+_0vf=0$ for
$f\in\mcaQ\ell^2$, the free resolvent expansion
\eqref{R0 expan at 4} yields
\begin{equation}\label{expan of R04+ievf}
R_0(4+i\varepsilon)vf=F^+_0vf+r(\varepsilon)vf\quad \text{in}\quad \ell^{2,-\sigma}(\Z^2),\quad 0<\varepsilon\to0, 
\end{equation}
where $\|r(\varepsilon)\|_{\mcaB(\sigma,-\sigma)}=O(\varepsilon|\ln\varepsilon|)$ for some $3<\sigma\leq \beta/2$. Consequently,
\begin{equation}\label{ImvF0vff}
\left<\mcaA^+_If,f\right>=\operatorname{Im}\left<vF^+_0vf,f\right>=\lim\limits_{\varepsilon>0,\ \varepsilon\to0}\operatorname{Im}\left<vR_0(4+i\varepsilon)vf,f\right>=\lim\limits_{\varepsilon>0,\varepsilon\to0}\varepsilon\|R_0(4+i\varepsilon)vf\|^2_{\ell^2}\geq0.
\end{equation}
Thus, $\mcaA_I\geq0$ on $\mcaQ\ell^2$. Therefore, $\mcaA^+f=0$ implies that $(\mcaA^+_I)^{1/2}f=0$ by
$$\|(\mcaA^+_I)^{1/2}f\|^2=\left<\mcaA^+_If,f\right>=\operatorname{Im}\left<\mcaA^+f,f\right>=0.$$
Hence, $\mcaA^+_If=0$, i.e. $\mcaA^-f=\mcaA^+f=0$. This proves ${\rm Ker}\mcaA^+|_{\mcaQ\ell^2(\Z^2)}\subseteq{\rm Ker}\mcaA^-|_{\mcaQ\ell^2(\Z^2)}$. The reverse inclusion follows by a similar argument. Thus, $ {\rm Ker}\mcaA^+|_{\mcaQ\ell^2(\Z^2)}={\rm Ker}\mcaA^-|_{\mcaQ\ell^2(\Z^2)}$. 

It remains to prove $\mcaT^+\mcaS_1=\mcaT^-\mcaS_1$. Denote $K_{\varepsilon}=v\operatorname{Im}R_0(4+i\varepsilon)v$. For $g\in\mcaS_1\ell^2$, we have $\mcaA^+g=0$ and thus,
by \eqref{ImT posiff}--\eqref{ImvF0vff}, $ K_{\varepsilon}\geq0$ and $\lim\limits_{\varepsilon>0,\varepsilon\to0}\left<K_{\varepsilon}g,g\right>=0$. Moreover, \eqref{expan of R04+ievf} implies $\|K_{\varepsilon}\|_{\mcaB(0,0)}\lesssim1+\varepsilon|\ln\varepsilon|$. Together with $0\leq K_{\varepsilon}\leq \|K_{\varepsilon}\|_{\mcaB(0,0)}$, we obtain
\begin{equation*}
\|K_{\varepsilon}g\|^2_{\ell^2}=\left<K^2_{\varepsilon}g,g\right>\leq\|K_{\varepsilon}\|_{\mcaB(0,0)}\left<K_{\varepsilon}g,g\right>\to0,\qquad \varepsilon\to0.
\end{equation*}
Finally, applying the free resolvent expansion in both
half-planes and using $E^\pm_0vg=0$, we derive
$$\frac{1}{2i}v(F^+_0-F^-_0)vg=\lim\limits_{\varepsilon>0,\varepsilon\to0}K_{\varepsilon}g=0.$$
Hence, $v(F^+_0-F^-_0)vg=0$, which yields
$\mcaT^+g=\mcaT^-g$. This completes the proof of
\eqref{kernel verify mcaSj key identity}.
\end{proof}

\subsection{The expansions of $M^{-1}(\omega)$ at 0}
\begin{proposition}\label{propo of inver of M at 0}
{\rm
Let $H=-\Delta+V$, where
$|V(n)|\lesssim\langle n\rangle^{-\beta}$
for some $\beta>0$.
Then, as $\omega\to0$ with $\arg\omega\in(0,2\pi)$,
the following expansions hold in $\mathcal B(0,0)$.
\begin{itemize}
\item[{\rm(1)}] If $0$ is a regular point of $H$ and $\beta>6$, then
\begin{equation}\label{asy expan of regular 0}
M^{-1}(\omega)=QD_0Q+f(\omega)S+QO(\omega\ln\omega)Q+O(\omega).
\end{equation}
\item [{\rm(2)}] If $0$ is a first kind resonance of $H$ and $\beta>6$, then
\begin{align}
M^{-1}(\omega)&=-(f(\omega))^{-1}S_1D_1S_1+QD_0Q-S_1D_1S_1S-SS_1D_1S_1+(S-SS_1D_1S_1S)f(\omega)\notag\\ 
&\quad+S_1O(\omega(\ln\omega)^3)S_1+QO(\omega(\ln\omega)^2)+O(\omega(\ln\omega)^2)Q+O(\omega \ln\omega).\label{asy expan of 1st 0}
\end{align}
\item [{\rm(3)}] If $0$ is a second kind resonance of $H$ and $\beta>10$, then
\begin{equation}\label{asy expan 2nd 0}
M^{-1}(\omega)=\omega^{-1}(\ln\omega)^{-1}S_2D_2(\omega)S_2+O(\ln\omega).
\end{equation}
\item [{\rm(4)}] If $0$ is an eigenvalue of $H$ and $\beta>10$, then
\begin{equation}\label{asy expan 3rd 0}
M^{-1}(\omega)=\omega^{-1}S_3D_3S_3+\sum\limits_{j=1}^{3}\omega^{-1}(\ln\omega)^{-j}S_2T_{j} S_2+O(\omega^{-1}(\ln\omega)^{-4}).
\end{equation}
\end{itemize}
Here $T_j\in\mcaB(0,0)~(j=1,2,3)$ are independent of $\omega$, and
$$f(\omega)=(a\ln\omega+b)^{-1},\qquad a=-\frac{1}{4\pi}\|V\|_{\ell^1},\qquad b=\|V\|^{-1}_{\ell^1}\big<(T-TQD_0QT)v,v\big>.$$ 
The operators $S,D_0,D_1,D_2(\omega)$, and $D_3$
are defined as follows:
\begin{itemize}
\item $S=P-PTQD_0Q-QD_0QTP+QD_0QTPTQD_0Q;$
\vskip0.1cm
\item $D_0=(QTQ+S_1)^{-1}$ on $Q\ell^2(\Z^2)$,\qquad $D_1=(S_1TPTS_1+S_2)^{-1}$ on $S_1\ell^2(\Z^2)$;
\vskip0.1cm
\item $D_2(\omega)=(S_2vA_1vS_2+S_3+S_2vB_1vS_2(\ln\omega)^{-1})^{-1}$ on $S_2\ell^2(\Z^2)$;
    \vskip0.1cm
    \item $D_3=(S_3vB_1vS_3)^{-1}$ on $S_3\ell^2(\Z^2)$.
\end{itemize}
}
\end{proposition}
To derive these expansions, we repeatedly use the following
abstract inversion lemma.
\begin{lemma}\label{lemm of expa}
{\rm (\cite[Lemma 2.1]{JN01})} Let $\mcaH$ be a complex Hilbert space, $A$ a closed operator,
and $\mcaS$ a projection. Suppose that $A+\mcaS$ has a
bounded inverse. Then $A$ has a bounded inverse if and only if
$$\alpha:=\mcaS-\mcaS(A+\mcaS)^{-1}\mcaS$$
has a bounded inverse on $\mcaS\mcaH$. In this case,
$$A^{-1}=(A+\mcaS)^{-1}+(A+\mcaS)^{-1}\mcaS \alpha^{-1}\mcaS(A+\mcaS)^{-1}.$$
\end{lemma}
\begin{remark}\label{remark of invertibility}
{\rm Suppose that $A$ is a bounded operator on $\mcaH$ with
closed range, and let $\mcaS$ be the orthogonal projection
onto $\operatorname{Ker}A$. If
$\operatorname{Ker}A^*=\operatorname{Ker}A$, then
$A+\mcaS$ is invertible on $\mcaH$. Moreover,
$$(A+\mcaS)^{-1}\mcaS=\mcaS=\mcaS(A+\mcaS)^{-1}.$$
This criterion will be used repeatedly in the subsequent
resolvent expansions.
    }
\end{remark}
Moreover, we will also use the following lemma.
\begin{lemma}\label{ln expan lemma}
{\rm(\cite[Lemma 2.3]{JN01})} Let $A$ be an operator matrix on $\mcaH=\mcaH_1\bigoplus \mcaH_2$:
$$A=\begin{pmatrix}
a_{11} & a_{12} \\
a_{21} & a_{22}
\end{pmatrix},\quad a_{ij}:\mcaH_j\rightarrow \mcaH_i,$$
where $a_{11},a_{22}$ are closed and $a_{12}, a_{21}$ are bounded. Supposed $a_{22}$ has a bounded inverse. Then $A$ has a bounded inverse if and only if 
$$\alpha\equiv(a_{11}-a_{12}a^{-1}_{22}a_{21})^{-1}$$
exists and is bounded. Furthermore, we have
$$A^{-1}=\begin{pmatrix}
\alpha & -\alpha a_{12}a^{-1}_{22} \\[5pt]
-a^{-1}_{22}a_{21}\alpha & a^{-1}_{22}a_{21}\alpha
a_{12}a^{-1}_{22}+a^{-1}_{22}\end{pmatrix}.
$$
\end{lemma}
\vskip0.2cm
With these tools at hand, we now proceed to establish the expansions in Proposition \ref{propo of inver of M at 0}.
\begin{proof}[Proof of Proposition {\rm\ref{propo of inver of M at 0}}]
We first verify that the operators $D_j$ ( $j=0,1,2,3$), are well-defined. Recall that
\begin{align*}
    D_0&=(QTQ+S_1)^{-1}\ \ \text{on}\ \ Q\ell^2(\Z^2),\qquad D_1=(S_1TPTS_1+S_2)^{-1}\ \  \text{on}\ \  S_1\ell^2(\Z^2),\\
    D_2&=(S_2vA_1vS_2+S_3)^{-1}\ \ \text{on}\ \ S_2\ell^2(\Z^2),\qquad D_3=(S_3vB_1vS_3)^{-1}\ \  \text{on}\ \  S_3\ell^2(\Z^2).
\end{align*}
First, recall from Remark \ref{remark of QTQ} that
$QTQ$ is Fredholm and hence has closed range. Moreover, it follows from \eqref{Tstar S1=TS1} that $T^*Q=TQ$. Thus, $\operatorname{Ker}(QTQ)^*
=\operatorname{Ker}QTQ$.
By Remark \ref{remark of invertibility}, $D_0$ is
well-defined. Next, the self-adjointness of $S_1TPTS_1$ and
$S_2vA_1vS_2$, together with the finite-dimensionality
of $S_1\ell^2(\Z^2)$ and $S_2\ell^2(\Z^2)$, ensures
that $D_1$ and $D_2$ are well-defined. Finally, the invertibility of $S_3vB_1vS_3$ follows
from Lemma \ref{another chara of zero reson} and an
argument similar to that in the proof of Proposition 2.5
in \cite{CHY26}. We omit the details.
\vskip0.1cm
{\bf{(1)}} Suppose that {\bf$\bm 0$ is a regular point of $\bm H$} and that $\beta>6$. Substituting the free resolvent expansion
\eqref{free expansion at 0} with $N=0$ into
$M(\omega)=U+vR_0(\omega)v$, we obtain the following expansion in $\mcaB(0,0)$:
\begin{equation}\label{Momega}
M(\omega)=\big(a\ln\omega P+T\big)+\tilde{r}_{1}(\omega)=:\alpha(\omega)+\tilde{r}_{1}(\omega),\qquad |\omega|\rightarrow 0,\ \arg\omega\in(0,2\pi),
\end{equation}
where $a,P,T$ are as defined above, and $\|\tilde{r}_{1}(\omega)\|_{\mcaB(0,0)}=O(\omega \ln\omega).$
\vskip0.1cm
{\textbf{Step 1.}}
Using the direct sum decomposition 
\begin{equation}\label{direct sum decomp}
\ell^2(\Z^2)=P\ell^2(\Z^2)\bigoplus Q\ell^2(\Z^2),
\end{equation}
we note that $\alpha(\omega)$ is unitarily equivalent to the matrix   
$$A(\omega):=\begin{pmatrix}
a\ln\omega P +PTP & PTQ \\
QTP & QTQ
\end{pmatrix}
.$$
Thus, $\alpha(\omega)$ is invertible on $\ell^2(\Z^2)$
if and only if $A(\omega)$ is invertible on the direct sum space \eqref{direct sum decomp}. Since $0$ is a regular point of $H$, 
$QTQ$ is invertible on $Q\ell^2(\Z^2)$ by
Remark~\ref{remark of char from oper at 0}.
Hence, by Lemma~\ref{ln expan lemma},
$A(\omega)$ is invertible if and only if $\beta(\omega):=a\ln\omega P+PTP-PTQD_0QTP$ is invertible on $P\ell^2(\Z^2)$.

Since $P\ell^2(\Z^2)$ is one-dimensional and $a\ln\omega+b\neq0$, $\beta(\omega)$ is invertible on $P\ell^2(\Z^2)$ and satisfies
$$\beta^{-1}(\omega)=(a\ln\omega P+PTP-PTQD_0QTP)^{-1}=(a\ln\omega+b)^{-1}P=:f(\omega)P,$$
where
$$b=\|V\|^{-1}_{\ell^1}\left<(T-TQD_0QT)v,v\right>.$$
Consequently, $\alpha(\omega)$ is invertible on $\ell^2(\Z^2)$, with
\begin{equation*}
    \alpha^{-1}(\omega)=QD_0Q+f(\omega)(P-PTQD_0Q-QD_0QTP+QD_0QTPTQD_0Q),\qquad |\omega|\rightarrow0.
\end{equation*}
Combining this with \eqref{Momega} and applying the Neumann series, we obtain \eqref{asy expan of regular 0}:
\begin{align}\label{exan of M for regular}
\begin{split}
    M^{-1}(\omega)&=\alpha^{-1}(\omega)\Big(I+\sum\limits_{k=1}^{\infty}\big(-\tilde{r}_{1}(\omega)\alpha^{-1}(\omega)\big)^k\Big)\\
&=QD_0Q+f(\omega)S+QO(\omega\ln\omega)Q+O(\omega),\qquad |\omega|\rightarrow0.
\end{split}
\end{align}
\vskip0.1cm
{\bf{(2)}} Suppose that {\bf$\bm 0$ is a first kind resonance of $\bm H$} and that $\beta>6$. By Remark \ref{remark of char from oper at 0}, $QTQ$ is not invertible on $Q\ell^2(\Z^2)$ but $S_1TPTS_1$ is invertible on $S_1\ell^2(\Z^2)$. 
Since $QTQ+S_1$ is invertible on $Q\ell^2(\Z^2)$,  applying the argument in {\textbf{Step 1}} to $M(\omega)+S_1$, we obtain \eqref{exan of M for regular} for sufficiently small $|\omega|$. 
\vskip0.1cm
{\textbf{Step 2.}}
Define
\begin{equation}\label{defin of M1}
    M_1(\omega):=S_1-S_1\big(M(\omega)+S_1\big)^{-1}S_1.
\end{equation}
By Lemma~\ref{lemm of expa}, $M(\omega)$ is invertible
on $\ell^2(\Z^2)$ if and only if $M_1(\omega)$ is
invertible on $S_1\ell^2(\Z^2)$, in which case
\begin{equation}\label{rela inver of M and M1}
    M^{-1}(\omega)=(M(\omega)+S_1)^{-1}\Big(I+S_1M^{-1}_1(\omega)S_1(M(\omega)+S_1)^{-1}\Big).
\end{equation}
Using
$$S_1Q=S_1=QS_1,\quad S_1D_0=S_1=D_0S_1,\quad PQ=0=QP,$$
we obtain
\begin{equation*}
 M_1(\omega)=-f(\omega)\Big(S_1TPTS_1+\big(f(\omega)\big)^{-1}S_1O(\omega \ln\omega)S_1+S_1O(\omega \ln\omega)S_1\Big),\qquad |\omega|\rightarrow0.
\end{equation*}
Since $S_1TPTS_1$ is invertible on $S_1\ell^2(\mathbb Z^2)$, it follows that $M_1(\omega)$ is invertible on $S_1\ell^2(\Z^2)$ and 
\begin{equation}\label{expan of M1 1st}
    M^{-1}_1(\omega)=-\big(f(\omega)\big)^{-1}D_1+a^2D_1O(\omega(\ln\omega)^3)D_1+D_1O(\omega (\ln\omega)^2)D_1,\quad |\omega|\rightarrow0.
\end{equation}
Here we have used  $D_1S_1=D_1=S_1D_1$.
Thus, substituting the expansion of $(M(\omega)+S_1)^{-1}$ and \eqref{expan of M1 1st} into \eqref{rela inver of M and M1}, we obtain \eqref{asy expan of 1st 0}.
\vskip0.1cm
{\bf{(3)}} Suppose that {\bf$\bm 0$ is a second kind resonance of $\bm H$} and that $\beta>10$. By Remark \ref{remark of char from oper at 0}, $S_1TPTS_1$ is not invertible on $S_1\ell^2(\Z^2)$ but $S_2vA_1vS_2$ is invertible on $S_2\ell^2(\Z^2)$. 
Taking $N=1$ in \eqref{free expansion at 0} and
repeating the argument in {\textbf{Step~1}}, we obtain
\begin{equation}\label{inver of M plus S1}
(M(\omega)+S_1)^{-1}=b_1+b_2f(\omega)+b_3\omega \ln\omega+b_4\omega+b_5\omega f(\omega)+b_6\omega(f(\omega))^2+b_7\omega^2(\ln\omega)^2+O(\omega^2\ln\omega),
\end{equation}
where $b_1=QD_0Q$, $b_2=S$, $b_3=-QD_0QvA_1vQD_0Q$ and 
\begin{align*}
 b_4&=-\frac{1}{a}\big(QD_0QvA_1vS+SvA_1vQD_0Q\big)-QD_0QvB_1vQD_0Q;\\
  b_5&=\frac{b}{a}\big(QD_0QvA_1vS+SvA_1vQD_0Q\big)-\big(QD_0QvB_1vS+SvB_1vQD_0Q\big)-\frac{1}{a}SvA_1vS;\notag\\
  b_6&=Sv\big(\frac{b}{a}A_1-B_1\big)vS,\qquad b_7=QD_0Q(vA_1vQD_0Q)^2.\notag
\end{align*}
Substituting \eqref{inver of M plus S1} into
\eqref{defin of M1}, we obtain
\begin{align}\label{rel M1 and tutaM1}
\begin{split}
M_1(\omega)&=-f(\omega)\Big(S_1TPTS_1+c_1\omega \ln\omega(f(\omega))^{-1}+c_2\omega(f(\omega))^{-1}+c_3\omega+c_4\omega f(\omega)\\
&\quad+c_5\omega^2(\ln\omega)^3+S_1O(\omega^2(\ln\omega)^2)S_1\Big),\\
&=:-f(\omega)\widetilde{M}_1(\omega),
\qquad |\omega|\rightarrow0,
\end{split}
\end{align}
where 
$$c_j=S_1b_{j+2}S_1,\quad 1\leq j\leq 4,\quad c_5=aS_1b_7S_1.$$
Since $S_1TPTS_1$ is not invertible on $S_1\ell^2(\Z^2)$,
we need to analyze the invertibility of
$\widetilde{M}_1(\omega)$ further. 
\vskip0.1cm
{\textbf{Step 3.}}
Since $S_1TPTS_1+S_2$ is invertible on $S_1\ell^2(\Z^2)$, $\widetilde{M}_1(\omega)+S_2$ is also invertible
as $|\omega|\to0$, with 
\begin{align}\label{inver of M1tuta plus S2}
\begin{split}
\big(\widetilde{M}_1(\omega)+S_2\big)^{-1}&=D_1+d_1\omega \ln\omega (f(\omega))^{-1}+d_2\omega (f(\omega))^{-1}+d_3\omega +d_4 \omega f(\omega)\\
&\quad+d_5\omega^2(\ln\omega)^4+d_6\omega^2(\ln\omega)^3+D_1O(\omega^2(\ln\omega)^2)D_1,\quad |\omega|\rightarrow0,
\end{split}
\end{align}
where 
\begin{equation*}
    d_j=-D_1c_jD_1,\quad 1\leq j\leq4.
\end{equation*}
Define $$M_2(\omega):=S_2-S_2\big(\widetilde{M}_1(\omega)+S_2\big)^{-1}S_2.$$
By Lemma~\ref{lemm of expa},
$\widetilde M_1(\omega)$ is invertible on
$S_1\ell^2(\Z^2)$ if and only if $M_2(\omega)$ is
invertible on $S_2\ell^2(\Z^2)$, in which case
\begin{equation}\label{rela inver of tutaM1 and M2}
   \widetilde{ M}^{-1}_1(\omega)=(\widetilde{M}_1(\omega)+S_2)^{-1}\Big(I+S_2M^{-1}_2(\omega)S_2(\widetilde{M}_1(\omega)+S_2)^{-1}\Big).
\end{equation}
Using 
\begin{equation*}
S_2D_j=S_2=D_jS_2\ (j=0,1),\quad S_2S_1=S_2=S_1S_2,\quad S_2Q=S_2=QS_2,\quad SS_2=0=S_2S,
\end{equation*}
we derive 
\begin{align}
 M_2(\omega)&=-\omega \ln\omega (f(\omega))^{-1}\Big(S_2vA_1vS_2+S_2vB_1vS_2(\ln\omega)^{-1}+S_2d_5S_2\omega (\ln\omega)^3f(\omega)\notag\\
&\quad+S_2d_6S_2\omega(\ln\omega)^2f(\omega)+S_2O(\omega )S_2\Big),\label{rela betwe M2 and M2tuta}\\
&=:-\omega \ln\omega (f(\omega))^{-1}\widetilde{M}_2(\omega),
\qquad |\omega|\rightarrow0.\notag
\end{align}
Since $S_2vA_1vS_2$ is invertible on $S_2\ell^2(\Z^2)$, $\widetilde{M}_2(\omega)$ is invertible on $S_2\ell^2(\Z^2)$ as $|\omega|\rightarrow0$ and 
\begin{equation}\label{inverse of Mtuta2}
\widetilde{M}^{-1}_2(\omega)=D_2(\omega)+D_2O(\omega(\ln\omega)^2)D_2.
\end{equation}
Consequently, 
\begin{equation}\label{inverse of M2}
  M^{-1}_2(\omega)=-\omega^{-1}(\ln\omega)^{-1}f(\omega)D_2(\omega)+D_2O(1)D_2,\qquad |\omega|\rightarrow0. 
\end{equation}
Combining \eqref{inver of M1tuta plus S2},  \eqref{inverse of M2}, \eqref{rela inver of tutaM1 and M2} and \eqref{rel M1 and tutaM1}, we obtain 
\begin{equation*}
    M^{-1}_1(\omega)=\omega^{-1}(\ln\omega)^{-1}S_2D_2(\omega)S_2+D_1O(\ln\omega),\qquad |\omega|\rightarrow0.
\end{equation*}
This, together with \eqref{inver of M plus S1} and \eqref{rela inver of M and M1}, gives \eqref{asy expan 2nd 0}.
\vskip0.1cm
{\bf{(4)}} Suppose that {\bf$\bm 0$ is an eigenvalue of $\bm H$} and that $\beta>10$. By Remark \ref{remark of char from oper at 0}, $S_2vA_1vS_2$ is not invertible on $S_2\ell^2(\Z^2)$. We continue the reduction of $\widetilde{M}_2(\omega) $ in {\textbf{Step 3}}. Since $S_2vA_1vS_2+S_3$ is invertible on $S_2\ell^2(\Z^2)$, it follows that $\widetilde{M}_2(\omega)+S_3$ is invertible on $S_2\ell^2(\Z^2)$ and has the expansion \eqref{inverse of Mtuta2}. 
\vskip0.1cm
{\textbf{Step 4.}}
Define
$$M_3(\omega):=S_3-S_3\big(\widetilde{M}_2(\omega)+S_3\big)^{-1}S_3.$$
Note that as $|\omega|\rightarrow0$, 
$$
  D_2(\omega)=(S_2vA_1vS_2+S_3+S_2vB_1vS_2(\ln\omega)^{-1})^{-1}=D_2+\sum\limits_{k=1}^{\infty}(-1)^k(D_2S_2vB_1vS_2)^kD_2(\ln\omega)^{-k}.  
$$
Combining \eqref{inverse of Mtuta2} (with $\widetilde{M}_2(\omega)$ replaced by $\widetilde{M}_2(\omega)+S_3$), 
$S_3D_2=S_3=D_2S_3$ and $S_3S_2=S_3=S_2S_3$, yields
\begin{equation}\label{defin of M3}
 M_3(\omega)=(\ln\omega)^{-1}\Big(S_3vB_1vS_3+\sum\limits_{k=1}^{\infty}\underbrace{(-1)^kS_3(D_2S_2vB_1vS_2)^{k+1}S_3}_{:=h_k}(\ln \omega)^{-k}+S_3O(\omega (\ln\omega)^3)S_3\Big).
\end{equation}
Since 
$S_3vB_1vS_3$ is  invertible on $S_3\ell^2(\Z^2)$, we have 
\begin{equation}\label{inver of M3}
M^{-1}_3(\omega)=D_3\ln\omega+g_1+g_2(\ln\omega)^{-1}+g_3(\ln\omega)^{-2}+D_3O((\ln\omega)^{-3})D_3,\quad |\omega|\rightarrow0,
\end{equation}
where $g_1=-D_3h_1D_3$ and
\begin{equation*}
g_2=\big((D_3h_1)^2-D_3h_2\big)D_3,\quad g_3=-\big(D_3h_3-D_3h_1D_3h_2-D_3h_2D_3h_1+(D_3h_1)^3\big)D_3.
\end{equation*}
Lemma~\ref{lemm of expa} now implies that
$\widetilde M_2(\omega)$ is invertible on
$S_2\ell^2(\Z^2)$, with 
\begin{equation*}
\widetilde{M}^{-1}_2(\omega)=(\widetilde{M}_2(\omega)+S_3)^{-1}\Big(I+S_3M^{-1}_3(\omega)S_3(\widetilde{M}_2(\omega)+S_3)^{-1}\Big).  
\end{equation*}
Substituting the expansions of
$\bigl(\widetilde M_2(\omega)+S_3\bigr)^{-1}$
and $M_3^{-1}(\omega)$ into this identity gives 
\begin{equation*}
\widetilde{M}^{-1}_2(\omega)=S_3D_3S_3\ln\omega+t_1+t_2(\ln\omega)^{-1}+t_3(\ln\omega)^{-2}+D_2O((\ln\omega)^{-3})D_2,\qquad |\omega|\rightarrow0.
\end{equation*}
Combining this with \eqref{rela betwe M2 and M2tuta}
and proceeding as in {\rm (3)}, we obtain
\eqref{asy expan 3rd 0}.
\end{proof}
\subsection{The expansions of $M^{-1}(\omega)$ at 4}
For convenience, we write
\[
M^\pm(4+\omega):=M(4+\omega),
\qquad \pm\operatorname{Im}\omega>0.
\]
The corresponding expansions are stated below.
\begin{proposition}\label{propo of inverse of M at 4} 
{\rm
Let $H=-\Delta+V$, where
$|V(n)|\lesssim\langle n\rangle^{-\beta}$
for some $\beta>6$. Then, as $\omega\to0$ with
$\arg\omega\in(-\pi,\pi)$ and $\pm\operatorname{Im}\omega>0$,
the following expansions hold in $\mathcal B(0,0)$:
\begin{itemize}
\item[{\rm(1)}] If $4$ is a regular point of $H$, then
\begin{equation*}
\big(M^{\pm}(4+\omega)\big)^{-1}=\mcaQ\mcaD^\pm_0\mcaQ+g^\pm(\omega)\mcaS^\pm(\omega)+\mcaQ O(\omega\ln\omega)\mcaQ+O(\omega).
\end{equation*}
\item [{\rm(2)}] If $4$ is a resonance of $H$, then
\begin{align*}
\begin{split}
\big(M^{\pm}(4+\omega)\big)^{-1}&=-(g^\pm(\omega))^{-1}\mcaS_1\mcaD^\pm_1(\omega)\mcaS_1+\mcaQ \mcaD^\pm_0\mcaQ-\mcaS_1\mcaD^\pm_1(\omega)\mcaS_1\mcaS^{\pm}(\omega)-\mcaS^\pm(\omega)\mcaS_1\mcaD^\pm_1(\omega)\mcaS_1\\
&\quad+g^\pm(\omega)\mcaS^\pm(\omega)(I-\mcaS_1\mcaD^\pm_1(\omega)\mcaS_1\mcaS^\pm(\omega))+\mcaS_1O(\omega(\ln\omega)^3)\mcaS_1\\
&\quad+\mcaQ O(\omega(\ln\omega)^2)+O(\omega(\ln\omega)^2)\mcaQ+O(\omega \ln\omega).
\end{split}
\end{align*}
\end{itemize}
Here $g^{\pm}(\omega)=\big(\mp \frac{i}{4\pi}\|V\|_{\ell^1}\ln\omega\big)^{-1}$, and  $\mcaD^\pm_0,\mcaS^\pm(\omega),\mcaD^\pm_1(\omega)$ are given as follows:
\begin{itemize}
    \item $\mcaD^\pm_0=(\mcaQ\mcaT^\pm\mcaQ+\mcaS_1)^{-1}$ on $\mcaQ\ell^2(\Z^2)$;
    \vskip0.1cm
    \item $\mcaS^\pm(\omega)=(I-\mcaQ\mcaD^\pm_0\mcaQ\mcaT^\pm \mcaP)\big(I+g^\pm(\omega)G^\pm_{\mcaP}\big)^{-1}G(I-\mcaP\mcaT^\pm \mcaQ\mcaD^\pm_0\mcaQ)$;
    \vskip0.1cm
\item$G^\pm_{\mcaP}=G(\mcaP\mcaT^\pm\mcaP-\mcaP\mcaT^\pm\mcaQ\mcaD^\pm_0\mcaQ\mcaT^\pm\mcaP)$,\qquad $\mcaD^\pm_1(\omega)=(\mcaS_1\mcaS^\pm(\omega)\mcaS_1)^{-1}$ on $\mcaS_1\ell^2(\Z^2)$.
\end{itemize}
}
\end{proposition}

\begin{remark}\label{remark S23}
{\rm The above expansions simplify when $v_1$ and $v_2$ are
linearly dependent. In this case, $v_1=\pm v_2$, so that
$\mcaP=P_1=P_2$ and $G=\frac12\mcaP$.
Since $\mcaP\ell^2(\Z^2)$ is one-dimensional, the
finite-dimensional inversion reduces to a scalar calculation,
yielding expansions of the same form as the corresponding
expansions at $0$.
\vskip0.1cm
Interestingly, the linear dependence of $v_1$ and $v_2$ is determined entirely by the support of $V$. Let
$$\mcaE:=\{n=(n_1,n_2)\in\Z^2:n_1+n_2{\rm\ is\ even}\},\qquad \mcaO:=\{n=(n_1,n_2)\in\Z^2:n_1+n_2{\rm\ is\ odd}\}.$$
Then one can verify the following:
\begin{itemize}
\item [(i)]If $\operatorname{supp}V\subseteq \mcaE$ (resp. $\mcaO$), then $v_1=v_2$ (resp. $v_1=-v_2$).
\item [(ii)] If $\operatorname{supp}V=\mcaE_0\cup\mcaO_0$, where $\varnothing\neq\mcaE_0\subseteq\mcaE$ and $\varnothing\neq\mcaO_0\subseteq\mcaO$, then $v_1$ and $v_2$ are linearly independent.
\end{itemize}
 }   
\end{remark}
\begin{proof}[Proof of Proposition {\rm\ref{propo of inverse of M at 4}}]
First, the Fredholm property of $\mcaQ\mcaT^\pm\mcaQ$,
together with \eqref{kernel verify mcaSj key identity}
and Remark \ref{remark of invertibility}, implies that
$\mcaD^\pm_0$ is well-defined. In the resonance case, $\mcaS_2=0$. By \eqref{space mcaSj}, $\mcaS_1\mcaT^\pm \mcaP G\mcaP\mcaT^{\pm}\mcaS_1$ has trivial kernel on
the finite-dimensional space $\mcaS_1\ell^2(\Z^2)$
and is therefore invertible. Using 
$\mcaP\mcaS_1=0=\mcaS_1\mcaP$ and $\mcaD^\pm_0\mcaS_1=\mcaS_1=\mcaS_1\mcaD^\pm_0$, we obtain
\begin{equation*}
\mcaS_1\mcaS^\pm(\omega)\mcaS_1=\mcaS_1\mcaT^\pm \mcaP G\mcaP\mcaT^{\pm}\mcaS_1+O(g^\pm(\omega)).
\end{equation*}
Since $g^\pm(\omega)\to0$ as $\omega\to0$, it follows that
$\mcaD^\pm_1(\omega)$ is well-defined. 
\vskip0.1cm
We now derive the expansions. Taking $N=0$ in
\eqref{R0 expan at 4} and using $\beta>6$, we obtain
\begin{equation*}
M^\pm(4+\omega)+\mcaS_1=\big(c^\pm\ln\omega( P_1+P_2)+\mcaT^\pm+\mcaS_1\big)+\widetilde{\mcaE}_{1}(\omega)=:\eta_\pm(\omega)+\widetilde{\mcaE}_{1}(\omega),
\end{equation*}
where $c^\pm=\mp\frac{i}{4\pi}\|V\|_{\ell^1}$ and
$\|\widetilde{\mcaE}_1(\omega)\|_{\mcaB(0,0)}
=O(|\omega\ln\omega|)$ as $|\omega|\to0$, with
$\pm\operatorname{Im}\omega>0$ and $\arg\omega\in(-\pi,\pi)$.
We invert $\eta_\pm(\omega)$ by the same block argument used
for $\alpha(\omega)$ in the proof of
Proposition \ref{propo of inver of M at 0}.
Unlike the one-dimensional space $P\ell^2(\Z^2)$ at the threshold $0$,
$\mcaP\ell^2(\Z^2)$ may be two-dimensional.
We therefore factor out only the scalar factor $(\ln\omega)^{-1}$,
leaving the remaining finite-dimensional inverse in
$\mcaS^\pm(\omega)$. This yields 
\begin{equation*}
\eta^{-1}_{\pm}(\omega)=\mcaQ\mcaD^\pm_0\mcaQ+g^\pm(\omega)\mcaS^\pm(\omega),\quad |\omega|\rightarrow0,\ \pm\operatorname{Im}\omega>0,\ \arg\omega\in(-\pi,\pi), 
\end{equation*}
with $g^\pm(\omega)$ and $\mcaS^\pm(\omega)$ as defined above. The remaining steps are analogous to those in the same
proposition \ref{propo of inver of M at 0}, and we omit the details.
\end{proof}

\section{Proof of the Jensen--Kato type time-decay estimates}\label{sec of proof of main-theo}
In this section, we prove the Jensen--Kato type time-decay estimates for the discrete Schr\"odinger equation on $\Z^2$ stated in Theorem \ref{weighted decay theorem}. We begin with the following limiting absorption principle.
\begin{lemma}\label{LAP-theorem}{\rm(\cite[Theorem C.1]{CHY26})} 
{\rm
Let $H=-\Delta+V$, where $V(n)$ is real-valued and $|V(n)|\lesssim \left<n\right>^{-\beta}$ for some $\beta>2$ and $\mcaI=(0,4)\cup(4,8)$. Let $[\beta]$ denote the greatest integer not exceeding $\beta$. Then the following statements hold.
\begin{itemize}
\item [{\rm(i)}] The point spectrum $\sigma_p(H)\cap\mcaI$ is discrete, each eigenvalue has finite multiplicity, and the singular continuous spectrum $\sigma_{sc}(H)=\varnothing$.
\vskip0.2cm
\item [{\rm(ii)}] Let $j\in\left\{0,\cdots,[\beta]-2\right\}$ and $\sigma>j+\frac{1}{2}$. Then the norm limits
\begin{equation}\label{boundary value}
   \frac{d^{j}}{d\lambda^j}(\mcaR^{\pm}_V(\lambda))=\lim\limits_{\varepsilon\downarrow0}R^{(j)}_V(\lambda\pm i\varepsilon) \quad {\rm in} \quad \mathcal{B}(\sigma,-\sigma)
    \end{equation}
exist and are norm-continuous on $\mcaI\setminus\sigma_p(H)$, where $R^{(j)}_{V}(\omega)$ denotes the $j$-th derivative of $R_{V}(\omega)$.
\end{itemize}
}
\end{lemma}
By Remark~\ref{remark of embedded eigenvalue},
$\sigma_p(H)\cap\mcaI=\varnothing$.
Hence, the boundary values and their derivatives in
Lemma~\ref{LAP-theorem} exist throughout $\mcaI$.
In particular, $\mcaR^\pm(\lambda)\in\mcaB(\sigma,-\sigma)$ for any $\sigma>1/2$ and $\lambda\in(0,4)\cup(4,8)$.
\vskip0.1cm
We next establish a stationary representation of the
evolution group. Let $\mcaR_V(\lambda):=(\mcaR_V^{+}-\mcaR_V^{-})(\lambda)$. Under the assumption of Theorem \ref{weighted decay theorem},
combining Lemma \ref{LAP-theorem} with Theorem \ref{Main theorem}
and adapting the argument used in the three-dimensional case \cite[Appendix C.2]{CHY26},
we obtain the following stationary representation:
\begin{equation}\label{expre of eitHpac}
   e^{-itH}P_{ac}(H)=\frac{1}{2\pi i}\sum\limits_{k=1}^{2}\int_{4(k-1)}^{4k}e^{-it\lambda}\mcaR_V(\lambda)d\lambda.
\end{equation}
Fix $0<\delta<\frac{1}{2}\lambda_0\ll1$ and choose a smooth partition of unity $\xi_1(\lambda)
+\xi_2(\lambda)
+\xi_3(\lambda)=1$ on $[0,4]$ such that
$$\operatorname{supp}\xi_1\subseteq[0,2\delta),\quad \operatorname{supp}\xi_2\subseteq[\delta,4-\delta],\quad \operatorname{supp}\xi_3\subseteq(4-2\delta,4].$$ 
Making the substitution $\lambda=4k-u$ in each integral of \eqref{expre of eitHpac} and inserting the partition of unity, we derive
\begin{equation*}
   2\pi ie^{-itH}P_{ac}(H)=\sum\limits_{k=1}^{2} \sum\limits_{j=1}^{3} \int_{0}^{4}e^{-it(4k-u)}\xi_j(u)\mcaR_V(4k-u)du.
\end{equation*}
Define $\xi^+_1(\lambda):=\xi_3(4-\lambda)$. The substitution $u=4-\lambda$ in the term involving $\xi_3$ gives
\begin{equation*}
    \int_{0}^{4}e^{-it(4k-u)}\xi_3(u)\mcaR_V(4k-u)du=\int_{0}^{4}e^{-it(4(k-1)+\lambda)}\xi^+_1(\lambda)\mcaR_V(4(k-1)+\lambda)d\lambda.
\end{equation*}
Combining these identities, we obtain the decomposition 
\begin{equation*}
2\pi ie^{-itH}P_{ac}(H)=\mcaG(t)+ \sum\limits_{j=0}^{2}\mcaD_j(t),
\end{equation*}
where
\begin{align}\label{gt and Djt}
\begin{split}
\mcaG(t)&=\sum\limits_{k=1}^2\int_{0}^{4}e^{-it(4k-\lambda)}\xi_2(\lambda)\mcaR_V(4k-\lambda)d\lambda,\\
\mcaD_0(t)&=\int_{0}^4e^{-it\lambda}\xi^+_1(\lambda)\mcaR_V(\lambda)d\lambda,\qquad \mcaD_2(t)=\int_0^4 e^{-it(8-\lambda)}\xi^-_1(\lambda)\mcaR_V(8-\lambda)d\lambda, \\
\mcaD_1(t)&=\sum\limits_{\pm}\int_{0}^4e^{-it(4\pm\lambda)}\xi^{\pm}_1(\lambda)\mcaR_V(4\pm\lambda)d\lambda,\quad \xi^+_1(\lambda):=\xi_3(4-\lambda),\quad \xi^-_1(\lambda):=\xi_1(\lambda).\\
\end{split}
\end{align}
The proof of Theorem \ref{weighted decay theorem} therefore reduces to establishing the decay estimates for $\mcaG(t)$ and $\{\mcaD_j(t)\}_{j=0}^2$.
\begin{proposition}\label{propo of estimate of G and Dj}
 {\rm
 Under the assumptions on $H$ and $V$ in Theorem {\rm\ref{weighted decay theorem}}, the following statements hold.
\vskip0.1cm
{\bf(1) Estimate for $\mcaG(t)$.}
\vskip0.1cm
For any $s>\frac{5}{2}$, we have
$\|\mcaG(t)\|_{\mathcal{B}(s,-s)} = O(t^{-2})$ as $t\rightarrow+\infty$.
\vskip0.2cm
{\bf(2) Estimates for $\mcaD_0(t)$ and $\mcaD_2(t)$.} For $k=0,2$, as $t\to+\infty$, we have
\begin{equation}\label{estimate of Dk}
    \|\mcaD_{k}(t)\|_{\mcaB(s,-s)}=\begin{cases}
        O(t^{-1}(\ln t)^{-2}),&4k~\text{is a regular point of}~ H\\
        O(t^{-1}),&4k~\text{is a first kind resonance of}~H\\
        O((\ln t)^{-1}),&4k~\text{is a second kind resonance or an eigenvalue of}~H
    \end{cases},
\end{equation}
with $s>3$ in the regular and first kind resonance cases, and $s>5$ in the second kind resonance and eigenvalue cases. 
\vskip0.2cm
{\bf(3) Estimate for $\mcaD_1(t)$.} For any $s>3$, the following estimates hold as $t\to+\infty$:
\begin{equation}\label{estimate of D1}
\|\mcaD_1(t)\|_{\mcaB(s,-s)}=\begin{cases}
    O(t^{-1}(\ln t)^{-2}),&4~\text{is a regular point of}~ H\\
    O(t^{-1}),&4~\text{is a resonance of}~ H
    \end{cases}.
\end{equation}
}
\end{proposition}
We remark that the estimate for $\mcaG(t)$ follows as in
\cite[Proposition~3.2]{CHY26}, since the resolvent is
twice continuously differentiable on $\operatorname{supp}\xi_2$ and the boundary terms vanish after
two integrations by parts. The main difficulty therefore lies in
estimating $\{\mcaD_j(t)\}_{j=0}^2$.
To this end, using Theorem \ref{Main theorem}
and Lemma \ref{LAP-theorem}, we first derive the
asymptotic expansions of the boundary values
$\mcaR_V^\pm(\lambda)$ near the thresholds
$0$, $4$ and $8$.
\begin{lemma}\label{lema of resol expan at 0 and 4}
{\rm
Let $H=-\Delta+V$, where
$|V(n)|\lesssim\langle n\rangle^{-\beta}$
for some $\beta>0$, and fix $0<\lambda_0\ll1$. 
\vskip0.1cm
\noindent (1) For $k\in\{0,2\}$, define 
$$f^{\pm}_k(\lambda)=\big(a_k\varphi^\pm_k(\lambda)+b_k\big)^{-1},\qquad  \varphi^\pm_2(\lambda)=\varphi^{\mp}_0(\lambda),$$
where $a_k,b_k\in\C$, $\varphi^+_0(\lambda)=\ln\lambda$ and $\varphi^-_0(\lambda)=\ln\lambda+2\pi i$. Then the following statements hold for $k\in\{0,2\}$.
\vskip0.1cm
\begin{itemize}
\item[{\rm(i)}] If $\beta>6$, then for any $s>3$,
the following expansions hold in $\mcaB(s,-s)$
for $0<\lambda<\lambda_0$:
\begin{equation*}
\mcaR^\pm_V(4k+(-1)^{\frac{k}{2}}\lambda)=\begin{cases}
\A^{k}_0+\A^k_1f^{\pm}_k(\lambda)+O(\lambda (\ln\lambda)^2),& 4k~\text{is a regular point of}~H\\
\A^k_2\varphi^\pm_k(\lambda)+\A^k_3+\A^k_4f^{\pm}_k(\lambda)+O(\lambda (\ln\lambda)^3),&4k~\text{is a first kind resonance of}~H
\end{cases}.
\end{equation*}
\item [{\rm(ii)}] If $\beta>10$, then for any $s>5$,
the following expansions hold in $\mcaB(s,-s)$
for $0<\lambda<\lambda_0$:
\begin{equation*}
\mcaR^\pm_V(4k+(-1)^{\frac{k}{2}}\lambda)=\begin{cases}
    \frac{\A^k_5}{\lambda\varphi^\pm_k(\lambda)}+O(\lambda^{-1} (\ln\lambda)^{-2}),&4k~\text{is a second kind resonance of}~H\\
    \frac{(-1)^{\frac{k}{2}+1}}{\lambda}\mcaP_{4k}+\frac{\A^k_6}{\lambda\varphi^\pm_k(\lambda)}+O(\lambda^{-1} (\ln\lambda)^{-2}),&4k~\text{is an eigenvalue of}~H
\end{cases}.
\end{equation*}
\end{itemize}
(2) If $\beta>6$, then for any $s>3$,
the following expansions hold in $\mcaB(s,-s)$
for $0<\lambda<\lambda_0$:
\begin{align*}
\mcaR^\pm_V(4+\lambda)&=\begin{cases}
\B^\pm_0+\B^\pm_1(\ln\lambda)^{-1}+O((\ln\lambda)^{-2}),& 4~\text{is a regular point of}~H\\
\B^\pm_2\ln\lambda+\B^\pm_3+\B^\pm_4(\ln\lambda)^{-1}+O((\ln\lambda)^{-2}),&4~\text{is a resonance of}~H
\end{cases},\\
\mcaR^\pm_V(4-\lambda)&=\begin{cases}
\B^\pm_0+\B^\pm_1(\ln\lambda\pm i\pi)^{-1}+O((\ln\lambda)^{-2}),&4~\text{is a regular point of}~H\\
\B^\pm_2(\ln\lambda\pm i\pi)+\B^\pm_3+\B^\pm_4(\ln\lambda\pm i\pi)^{-1}+O((\ln\lambda)^{-2}),&4~\text{is a resonance of}~H
\end{cases}.
\end{align*} 
}
\end{lemma}
As shown above, unlike in the three-dimensional
case, where the amplitudes involve only powers of $\lambda$,
the logarithmic singularities in the two-dimensional
resolvent expansions give rise to logarithmically weighted
amplitudes, requiring a more delicate analysis of the
corresponding oscillatory integrals. We therefore establish
the following estimates.
\begin{lemma}\label{decay lemma}Let $0<\delta<\frac{1}{2}\lambda_0\ll1$ and $\xi^\pm_1(\lambda)$ be as above. Let $k\in\{0,1\}$ and $j\in\{-1,0,1\}$, and define  
\begin{equation*}
I^{\pm}_k(t)=\int_{0}^{2\delta}e^{\mp it\lambda}\xi^\pm_1(\lambda)\lambda^{-k}(\ln\lambda)^{-2}d\lambda,\qquad \mcaI_j(t)=\sum\limits_{\pm}\int_{0}^{2\delta}e^{\mp it\lambda}\xi^{\pm}_1(\lambda)(\ln \lambda)^{j}d\lambda.
\end{equation*}
Then the following decay estimates hold as $t\to+\infty$:
\begin{equation}\label{estimate for Ipmk}
|I^{\pm}_k(t)|=\begin{cases}
    O(t^{-1}(\ln t)^{-2}),&k=0\\
    O((\ln t)^{-1}),&k=1
\end{cases},\qquad\qquad|\mcaI_j(t)|=\begin{cases}
        O(t^{-1}(\ln t)^{-2}),&j=-1\\
        O(t^{-2}),&j=0\\
        O(t^{-1})&j=1
    \end{cases}.
\end{equation}
\end{lemma}
The proof of this lemma will be deferred in the end of this section. We now prove Proposition \ref{propo of estimate of G and Dj}.
\begin{proof}[Proof of Proposition {\rm\ref{propo of estimate of G and Dj}}] Since the estimate for $\mcaD_2(t)$ follows by the same
argument as that for $\mcaD_0(t)$, we only prove the
estimates for $\mcaD_0(t)$ and $\mcaD_1(t)$. 
Write $\mcaR=\mcaR_V^+-\mcaR_V^-$ and set $\mcaR_{f,g}(\lambda)=\langle\mcaR(\lambda)f,g\rangle$ for unit vectors $f,g$ in $\ell^{2,s}(\Z^2)$.
Since $\operatorname{supp}\xi^\pm_1\subseteq[0,2\delta)$, \eqref{gt and Djt} gives
\begin{equation}\label{expre of norm of Dj}
\|\mcaD_j(t)\|_{\mcaB(s,-s)}=\sup\limits_{f,g}|\left<\mcaD_j(t)f,g\right>|=\begin{cases}
\sup\limits_{f,g}\big|\int_{0}^{2\delta}e^{-it\lambda}\xi^+_1(\lambda)\mcaR_{f,g}(\lambda)d\lambda\big|,&j=0\\
\sup\limits_{f,g}\big|\sum\limits_{\pm}\int_{0}^{2\delta}e^{\mp it\lambda}\xi^{\pm}_1(\lambda)\mcaR_{f,g}(4\pm\lambda)d\lambda\big|,&j=1
\end{cases}.
\end{equation}
By Lemma~\ref{LAP-theorem}(ii), the functions $\mcaR_{f,g}(\lambda)$ and
$\mcaR_{f,g}(4\pm\lambda)$ are $C^2$ for $0<\lambda\leq2\delta$.
For $E\in\{\lambda,4-\lambda,4+\lambda\}$ and $k=0,1,2$, we have
\begin{equation}\label{estimate of Rfg}
|\partial_E^k\mcaR_{f,g}(E)|
=|\langle(\partial_E^k\mcaR)(E)f,g\rangle|
\leq\|(\partial_E^k\mcaR)(E)\|_{\mcaB(s,-s)},\qquad 0<\lambda\leq2\delta,
\end{equation}
uniformly in the unit vectors $f,g$. We therefore examine the resolvent jump near $0$ and $4$.
\vskip0.1cm
(1) To estimate $\mcaD_0(t)$, we use Lemma~\ref{lema of resol expan at 0 and 4}. For $0<\lambda<2\delta<\lambda_0$, we have in $\mcaB(s,-s)$
\begin{equation*}
\mcaR(\lambda)=\begin{cases}
O((\ln\lambda)^{-2}),&0~\text{is a regular point of}~H\\
        -2\pi i\A^0_2+O((\ln\lambda)^{-2}),&0~\text{is a first kind resonance of}~H\\
      O(\lambda^{-1}(\ln\lambda)^{-2}),&0~\text{is a second kind resonance or an eigenvalue of}~H  
    \end{cases}
\end{equation*}
for $s>3$ in the regular and first kind resonance cases, and $s>5$ in the second kind resonance and eigenvalue cases. Hence, combining \eqref{expre of norm of Dj} and \eqref{estimate of Rfg}, we can reduce the estimate of $\mcaD_0(t)$ to that of $I^{\pm}_k(t)$ in Lemma \ref{decay lemma} and 
\begin{equation*}
\int_{0}^{2\delta}e^{-it\lambda}\xi^+_1(\lambda)d\lambda=-it^{-1}+O(t^{-2}),\qquad t\to+\infty.
\end{equation*}
Consequently, \eqref{estimate of Dk} is established.
\vskip0.1cm
(2) For $\mcaD_1(t)$, by Lemma \ref{lema of resol expan at 0 and 4}, the following expansions hold in $\mcaB(s,-s)$ for $s>3$:
\begin{equation*}
\mcaR(4\pm\lambda)=\begin{cases}
\B_0+\B_1(\ln\lambda)^{-1}+O((\ln\lambda)^{-2}),&4~\text{is a regular point of}~H\\
\B_2\ln\lambda+\widetilde{\B}^{\pm}_3+\B_4(\ln\lambda)^{-1}+O((\ln\lambda)^{-2}),&4~\text{is a resonance of}~H
    \end{cases},
\end{equation*}
where $\B_j=\B^+_j-\B^-_j$, $\widetilde{\B}^+_3=\B_3$ and $\widetilde{\B}^-_3=i\pi(\B^+_2+\B^-_2)+\B_3.$ Therefore, the estimate for $\mcaD_1(t)$ reduces to the estimates for $I^\pm_0(t)$ and $\mcaI_j(t)$ in Lemma \ref{decay lemma}, and the desired \eqref{estimate of D1} is obtained.
\end{proof}

\begin{proof}[Proof of {\rm Lemma \ref{decay lemma}}] 
(1) For sufficiently large $t$, we have $t^{-1}<\delta$. We split $I^{\pm}_k(t)$ as
 \begin{equation*}
I^{\pm}_k(t)=\Big(\int_{0}^{\frac{1}{t}}+\int_{\frac{1}{t}}^{2\delta}\Big)e^{\mp it\lambda}\xi^\pm_1(\lambda)\lambda^{-k}(\ln\lambda)^{-2}d\lambda=:I^{\pm}_{k,1}(t)+I^{\pm}_{k,2}(t).
 \end{equation*}
It is clear that \begin{equation}\label{Ipmk1}
     \big|I^{\pm}_{k,1}(t)\big|\lesssim \int_{0}^{\frac{1}{t}}\lambda^{-k}(\ln\lambda)^{-2}d\lambda\begin{cases}
         \leq\frac{1}{t}(\ln(\frac{1}{t}))^{-2}=t^{-1}(\ln t)^{-2},&k=0\\
         =\big(-(\ln\lambda)^{-1}\big|_{0}^{\frac{1}{t}}\big)=(\ln t)^{-1},&k=1
     \end{cases}.
 \end{equation}
Note that $\xi^\pm_1(2\delta)=0$ and $\xi^\pm_1(\lambda)=1$ on $[0,\delta]$. Applying integration by parts to $I^\pm_{k,2}(t)$, we obtain
\begin{equation*}
I^{\pm}_{k,2}(t)=\frac{1}{\pm i}\big(e^{\mp i}t^{k-1}(\ln t)^{-2}+t^{-1}\widetilde{I}^{\pm}_{k,2}(t)\big),\qquad\widetilde{I}^{\pm}_{k,2}(t)=\int_{\frac{1}{t}}^{2\delta}e^{\mp it\lambda}\big(\xi^\pm_1(\lambda)\lambda^{-k}(\ln\lambda)^{-2}\big)'d\lambda.
\end{equation*}
Next we show that $\widetilde{I}^{\pm}_{k,2}(t)=O(t^{k}(\ln t)^{-2})$, and therefore ${I}^{\pm}_{k,2}(t)=O(t^{k-1}(\ln t)^{-2})$. This combined with \eqref{Ipmk1} gives the desired estimate. 

Indeed, when $k=1$, since
$|\big(\xi^\pm_1(\lambda)\lambda^{-1}(\ln\lambda)^{-2}\big)'|\lesssim\lambda^{-2}(\ln\lambda)^{-2}$ for any $0<\lambda<2\delta$, and  
 \begin{equation*}
     \lambda^{-2}(\ln\lambda)^{-2}=\big(-\lambda^{-1}(\ln\lambda)^{-2}\big)'\big(1+2(\ln\lambda)^{-1}\big)^{-1}\leq\big(-\lambda^{-1}(\ln\lambda)^{-2}\big)'(1+2(\ln(2\delta))^{-1})^{-1},
 \end{equation*}
 we have
 \begin{equation}\label{second term in Ipmk2 1}
     |\widetilde{I}^{\pm}_{1,2}(t)|\lesssim\int_{\frac{1}{t}}^{2\delta}\lambda^{-2}(\ln\lambda)^{-2}d\lambda\lesssim \int_{\frac{1}{t}}^{2\delta}\big(-\lambda^{-1}(\ln\lambda)^{-2}\big)'d\lambda=\big(-\lambda^{-1}(\ln\lambda)^{-2}\big)\big|_{\frac{1}{t}}^{2\delta}<t(\ln t)^{-2}.
 \end{equation}
When $k=0$, we apply the integration by parts again to $\widetilde{I}^{\pm}_{0,2}(t)$ and use $(\xi^{\pm}_1)'(\frac{1}{t})=0$ to derive
 \begin{equation*}
    \widetilde{I}^{\pm}_{0,2}(t)=\frac{2e^{\mp i}}{\mp i}(\ln t)^{-3}+\frac{1}{\pm it}\int_{\frac{1}{t}}^{2\delta}e^{\mp it\lambda}\big(\xi^\pm_1(\lambda)(\ln\lambda)^{-2}\big)''d\lambda=O((\ln t)^{-2}),
 \end{equation*}
 where in the second estimate we used $|\big(\xi^\pm_1(\lambda)(\ln\lambda)^{-2}\big)''|\lesssim\lambda^{-2}(\ln\lambda)^{-2}$ for any $0<\lambda<2\delta$ and \eqref{second term in Ipmk2 1}. 
\vskip0.2cm
(2) We first claim that 
\begin{equation}\label{estimate for mcaIpmj}
\mcaI^\pm_j(t):=\int_{0}^{2\delta}e^{\mp it\lambda}\xi^{\pm}_1(\lambda)(\ln \lambda)^{j}d\lambda=\begin{cases}
\frac{\pm i}{t\ln t}+O(t^{-1}(\ln t)^{-2}),&j=-1\\
    \frac{\mp i}{t}+O(t^{-2}),&j=0
    \end{cases},
\end{equation}
from which the estimate for $\mcaI_j$ with $j=-1,0$ follows. To see this, applying integration by parts to $\mcaI^\pm_j(t)$, we derive
\begin{equation}\label{mcaIpmj01}
\mcaI^\pm_j(t)=\frac{1}{\pm it}\widetilde{\mcaI}^\pm_j(t)+\begin{cases}0,&j=-1\\
    \frac{\mp i}{t},&j=0
\end{cases},\qquad \widetilde{\mcaI}^\pm_j(t)=\int_{0}^{2\delta}e^{\mp it\lambda}\big(\xi^{\pm}_1(\lambda)(\ln \lambda)^{j}\big)'d\lambda.
\end{equation}
If $j=0$, $\widetilde{\mcaI}^\pm_0(t)=O(t^{-1})$ follows from integration by parts again. For $j=-1$, we split $\widetilde{\mcaI}^\pm_{-1}(t)$ as 
\begin{equation}\label{decompo of widemcaIpm-1}
    \widetilde{\mcaI}^\pm_{-1}(t)=\Big(\int_{0}^{\frac{1}{t}}+\int_{\frac{1}{t}}^{2\delta}\Big)e^{\mp it\lambda}\big(\xi^{\pm}_1(\lambda)(\ln \lambda)^{-1}\big)'d\lambda=:\widetilde{\mcaI}^{\pm,1}_{-1}(t)+\widetilde{\mcaI}^{\pm,2}_{-1}(t).
\end{equation}
Since $\xi^\pm_1(t^{-1})=1$ and $(\ln \lambda)^{-1}\to0$ as $\lambda\to0$, we have 
\begin{equation*}
\widetilde{\mcaI}^{\pm,1}_{-1}(t)=\int_{0}^{\frac{1}{t}}(1+e^{\mp it\lambda}-1)\big(\xi^{\pm}_1(\lambda)(\ln \lambda)^{-1}\big)'d\lambda=-\frac{1}{\ln t}+\int_{0}^{\frac{1}{t}}(e^{\mp it\lambda}-1)\big(\xi^{\pm}_1(\lambda)(\ln \lambda)^{-1}\big)'d\lambda.
\end{equation*}
Moreover, applying $|e^{\mp it\lambda}-1|\leq t\lambda$, and $|\big(\xi^{\pm}_1(\lambda)(\ln \lambda)^{-1}\big)'|\lesssim\lambda^{-1}(\ln\lambda)^{-2}$ to the second term, we obtain
\begin{equation}\label{widemcaI-11}
\widetilde{\mcaI}^{\pm,1}_{-1}(t)=-\frac{1}{\ln t}+O((\ln t)^{-2}).
\end{equation}
For $\widetilde{\mcaI}^{\pm,2}_{-1}(t)$, using integration by parts, and $|\big(\xi^{\pm}_1(\lambda)(\ln \lambda)^{-1}\big)''|\lesssim\lambda^{-2}(\ln\lambda)^{-2}$ and \eqref{second term in Ipmk2 1}, we derive 
\begin{equation*}
\widetilde{\mcaI}^{\pm,2}_{-1}(t)=\frac{e^{\mp i}}{\mp i}(\ln t)^{-2}+\frac{1}{\pm it}\int_{\frac{1}{t}}^{2\delta}e^{\mp it\lambda}\big(\xi^{\pm}_1(\lambda)(\ln \lambda)^{-1}\big)''d\lambda=O((\ln t)^{-2}).
\end{equation*}
Therefore, combining this estimate with \eqref{widemcaI-11}, \eqref{decompo of widemcaIpm-1} and \eqref{mcaIpmj01}, we establish \eqref{estimate for mcaIpmj}. 
\vskip0.2cm
Next it remains to prove $\mcaI_1(t)$. To this end, let $\xi(\lambda)=(\xi^+_1(\lambda)-\xi^-_1(\lambda))\ln\lambda$. We first rewrite
\begin{equation*}
\mcaI_1(t)=2\int_{0}^{2\delta}\cos(t\lambda)\xi^-_1(\lambda)\ln\lambda d\lambda
+\int_{0}^{2\delta}e^{-it\lambda}\xi(\lambda) d\lambda=:2\mcaI_{11}(t)+\mcaI_{12}(t).
\end{equation*}
Since $\operatorname{supp}\xi$ is away from zero, it follows that $\mcaI_{12}(t)=O(t^{-1})$. For $\mcaI_{11}(t)$, using integration by parts and $\sin(t\lambda)\ln\lambda\to0$ as $\lambda\to0$, we have
\begin{equation}\label{cosxi}
\mcaI_{11}(t)=-\frac{1}{t}\Big(\int_{0}^{2\delta}\frac{\sin(t\lambda)}{\lambda}\xi^-_1(\lambda)d\lambda+\int_{0}^{2\delta}\sin(t\lambda)(\xi^-_1)'(\lambda)\ln\lambda d\lambda\Big)=:-\frac{1}{t}\big(\mcaI^{(1)}_{11}(t)+\mcaI^{(2)}_{11}(t)\big).
\end{equation}
It is clear that $\mcaI^{(2)}_{11}(t)=O(1)$ by $(\xi^-_1)'(\lambda)=0$ on $[0,\delta]$. Let $h(\lambda)=\lambda^{-1}(\xi^-_1(\lambda)-1)\in L^1((0,2\delta])$. We have
\begin{equation}\label{sinxi1}
\mcaI^{(1)}_{11}(t)=\int_{0}^{+\infty}\frac{\sin(t\lambda)}{\lambda}d\lambda+\int_{0}^{2\delta}\sin(t\lambda)h(\lambda)d\lambda=\frac{\pi}{2}+O(1).
\end{equation}
Hence, $\mcaI_{11}(t)=O(t^{-1})$, and thus $\mcaI_1(t)=O(t^{-1})$ follows. This completes the proof.
\end{proof}

\section{Proof of the \texorpdfstring{$\ell^1$--$\ell^\infty$}{ℓ¹–ℓ∞} dispersive estimate}\label{sec:pointwise-decay}

In this section we prove the $\ell^1$--$\ell^\infty$ decay estimate
in Theorem~\ref{pointwise decay theorem}. To this end, recall the decomposition
$$
e^{-itH}P_{ac}(H)=\frac{1}{2\pi i}
\Bigl(\mcaG(t)+\sum_{j=0}^2\mcaD_j(t)\Bigr),
$$
where $\mcaG(t)$ and $\mcaD_j(t)$ are defined in \eqref{gt and Djt}.
It therefore suffices to establish the corresponding decay estimates
for $\mcaG(t)$ and $\mcaD_j(t)$, $j=0,1,2$. For an
operator $K$ with kernel $K(n,m)$, we have
$$
\|K\|_{\ell^1(\Z^2)\to\ell^\infty(\Z^2)}
=\sup_{n,m\in\Z^2}|K(n,m)|.
$$
Thus, the proof of Theorem~\ref{pointwise decay theorem} reduces to the
following uniform pointwise estimates.

\begin{theorem}\label{thm:kernel-decay}
{\rm
Let $H=-\Delta+V$ on $\Z^2$, where $V$ is real-valued and
$\Lambda=\operatorname{supp}V$ is finite. Suppose that $0$, $4$, and $8$
are regular points of $H$. Then we have the following estimates as $|t|\to\infty$:
\begin{align}
\sup_{n,m\in\Z^2}|\mcaG(t,n,m)|&=O\big(|t|^{-\frac56}\big);\label{eq:decay-g}\\
\sup_{n,m\in\Z^2}|\mcaD_j(t,n,m)|&=O\big(|t|^{-1}\big),\qquad j=0,2;\label{eq:decay-ends}\\
\sup_{n,m\in\Z^2}|\mcaD_1(t,n,m)|&=O\big(|t|^{-\frac23}\big).\label{eq:decay-center}
\end{align}
As a consequence,
$$
\|e^{-itH}P_{ac}(H)\|_{\ell^1(\Z^2)\to\ell^\infty(\Z^2)}
=O\big(|t|^{-\frac23}\big),\qquad |t|\to\infty.
$$
}
\end{theorem}

We now divide the proof of Theorem~\ref{thm:kernel-decay} into three parts.
Throughout this section we use the Fourier transform
$\widehat f(u)=\int_\R e^{-iu\lambda}f(\lambda)\,d\lambda$
in the energy variable.

\subsection{ Estimate for $\mcaG(t)$}
\begingroup
\abovedisplayskip=6pt plus 3pt minus 2pt
\belowdisplayskip=6pt plus 3pt minus 2pt
\abovedisplayshortskip=3pt plus 3pt minus 1pt
\belowdisplayshortskip=5pt plus 3pt minus 1pt

Recall that $\mcaI=(0,4)\cup(4,8)$. Making the change of variables
$\lambda=4k-u$ in the $k$-th integral defining $\mcaG(t)$ in
\eqref{gt and Djt}, we obtain
\begin{equation}\label{eq:G-spectral}
\mcaG(t,n,m)=\int_{\mcaI}e^{-it\lambda}\chi_g(\lambda)
(\mcaR_V^+-\mcaR_V^-)(\lambda,n,m)\,d\lambda,
\end{equation}
where
$$
\chi_g(\lambda):=
\begin{cases}
\xi_2(4-\lambda),&0<\lambda<4,\\
\xi_2(8-\lambda),&4<\lambda<8,\\
0,&\text{otherwise}.
\end{cases}
$$
Since $\operatorname{supp}\xi_2\subseteq[\delta,4-\delta]$, we have
$\chi_g\in C_0^\infty([\delta,4-\delta]\cup[4+\delta,8-\delta])$.
By the resolvent identity~\eqref{R0-Rv} and the limiting absorption principle
(Lemma~\ref{LAP-theorem}(ii)), we have
$$
\mcaR_V^\pm(\lambda)
=\mcaR_0^\pm(\lambda)-\mcaR_0^\pm(\lambda)
\big(V-V\mcaR_V^\pm(\lambda)V\big)\mcaR_0^\pm(\lambda).
$$
Substituting this identity into \eqref{eq:G-spectral} and using translation invariance of the free resolvent kernel, we obtain
$$
\mcaG(t,n,m)=\big(\mcaG_1+\mcaG_2^--\mcaG_2^+\big)(t,n,m),
$$
where
$$
\begin{aligned}
\mcaG_1(t,n,m)
&:=\int_{\mcaI}e^{-it\lambda}\chi_g(\lambda)
(\mcaR_0^+-\mcaR_0^-)(\lambda,n-m)\,d\lambda,\\
\mcaG_2^\pm(t,n,m)
&:=\int_{\mcaI}e^{-it\lambda}\chi_g(\lambda)
\big[\mcaR_0^\pm(\lambda)\big(V-V\mcaR_V^\pm(\lambda)V\big)
\mcaR_0^\pm(\lambda)\big](n,m)\,d\lambda.
\end{aligned}
$$
Thus, \eqref{eq:decay-g} follows from the next proposition.

\begin{proposition}\label{prop:G-components}
{\rm
Let $H=-\Delta+V$ on $\Z^2$, where $V$ is real-valued and
$\Lambda=\operatorname{supp}V$ is finite. Then
$$
\sup_{n,m\in\Z^2}|\mcaG_1(t,n,m)|\lesssim |t|^{-\frac56},
\qquad
\sup_{n,m\in\Z^2}|\mcaG_2^\pm(t,n,m)|\lesssim |t|^{-\frac56},\qquad |t|\geq1.
$$
}
\end{proposition}

To prove Proposition~\ref{prop:G-components}, we shall use the following lemma.

\begin{lemma}\label{lem:G-localized-free}
{\rm
For $\varphi\in C_0^\infty(\mcaI)$, $u\in\R$ and $n\in\Z^2$, set
$$
\mcaR_{0,\varphi}^\pm(u,n):=\int_{\mcaI}e^{-iu\lambda}\varphi(\lambda)
\mcaR_0^\pm(\lambda,n)\,d\lambda.
$$
Then
\begin{equation}\label{eq:G-bounds}
\sup_{n\in\Z^2}|\mcaR_{0,\varphi}^\pm(u,n)|
\lesssim_\varphi\langle u\rangle^{-\frac56},
\qquad
\sup_{n\in\Z^2}\int_\R|\mcaR_{0,\varphi}^\pm(u,n)|\,du
\lesssim_\varphi 1.
\end{equation}
}
\end{lemma}

We prove Lemma~\ref{lem:G-localized-free} at the end of this subsection.
\endgroup
\begin{proof}[Proof of Proposition~\ref{prop:G-components}]
\textup{(1)} Applying the first bound in \eqref{eq:G-bounds} with $\varphi=\chi_g$, we obtain
$$
|\mcaG_1(t,n,m)|
=\big|\mcaR_{0,\chi_g}^+(t,n-m)-\mcaR_{0,\chi_g}^-(t,n-m)\big|
\lesssim |t|^{-\frac56}.
$$
\noindent\textup{(2)} To estimate $\mcaG_2^\pm(t,n,m)$, choose $\eta\in C_0^\infty(\mcaI)$ with
$\eta\equiv1$ on $\operatorname{supp}\chi_g$. Then $\chi_g\eta^2=\chi_g$.
Using $\operatorname{supp}V=\Lambda$ and the translation invariance of the free resolvent kernel,
we can write
\begingroup
\abovedisplayskip=3pt plus 1pt minus 2pt
\belowdisplayskip=3pt plus 1pt minus 2pt
\abovedisplayshortskip=1pt plus 1pt minus 1pt
\belowdisplayshortskip=2pt plus 1pt minus 1pt
\jot=2pt
\begin{align}
\mcaG_2^\pm(t,n,m)
&=\int_{\mcaI}e^{-it\lambda}
\Big[\eta(\lambda)\mcaR_0^\pm(\lambda)\,
\chi_g(\lambda)\big(V-V\mcaR_V^\pm(\lambda)V\big)\,
\eta(\lambda)\mcaR_0^\pm(\lambda)\Big](n,m)\,d\lambda\notag\\
&=\int_{\mcaI}e^{-it\lambda}
\Big\langle \chi_g(\lambda)\big(V-V\mcaR_V^\pm(\lambda)V\big)\,
\eta(\lambda)\mcaR_0^\pm(\lambda)\delta_m,
\big(\eta(\lambda)\mcaR_0^\pm(\lambda)\big)^*\delta_n\Big\rangle\,d\lambda\notag\\
&=\sum\limits_{j,k\in\Lambda}\int_{\mcaI}e^{-it\lambda}
\underbrace{\eta(\lambda)\mcaR_0^\pm(\lambda,n-j)}\,
\underbrace{\big\langle\chi_g(\lambda)(V-V\mcaR_V^\pm(\lambda)V)\delta_k,\delta_j\big\rangle}\,
\underbrace{\eta(\lambda)\mcaR_0^\pm(\lambda,k-m)}\,d\lambda.
\label{eq:G-expansion}
\end{align}
\endgroup
\abovedisplayskip=10pt plus 3pt minus 3pt
\belowdisplayskip=10pt plus 3pt minus 3pt
\abovedisplayshortskip=5pt plus 2pt minus 2pt
\belowdisplayshortskip=8pt plus 2pt minus 2pt
\begin{samepage}
Applying the scalar convolution formula
$\widehat{f_1f_2f_3}=(2\pi)^{-2}\widehat f_1*\widehat f_2*\widehat f_3$
to each summand in \eqref{eq:G-expansion}, we obtain
\begin{equation}\label{eq:G-convolution}
\mcaG_2^\pm(t,n,m)
=\frac{1}{(2\pi)^2}\sum_{j,k\in\Lambda}\int_{\R^2}
\mcaR_{0,\eta}^\pm(r,n-j)\,
\big\langle b_g^\pm(t-r-s)\delta_k,\delta_j\big\rangle\,
\mcaR_{0,\eta}^\pm(s,k-m)\,dr\,ds,
\end{equation}
where
$$
b_g^\pm(u):=\int_{\mcaI}e^{-iu\lambda}
\chi_g(\lambda)\big(V-V\mcaR_V^\pm(\lambda)V\big)\,d\lambda.
$$
\end{samepage}

\noindent Here we have used Fourier inversion and Fubini's theorem, which apply
because the two outer transforms are integrable by \eqref{eq:G-bounds}
and the middle factor is continuous and compactly supported in $\lambda$.

Since $\Lambda$ is finite, it suffices to show that for any $j,k\in\Lambda$
the corresponding integral in \eqref{eq:G-convolution} is
$O(|t|^{-5/6})$ uniformly in $n,m$.
To this end, note that for finitely supported $V$, Lemma~\ref{LAP-theorem}(ii)
and Remark~\ref{remark of embedded eigenvalue} imply
$$
V\mcaR_V^\pm(\cdot)V\in C^\infty\big(\mcaI,\mcaB(\ell^2(\Lambda))\big).
$$
Since $\chi_g\in C_0^\infty(\mcaI)$, repeated integration by parts gives
\begin{equation}\label{eq:G-matrix-decay}
\|b_g^\pm(u)\|_{\mcaB(\ell^2(\Lambda))}\lesssim_N\langle u\rangle^{-N},
\qquad u\in\R,\quad N=1,2,\ldots.
\end{equation}
We shall use \eqref{eq:G-matrix-decay} with $N=2$.
Since $t=r+s+(t-r-s)$, we have
$$
\max\{|r|,|s|,|t-r-s|\}\geq |t|/3.
$$
We split $\R^2$ into the following three regions according to which of $|r|$, $|s|$, and $|t-r-s|$ is largest:
$$
\R^2=
\underbrace{\{|r|\geq\max\{|s|,|t-r-s|\}\}}_{\Omega_1}
\cup\underbrace{\{|s|\geq\max\{|r|,|t-r-s|\}\}}_{\Omega_2}
\cup\underbrace{\{|t-r-s|\geq\max\{|r|,|s|\}\}}_{\Omega_3}.
$$
On $\Omega_1$, the bound $|r|\geq |t|/3$ and the first estimate
in~\eqref{eq:G-bounds} give
$$
\begin{aligned}
&\left|\int_{\Omega_1}
\big\langle b_g^\pm(t-r-s)\delta_k,\delta_j\big\rangle
\mcaR_{0,\eta}^\pm(s,k-m)\,\mcaR_{0,\eta}^\pm(r,n-j)\,dr\,ds\right|\\
&\quad\leq\int_{\Omega_1}
\|b_g^\pm(t-r-s)\|_{\mcaB(\ell^2(\Lambda))}\,|\mcaR_{0,\eta}^\pm(s,k-m)|\,
|\mcaR_{0,\eta}^\pm(r,n-j)|\,dr\,ds\\
&\quad\lesssim |t|^{-\frac56}\int_\R|\mcaR_{0,\eta}^\pm(s,k-m)|
\left(\int_{|r|\geq |t|/3}\|b_g^\pm(t-r-s)\|_{\mcaB(\ell^2(\Lambda))}\,dr\right)ds\\
&\quad\lesssim |t|^{-\frac56}
\int_\R\|b_g^\pm(u)\|_{\mcaB(\ell^2(\Lambda))}\,du\cdot
\sup_{\ell\in\Z^2}\int_\R|\mcaR_{0,\eta}^\pm(s,\ell)|\,ds
\lesssim |t|^{-\frac56}.
\end{aligned}
$$
In the last line we used $u=t-r-s$ for fixed $s$, together with
\eqref{eq:G-matrix-decay} and the second estimate in \eqref{eq:G-bounds}. Interchanging $r$ and
$s$ gives the same bound on $\Omega_2$. On $\Omega_3$ we have
$|t-r-s|\geq |t|/3$, so \eqref{eq:G-matrix-decay} and the second estimate in \eqref{eq:G-bounds}
give
$$
\begin{aligned}
&\left|\int_{\Omega_3}
\big\langle b_g^\pm(t-r-s)\delta_k,\delta_j\big\rangle
\mcaR_{0,\eta}^\pm(s,k-m)\,\mcaR_{0,\eta}^\pm(r,n-j)\,dr\,ds\right|\\
&\quad\lesssim\int_{\Omega_3}
\langle t-r-s\rangle^{-2}|\mcaR_{0,\eta}^\pm(s,k-m)|\,
|\mcaR_{0,\eta}^\pm(r,n-j)|\,dr\,ds\\
&\quad\lesssim |t|^{-2}
\int_\R|\mcaR_{0,\eta}^\pm(s,k-m)|\,ds
\int_\R|\mcaR_{0,\eta}^\pm(r,n-j)|\,dr
\lesssim |t|^{-2}.
\end{aligned}
$$
Summing over $j,k\in\Lambda$ in \eqref{eq:G-convolution} yields the
desired estimate for $\mcaG_2^\pm$.
\end{proof}

\begin{proof}[Proof of Lemma~\ref{lem:G-localized-free}]
\abovedisplayskip=5pt plus 1pt minus 2pt
\belowdisplayskip=5pt plus 1pt minus 2pt
\abovedisplayshortskip=2pt plus 1pt
\belowdisplayshortskip=4pt plus 1pt minus 1pt
\begingroup
\abovedisplayskip=7pt plus 2pt minus 2pt
\belowdisplayskip=7pt plus 2pt minus 2pt
\abovedisplayshortskip=3pt plus 1pt
\belowdisplayshortskip=5pt plus 2pt minus 1pt
We claim that
\begin{equation}\label{eq:G-half-line}
\mcaR_{0,\varphi}^\pm(u,n)
=\pm 2\pi i\,\mathbf{1}_{\{\pm u>0\}}\mcaK_{\varphi\circ h}(u,n)
+\mcaE_\varphi^\pm(u,n),
\end{equation}
where
$$
\begin{gathered}
\mcaK_{\varphi\circ h}(u,n)
=\frac{1}{(2\pi)^2}\int_{\T^2}e^{-in\cdot\xi-iuh(\xi)}\varphi(h(\xi))\,d\xi,\\
\sup_{n\in\Z^2}|\mcaE_\varphi^\pm(u,n)|
\lesssim_{\varphi,N}\langle u\rangle^{-N}
\qquad\text{for every integer }N\geq1.
\end{gathered}
$$
Since $\operatorname{supp}\varphi\Subset\mcaI$, $\varphi\circ h$ vanishes near the critical
points of $h$ and on a neighborhood of $\{h=4\}$. Thus, \eqref{eq:G-half-line}
with $N=2$ yields the two bounds in \eqref{eq:G-bounds} by
\eqref{eq:app-Ka-away} and \eqref{eq:app-Ka-L1}, respectively.

To prove \eqref{eq:G-half-line}, we start with the representation
$$
R_0(\lambda\pm i\varepsilon)
=\pm i\int_{\{\pm s>0\}}e^{-\varepsilon|s|}e^{is\lambda}e^{is\Delta}\,ds,
\qquad \varepsilon>0.
$$
Since $(e^{is\Delta})(n,0)=\mcaK_1(s,n)$ by the evenness of $h$, we have
$$
R_0(\lambda\pm i\varepsilon,n,0)
=\pm i\int_{\{\pm s>0\}}e^{-\varepsilon|s|+is\lambda}\mcaK_1(s,n)\,ds.
$$
Substituting this formula and applying Fubini's theorem, we obtain
$$
\begin{aligned}
\mcaR_{0,\varphi,\varepsilon}^\pm(u,n)
&:=\int_{\mcaI}e^{-iu\lambda}\varphi(\lambda)
R_0(\lambda\pm i\varepsilon,n,0)\,d\lambda\\
&=\pm i\int_{\mcaI}e^{-iu\lambda}\varphi(\lambda)
\int_{\{\pm s>0\}}e^{-\varepsilon|s|+is\lambda}\mcaK_1(s,n)\,ds\,d\lambda\\
&=\pm i\int_{\{\pm s>0\}}e^{-\varepsilon|s|}\mcaK_1(s,n)
\left(\int_{\mcaI}e^{-i(u-s)\lambda}\varphi(\lambda)\,d\lambda\right)ds\\
&=\pm i\int_{\{\pm s>0\}}e^{-\varepsilon|s|}
\widehat\varphi(u-s)\mcaK_1(s,n)\,ds.
\end{aligned}
$$
For each fixed $n\in\Z^2$, we shall verify at the end of the proof that
\begin{equation}\label{eq:G-boundary-limit}
\lim_{\varepsilon\downarrow0}\sup_{\lambda\in\operatorname{supp}\varphi}
|R_0(\lambda\pm i\varepsilon,n,0)-\mcaR_0^\pm(\lambda,n,0)|=0.
\end{equation}
Hence, as $\varepsilon\downarrow0$,
\begin{equation*}
|\mcaR_{0,\varphi,\varepsilon}^\pm(u,n)-\mcaR_{0,\varphi}^\pm(u,n)|
\leq\|\varphi\|_{L^1(\R)}
\sup_{\lambda\in\operatorname{supp}\varphi}
|R_0(\lambda\pm i\varepsilon,n,0)-\mcaR_0^\pm(\lambda,n,0)|
\longrightarrow0.
\end{equation*}
Since $|\mcaK_1(s,n)|\lesssim1$ and $\widehat\varphi\in\mcaS(\R)\subset L^1(\R)$,
dominated convergence gives
$$
\mcaR_{0,\varphi}^\pm(u,n)
=\lim_{\varepsilon\downarrow0}\mcaR_{0,\varphi,\varepsilon}^\pm(u,n)
=\pm i\int_{\{\pm s>0\}}\widehat\varphi(u-s)\mcaK_1(s,n)\,ds.
$$
On the other hand, setting $w=u-s$ and using Fourier inversion, we find
$$
\begin{aligned}
\int_\R\widehat\varphi(u-s)\mcaK_1(s,n)\,ds
&=\frac{1}{(2\pi)^2}\int_{\T^2}e^{-in\cdot\xi-iuh(\xi)}
\left(\int_\R\widehat\varphi(w)e^{iwh(\xi)}\,dw\right)d\xi\\
&=\frac{1}{2\pi}\int_{\T^2}e^{-in\cdot\xi-iuh(\xi)}
\varphi(h(\xi))\,d\xi
=2\pi\mcaK_{\varphi\circ h}(u,n).
\end{aligned}
$$
Note that for $u>0$,
$$
\mcaR_{0,\varphi}^+(u,n)
=i\int_0^\infty\widehat\varphi(u-s)\mcaK_1(s,n)\,ds
=2\pi i\,\mcaK_{\varphi\circ h}(u,n)
-i\int_{-\infty}^0\widehat\varphi(u-s)\mcaK_1(s,n)\,ds.
$$
\endgroup
Since $u-s=u+|s|$ for $s<0$, the last integral satisfies
$$
\left|\int_{-\infty}^0\widehat\varphi(u-s)\mcaK_1(s,n)\,ds\right|
\leq\int_u^\infty|\widehat\varphi(w)|\,dw
\lesssim_{\varphi,N}\int_u^\infty\langle w\rangle^{-N-1}\,dw
\lesssim_N\langle u\rangle^{-N}.
$$
For $u\leq0$ and $s>0$ we have $|u-s|=|u|+s$. Hence
$$
|\mcaR_{0,\varphi}^+(u,n)|
=\left|i\int_0^\infty\widehat\varphi(u-s)\mcaK_1(s,n)\,ds\right|
\leq\int_{-\infty}^u|\widehat\varphi(w)|\,dw
\lesssim_{\varphi,N}\langle u\rangle^{-N}.
$$
Both estimates are uniform in $n$. This proves \eqref{eq:G-half-line}
for the ``$+$'' sign. The ``$-$'' sign follows by conjugation, since
$$
\mcaR_{0,\varphi}^-(u,n)=
\overline{\mcaR_{0,\overline\varphi}^+(-u,-n)},\qquad
\mcaK_{\varphi\circ h}(u,n)=\overline{\mcaK_{\overline\varphi\circ h}(-u,-n)}.
$$

It remains to prove \eqref{eq:G-boundary-limit}. Fix $n\in\Z^2$ and
choose $\zeta\in C_0^\infty(\mcaI)$ with $0\leq\zeta\leq1$ and
$\zeta\equiv1$ on a neighborhood of $\operatorname{supp}\varphi$.
By the evenness of $h$,
$$
R_0(\lambda\pm i\varepsilon,n,0)
=\frac{1}{(2\pi)^2}\int_{\T^2}
\frac{e^{-in\cdot\xi}\zeta(h(\xi))}{h(\xi)-\lambda\mp i\varepsilon}\,d\xi
+\frac{1}{(2\pi)^2}\int_{\T^2}
\frac{e^{-in\cdot\xi}(1-\zeta(h(\xi)))}{h(\xi)-\lambda\mp i\varepsilon}\,d\xi.
$$
On the support of $1-\zeta\circ h$ we have $|h(\xi)-\lambda|\geq c>0$
uniformly for $\lambda\in\operatorname{supp}\varphi$. Thus, in the second
integral we may pass to the limit uniformly in $\lambda$, since
$$
\left|\frac{1}{h(\xi)-\lambda\mp i\varepsilon}
-\frac{1}{h(\xi)-\lambda}\right|
=\frac{\varepsilon}{|h(\xi)-\lambda\mp i\varepsilon|\,|h(\xi)-\lambda|}
\leq\frac{\varepsilon}{c^2}.
$$
For the first integral we use the same representation as above to write
$$
\begin{aligned}
&\frac{1}{(2\pi)^2}\int_{\T^2}
\frac{e^{-in\cdot\xi}\zeta(h(\xi))}{h(\xi)-\lambda\mp i\varepsilon}\,d\xi\\
&\quad=\pm i\int_{\{\pm s>0\}}e^{-\varepsilon|s|+is\lambda}
\left(\frac{1}{(2\pi)^2}\int_{\T^2}
e^{-ish(\xi)}e^{-in\cdot\xi}\zeta(h(\xi))\,d\xi\right)ds\\
&\quad=\pm i\int_{\{\pm s>0\}}e^{-\varepsilon|s|+is\lambda}
\mcaK_{\zeta\circ h}(s,n)\,ds.
\end{aligned}
$$
Since $\operatorname{supp}\zeta$ avoids the critical values $0,4,8$ of $h$,
$|\nabla h|$ is bounded away from zero on $\operatorname{supp}(\zeta\circ h)$.
For fixed $n$, treating $e^{-in\cdot\xi}\zeta(h(\xi))$ as the amplitude,
we obtain by the principle of nonstationary phase that
$$
|\mcaK_{\zeta\circ h}(s,n)|\lesssim_{\zeta,n,N}\langle s\rangle^{-N},
\qquad N\geq1.
$$
With $N=3$, the inequality $1-e^{-\varepsilon|s|}\leq\varepsilon|s|$ gives
$$
\int_{\{\pm s>0\}}(e^{-\varepsilon|s|}-1)e^{is\lambda}\mcaK_{\zeta\circ h}(s,n)\,ds
\to0,\qquad \varepsilon\to0.
$$
Therefore, we obtain \eqref{eq:G-boundary-limit}.
\end{proof}

\subsection{ Estimates for $\mcaD_0(t)$ and $\mcaD_2(t)$}

Recall from \eqref{gt and Djt} and $\mcaR_V(\lambda):=(\mcaR_V^+-\mcaR_V^-)(\lambda)$ that
$$
\mcaD_0(t)=\int_0^4 e^{-it\lambda}\xi_1^+(\lambda)\mcaR_V(\lambda)\,d\lambda,
\qquad
\mcaD_2(t)=\int_0^4 e^{-it(8-\lambda)}\xi_1^-(\lambda)
\mcaR_V(8-\lambda)\,d\lambda,
$$
where $\xi_1^\pm\in C_0^\infty([0,2\delta))$. We note that the unitary operator
$(\mcaU f)(n)=(-1)^{n_1+n_2}f(n)$ satisfies
$$
\mcaU H\mcaU=8I-H_{-V},\qquad H_{-V}=-\Delta-V.
$$
Hence, $\mcaR_V^\pm(8-\lambda)=-\mcaU\mcaR_{-V}^\mp(\lambda)\mcaU$ and
$$
\mcaD_2(t)=e^{-8it}\mcaU
\left(\int_0^4 e^{it\lambda}\xi_1^-(\lambda)\mcaR_{-V}(\lambda)\,d\lambda\right)\mcaU.
$$
Since $8$ is regular for $H$ if and only if $0$ is regular for $H_{-V}$,
the estimate for $\mcaD_2(t)$ follows from that for $\mcaD_0(t)$.
We therefore consider only $\mcaD_0(t)$.

\begingroup
\abovedisplayskip=4pt plus 1pt minus 2pt
\belowdisplayskip=4pt plus 1pt minus 2pt
\abovedisplayshortskip=2pt plus 1pt minus 1pt
\belowdisplayshortskip=3pt plus 1pt minus 1pt
To handle the logarithmic singularity of the free resolvent at zero,
we first decompose the integral into dyadic intervals $\lambda\asymp2^N$.
More precisely, choose $\phi\in C_0^\infty((1/2,2))$ such that
$$
\sum_{N\in\Z}\phi_N(\lambda)=1\quad(\lambda>0),\qquad
\phi_N(\lambda):=\phi(2^{-N}\lambda),\qquad
\operatorname{supp}\phi_N\subset[2^{N-1},2^{N+1}].
$$
Set $\chi_N(\lambda)=\xi_1^+(\lambda)\phi_N(\lambda)$.
Since $\operatorname{supp}\xi_1^+\subset[0,2\delta)$, only indices
with $2^N<4\delta$ contribute. Thus,
\begin{equation}\label{eq:zero-dyadic}
\mcaD_0(t)=\sum_{2^N<4\delta}\mcaD_{0,N}(t),\qquad
\mcaD_{0,N}(t):=\int_0^4e^{-it\lambda}\chi_N(\lambda)
(\mcaR_V^+-\mcaR_V^-)(\lambda)\,d\lambda.
\end{equation}

For each fixed $N$, $\operatorname{supp}\chi_N$ stays away from zero.
One may therefore try to estimate $\mcaD_{0,N}(t)$ as we did for
$\mcaG(t)$ by using the symmetric resolvent identity
\begin{equation}\label{eq:boundary-symmetric-resolvent}
\mcaR_V^\pm(\lambda)=\mcaR_0^\pm(\lambda)
-\mcaR_0^\pm(\lambda)v\big(\mcaM^\pm(\lambda)\big)^{-1}v\mcaR_0^\pm(\lambda),
\qquad \mcaM^\pm(\lambda):=U+v\mcaR_0^\pm(\lambda)v.
\end{equation}
The free terms sum to $O(|t|^{-1})$ uniformly in $n,m$ by the phase analysis in Section~\ref{outline:pointwise}.
In the perturbation terms, however, the argument for $\mcaG_2^\pm$ requires a uniform
$L^1$ bound in time for each free factor separately.
To see why this fails, let
$\vartheta_N(\lambda)=\vartheta(2^{-N}\lambda)$ with
$\vartheta\in C_0^\infty((1/4,4))$ equal to one on $[1/2,2]$.
Fourier inversion at $\lambda=2^N$ gives
$$
\int_\R|\mcaR_{0,\vartheta_N}^\pm(u,0)|\,du
\geq 2\pi|\mcaR_0^\pm(2^N,0,0)|\gtrsim |N|
\qquad(N\to-\infty).
$$
For fixed $n,m$ and $\lambda\asymp2^N$, observe that $\mcaR_0^\pm(\lambda,n,m)$ and $R_0(-2^N,n,m)$
have the same leading term $-(4\pi)^{-1}N\ln2$.

To recover such a bound, we introduce
$$
D_N^\pm(\lambda):=\mcaR_0^\pm(\lambda)-R_0(-2^N).
$$
To obtain $D_N^\pm$ in both free factors
without changing the jump, we subtract $R_V(-2^N)$ from each perturbed boundary value.
By \eqref{R0-Rv}--\eqref{rela betw RV and inver of Mw} and the limiting absorption principle,
\begin{equation}\label{eq:zero-subtraction}
\mcaR_V^\pm(\lambda)-R_V(-2^N)=(I-R_V(-2^N)V)
\big[D_N^\pm(\lambda)-D_N^\pm(\lambda)v(\mcaM^\pm(\lambda))^{-1}v
D_N^\pm(\lambda)\big](I-VR_V(-2^N)).
\end{equation}
Here we may choose $\delta>0$ sufficiently small so that $R_V(-2^N)$ is well defined whenever $2^N<4\delta$.
Indeed, by \cite[Lemma~3.1]{KKV08}, $H$ has only finitely many eigenvalues below
$0$ and no other spectrum there. If $H$ has negative eigenvalues, let $-a$ be the largest one, with $a>0$.
Otherwise, set $a=1$. For the rest of this subsection, fix $0<\delta<a/4$
sufficiently small. Then $-a<-4\delta<-2^N<0$ whenever $2^N<4\delta$,
so $-2^N\in\rho(H)$.

Subtracting the two identities in
\eqref{eq:zero-subtraction} and using \eqref{eq:zero-dyadic} gives
\begin{equation}\label{eq:zero-factors}
\mcaD_{0,N}(t)=(I-R_V(-2^N)V)
\underbrace{\big(\mcaD_{01,N}(t)+\mcaD_{02,N}^-(t)-\mcaD_{02,N}^+(t)\big)}
_{=:\,\widetilde{\mcaD}_{0,N}(t)}
(I-VR_V(-2^N)),
\end{equation}
where
\begin{equation}\label{eq:zero-components}
\begin{aligned}
\mcaD_{01,N}(t)&:=\int_0^4 e^{-it\lambda}\chi_N(\lambda)\,\vartheta_N(\lambda)
\big(D_N^+(\lambda)-D_N^-(\lambda)\big)\,d\lambda,\\
\mcaD_{02,N}^\pm(t)&:=\int_0^4 e^{-it\lambda}\vartheta_N(\lambda)D_N^\pm(\lambda)\,
\chi_N(\lambda)v(\mcaM^\pm(\lambda))^{-1}v\,\vartheta_N(\lambda)D_N^\pm(\lambda)\,d\lambda.
\end{aligned}
\end{equation}
Here we used $\vartheta_N\chi_N=\vartheta_N^2\chi_N=\chi_N$, since
$\vartheta_N=1$ on $\operatorname{supp}\chi_N$.
To control the outer factors in \eqref{eq:zero-factors}, we establish the following uniform estimate.

\begin{lemma}\label{lem:zero-columns}
{\rm
Let $H=-\Delta+V$, where $V$ is real-valued and $\Lambda=\operatorname{supp}V$
is finite. Suppose that $0$ is a regular point of $H$. Then
\begin{equation}\label{eq:zero-columns}
\sup_{2^N<4\delta}\sup_{m\in\Z^2}
\|(I-VR_V(-2^N))\delta_m\|_{\ell^1(\Z^2)}<\infty.
\end{equation}
}
\end{lemma}

We defer the proof of this lemma until after the proof of Proposition~\ref{prop:zero-dyadic}.

\begingroup
\abovedisplayskip=6pt plus 2pt minus 2pt
\belowdisplayskip=6pt plus 2pt minus 2pt
\abovedisplayshortskip=3pt plus 1pt minus 1pt
\belowdisplayshortskip=4pt plus 1pt minus 1pt
\clubpenalty=10000
Set $\Lambda_n:=\Lambda\cup\{n\}$ for $n\in\Z^2$.
Since $(I-VR_V(-2^N))\delta_n$ is supported in $\Lambda_n$ and
$(I-R_V(-2^N)V)^*=I-VR_V(-2^N)$, it follows from
Lemma~\ref{lem:zero-columns} and \eqref{eq:zero-factors} that
\begin{equation}\label{eq:zero-piece}
\begin{aligned}
&|\mcaD_{0,N}(t,n,m)|=\Big|\sum_{j\in\Lambda_n}\sum_{k\in\Lambda_m}
\widetilde{\mcaD}_{0,N}(t,j,k)\,
\big((I-VR_V(-2^N))\delta_m\big)(k)\,
\overline{\big((I-VR_V(-2^N))\delta_n\big)(j)}\Big|\\
&\quad\leq\sup_{j\in\Lambda_n,\,k\in\Lambda_m}
|\widetilde{\mcaD}_{0,N}(t,j,k)|\,
\|(I-VR_V(-2^N))\delta_m\|_{\ell^1(\Z^2)}\,
\|(I-VR_V(-2^N))\delta_n\|_{\ell^1(\Z^2)}\\
&\quad\lesssim\sum_{j\in\Lambda_n}\sum_{k\in\Lambda_m}
|\widetilde{\mcaD}_{0,N}(t,j,k)|
\leq\sum_{j\in\Lambda_n}\sum_{k\in\Lambda_m}
\Big(|\mcaD_{01,N}(t,j,k)|+\sum\limits_{\pm}|\mcaD_{02,N}^\pm(t,j,k)|\Big).
\end{aligned}
\end{equation}
Since $\Lambda_n$ and $\Lambda_m$ are independent of $N$, we may interchange
the sum over $N$ with the finite sums over $j$ and $k$.
Summing \eqref{eq:zero-piece} over $N$ and using \eqref{eq:zero-dyadic}, we obtain
\begin{equation}\label{eq:zero-decay}
|\mcaD_0(t,n,m)|
\leq\sum_{2^N<4\delta}|\mcaD_{0,N}(t,n,m)|
\lesssim\sum_{j\in\Lambda_n}\sum_{k\in\Lambda_m}
\Big(\sum_{2^N<4\delta}|\mcaD_{01,N}(t,j,k)|
+\sum\limits_{\pm}\sum_{2^N<4\delta}|\mcaD_{02,N}^\pm(t,j,k)|\Big).
\end{equation}
Each of the sets $\Lambda_n$ and $\Lambda_m$ contains at most $|\Lambda|+1$
points. Thus, it suffices to bound the two sums over $N$ in
\eqref{eq:zero-decay} uniformly in $j,k\in\Z^2$.

\begin{samepage}
\begin{proposition}\label{prop:zero-dyadic}
{\rm
Under the assumptions of Lemma~\ref{lem:zero-columns}, we have
\begin{equation}\label{eq:zero-piece-bounds}
|\mcaD_{01,N}(t,j,k)|\lesssim W_{q_N(j-k)}(t),\qquad
|\mcaD_{02,N}^\pm(t,j,k)|\lesssim\sum_{x,y\in\Lambda}
W_{\max\{q_N(j-x),q_N(y-k)\}}(t),
\end{equation}
where
\begin{equation}\label{eq:zero-weights}
W_q(t):=\frac{q}{(q+|t|)^2},\qquad
q_N(x):=\frac{1+2^{N/2}|x|}{2^N},\qquad q>0,\quad x\in\Z^2.
\end{equation}
Consequently, for $|t|\geq1$,
\begin{equation}\label{eq:zero-sum-bounds}
\sup_{j,k\in\Z^2}\sum_{2^N<4\delta}|\mcaD_{01,N}(t,j,k)|\lesssim |t|^{-1},
\qquad
\sup_{j,k\in\Z^2}\sum_{2^N<4\delta}|\mcaD_{02,N}^\pm(t,j,k)|\lesssim |t|^{-1},
\end{equation}
and therefore, by \eqref{eq:zero-decay}, \eqref{eq:decay-ends} for $j=0$ follows from
$$
|\mcaD_0(t,n,m)|\lesssim |\Lambda_n|\,|\Lambda_m|\,|t|^{-1}
\leq (|\Lambda|+1)^2|t|^{-1}.
$$
}
\end{proposition}
\end{samepage}

By translation invariance, we write $D_N^\pm(\lambda,j,k)=D_N^\pm(\lambda,j-k)$.
To prove Proposition~\ref{prop:zero-dyadic}, we introduce
\begin{equation}\label{eq:zero-transforms}
D_{N,\vartheta}^\pm(u,x):=\int_0^\infty e^{-iu\lambda}\vartheta_N(\lambda)
D_N^\pm(\lambda,x)\,d\lambda,\qquad x\in\Z^2.
\end{equation}

\begin{lemma}\label{lem:D0-free-difference}
{\rm
Let $\vartheta\in C_0^\infty((1/4,4))$ be equal to one on $[1/2,2]$ and set
$\vartheta_N(\lambda):=\vartheta(2^{-N}\lambda)$. Then for every integer $L\geq2$,
\begin{equation}\label{eq:zero-free-bound}
|D_{N,\vartheta}^\pm(u,x)|\lesssim_{\vartheta,L}
\frac1{q_N(x)}\left(1+\frac{|u|}{q_N(x)}\right)^{-L},
\qquad u\in\R,\quad x\in\Z^2,\quad 2^N<4\delta.
\end{equation}
In particular,
\begin{equation}\label{eq:zero-free-time}
|D_{N,\vartheta}^\pm(u,x)|\lesssim_\vartheta W_{q_N(x)}(u),\qquad
\sup_{x\in\Z^2}\int_\R |D_{N,\vartheta}^\pm(u,x)|\,du\lesssim_\vartheta 1.
\end{equation}
}
\end{lemma}

In Lemma~\ref{lem:G-localized-free} the cutoff is fixed away from the thresholds.
For the shrinking cutoffs $\vartheta_N$, the $L^1$ norm of
$\mcaR_{0,\vartheta_N}^\pm(\cdot,0)$ grows at least like $|N|$.
Subtracting $R_0(-2^N)$ cancels the common logarithmic term and restores the
$L^1$ bound in time uniformly in $N$ and $x$.
The pointwise bound $\langle u\rangle^{-5/6}$ in \eqref{eq:G-bounds} is replaced in
\eqref{eq:zero-free-time} by $W_{q_N(x)}(u)$, whose dependence on $N$ allows us to
sum over the dyadic scales.
We defer the proof of Lemma~\ref{lem:D0-free-difference} to the end of this subsection.
\endgroup

With Lemma~\ref{lem:D0-free-difference} and the estimates in \eqref{eq:zero-middle-bound} below,
we can follow the argument for $\mcaG_2^\pm$.
Applying the convolution formula to \eqref{eq:zero-components} as in \eqref{eq:G-convolution}, we obtain
\begin{equation}\label{eq:zero-convolutions}
\begin{aligned}
\mcaD_{01,N}(t,j,k)
&=\frac1{2\pi}\int_\R\widehat{\chi_N}(t-s)
\big(D_{N,\vartheta}^+-D_{N,\vartheta}^-\big)(s,j-k)\,ds,\\
\mcaD_{02,N}^\pm(t,j,k)
&=\frac1{(2\pi)^2}\sum_{x,y\in\Lambda}\int_{\R^2}
\big\langle b_N^\pm(t-r-s)\delta_y,\delta_x\big\rangle
D_{N,\vartheta}^\pm(s,y-k)\,D_{N,\vartheta}^\pm(r,j-x)\,dr\,ds,
\end{aligned}
\end{equation}
where
$$
b_N^\pm(u):=\int_0^4 e^{-iu\lambda}\chi_N(\lambda)
v(\mcaM^\pm(\lambda))^{-1}v\,d\lambda.
$$

\begin{proof}[Proof of Proposition~\ref{prop:zero-dyadic}]
We claim that
\begin{equation}\label{eq:zero-middle-bound}
|\widehat{\chi_N}(u)|\lesssim W_{2^{-N}}(u),\qquad
\|b_N^\pm(u)\|_{\mcaB(\ell^2(\Lambda))}\lesssim W_{2^{-N}}(u).
\end{equation}
Assuming \eqref{eq:zero-middle-bound}, we apply Lemma~\ref{lem:D0-free-difference}
and the convolution estimate in Lemma~\ref{lem:time-weights}(2) to \eqref{eq:zero-convolutions}
and use $q_N(x)\geq2^{-N}$ to obtain
$$
|\mcaD_{01,N}(t,j,k)|
\lesssim (W_{2^{-N}}*W_{q_N(j-k)})(t)
\lesssim W_{\max\{2^{-N},q_N(j-k)\}}(t)=W_{q_N(j-k)}(t)
$$
and
$$
|\mcaD_{02,N}^\pm(t,j,k)|
\lesssim\sum_{x,y\in\Lambda}
(W_{q_N(j-x)}*W_{2^{-N}}*W_{q_N(y-k)})(t)
\lesssim\sum_{x,y\in\Lambda}W_{\max\{q_N(j-x),q_N(y-k)\}}(t).
$$
Since $\Lambda$ is finite and $W_{\max\{p,q\}}\leq W_p+W_q$, summing
\eqref{eq:zero-piece-bounds} over $N$ and applying Lemma~\ref{lem:time-weights}(3)
gives \eqref{eq:zero-sum-bounds}.

To prove \eqref{eq:zero-middle-bound}, recall that
$\chi_N(\lambda)=\xi_1^+(\lambda)\phi(2^{-N}\lambda)$. Thus,
$$
|\operatorname{supp}\chi_N|\lesssim 2^N,\qquad
\|\partial_\lambda^\ell\chi_N\|_\infty\lesssim 2^{-\ell N},
\qquad \ell=0,1,2.
$$
Hence $|\widehat{\chi_N}(u)|\leq\|\chi_N\|_{L^1}\lesssim 2^N$.
For $u\ne0$, two integrations by parts give
$$
\widehat{\chi_N}(u)=-\frac1{u^2}
\int_\R e^{-iu\lambda}\partial_\lambda^2\chi_N(\lambda)\,d\lambda,
\qquad
|\widehat{\chi_N}(u)|\lesssim\frac{2^{-2N}2^N}{u^2}=\frac{2^{-N}}{u^2}.
$$
Combining the two bounds yields
$(1+2^{2N}u^2)|\widehat{\chi_N}(u)|\lesssim2^N$, whence
$$
|\widehat{\chi_N}(u)|\lesssim
\frac{2^N}{1+2^{2N}u^2}
\lesssim\frac{2^N}{(1+2^N|u|)^2}=W_{2^{-N}}(u).
$$

To estimate $b_N^\pm$, let $B^\pm(\lambda):=v(\mcaM^\pm(\lambda))^{-1}v$, so that
$b_N^\pm=\widehat{\chi_N B^\pm}$. By Leibniz's rule and the same integration by parts
as for $\widehat{\chi_N}$, it suffices to show that
\begin{equation}\label{eq:zero-B-derivatives}
\|\partial_\lambda^\ell B^\pm(\lambda)\|_{\mcaB(\ell^2(\Lambda))}
\lesssim 2^{-\ell N},\qquad\lambda\in\operatorname{supp}\chi_N,\quad \ell=0,1,2.
\end{equation}
For $\ell=0$, we apply the limiting absorption principle (Lemma~\ref{LAP-theorem}(ii))
to \eqref{asy expan of regular 0}. Since $0$ is a regular point of $H$, this gives
$$
\|B^\pm(\lambda)\|_{\mcaB(\ell^2(\Lambda))}
\lesssim\|(\mcaM^\pm(\lambda))^{-1}\|_{\mcaB(\ell^2(\Lambda))}\lesssim1,
\qquad\lambda\in\operatorname{supp}\chi_N.
$$
For $\ell=1,2$, we use $(\mcaM^\pm)'=v(D_N^\pm)'v$ and differentiate the inverse to obtain
$$
(B^\pm)'=-B^\pm(D_N^\pm)'B^\pm,\qquad
(B^\pm)''=2B^\pm(D_N^\pm)'B^\pm(D_N^\pm)'B^\pm-B^\pm(D_N^\pm)''B^\pm.
$$
It thus suffices to estimate $\partial_\lambda^\ell D_N^\pm$ on the finite set
$\Lambda=\operatorname{supp}v$. Indeed,
$$
\|\partial_\lambda^\ell D_N^\pm(\lambda)\|_{\mcaB(\ell^2(\Lambda))}
\asymp_\Lambda
\|\partial_\lambda^\ell D_N^\pm(\lambda)\|_{\ell^1(\Lambda)\to\ell^\infty(\Lambda)}
=\max_{j,k\in\Lambda}|\partial_\lambda^\ell D_N^\pm(\lambda,j-k)|.
$$
As $\vartheta_N\equiv1$ near $\operatorname{supp}\chi_N$, Fourier inversion gives,
for $\lambda\in\operatorname{supp}\chi_N$ and $j,k\in\Lambda$,
$$
\partial_\lambda^\ell D_N^\pm(\lambda,j-k)
=\partial_\lambda^\ell\big(\vartheta_N(\lambda)D_N^\pm(\lambda,j-k)\big)
=\frac1{2\pi}\int_\R e^{is\lambda}(is)^\ell D_{N,\vartheta}^\pm(s,j-k)\,ds.
$$
Differentiation under the integral is justified by Lemma~\ref{lem:D0-free-difference}
with $L=4$, which gives
$$
|D_{N,\vartheta}^\pm(s,j-k)|
\lesssim_\vartheta \frac{1}{q_N(j-k)}
\left(1+\frac{|s|}{q_N(j-k)}\right)^{-4}.
$$
For $2^N<4\delta$ and $j,k\in\Lambda$, we have
$$
2^{-N}\leq q_N(j-k)
=2^{-N}\big(1+2^{N/2}|j-k|\big)
\leq 2^{-N}\Big(1+2\sqrt{\delta}\max_{x,y\in\Lambda}|x-y|\Big).
$$
Hence $q_N(j-k)\asymp_\Lambda 2^{-N}$ and
$$
|D_{N,\vartheta}^\pm(s,j-k)|\lesssim_\Lambda 2^N(1+2^N|s|)^{-4}.
$$
Thus, for $\ell=1,2$, setting $w=2^Ns$ gives
$$
|\partial_\lambda^\ell D_N^\pm(\lambda,j-k)|
\lesssim_\Lambda \int_\R |s|^\ell 2^N(1+2^N|s|)^{-4}\,ds
=2^{-\ell N}\int_\R |w|^\ell(1+|w|)^{-4}\,dw
\lesssim 2^{-\ell N}.
$$
This proves \eqref{eq:zero-B-derivatives} and hence \eqref{eq:zero-middle-bound}.
\end{proof}

We now prove Lemmas~\ref{lem:zero-columns} and~\ref{lem:D0-free-difference}.

\begin{proof}[Proof of Lemma~\ref{lem:zero-columns}]
Since $V$ has finite support $\Lambda$, the triangle inequality gives
$$
\|(I-VR_V(-2^N))\delta_m\|_{\ell^1(\Z^2)}
\leq\|\delta_m\|_{\ell^1(\Z^2)}+\|VR_V(-2^N)\delta_m\|_{\ell^1(\Lambda)}
\lesssim 1+\|R_V(-2^N)\delta_m\|_{\ell^\infty(\Lambda)}.
$$
It therefore suffices to prove that for each fixed $k\in\Lambda$,
\begin{equation}\label{eq:zero-G-bound}
\sup_{2^N<4\delta}\sup_{m\in\Z^2}|(R_V(-2^N)\delta_m)(k)|<\infty.
\end{equation}

For each $N$ with $2^N<4\delta$, we claim that
$$
\sup_{m\in\Z^2}|(R_V(-2^N)\delta_m)(k)|=\max_{m\in\Lambda}|(R_V(-2^N)\delta_m)(k)|.
$$
For $m\notin\Lambda$, we take the inner product of $R_V(-2^N)(H+2^N)\delta_m=\delta_m$
with $\delta_k$. Since $\langle\delta_m,\delta_k\rangle=0$ and $V(m)=0$,
\eqref{defin of laplacian} gives
$$
(R_V(-2^N)\delta_m)(k)=\frac{1}{4+2^N}\sum_{\ell=1}^2
\big((R_V(-2^N)\delta_{m+e_\ell})(k)+(R_V(-2^N)\delta_{m-e_\ell})(k)\big).
$$
The $k$th row of the bounded invertible operator $R_V(-2^N)$ is a nonzero sequence in $\ell^2(\Z^2)$,
so its modulus attains a positive maximum. If this occurred at some $m_0\notin\Lambda$, then
$$
|(R_V(-2^N)\delta_{m_0})(k)|
\leq\frac{4}{4+2^N}|(R_V(-2^N)\delta_{m_0})(k)|
<|(R_V(-2^N)\delta_{m_0})(k)|,
$$
a contradiction. Thus, the maximum is attained on $\Lambda$, and
\eqref{eq:zero-G-bound} reduces to proving that
$$
\sup_{2^N<4\delta}|(R_V(-2^N)\delta_m)(k)|<\infty,\qquad k,m\in\Lambda.
$$
For such $k,m$, we have
$$
(R_V(-2^N)\delta_m)(k)=\frac{(VR_V(-2^N)V\delta_m)(k)}{V(k)V(m)}.
$$
Since $V$ is nonzero at every point of the finite set $\Lambda$, it suffices to show that
$$
\sup_{2^N<4\delta}\|VR_V(-2^N)V\|_{\mcaB(\ell^2(\Lambda))}<\infty.
$$
The identity $V-VR_V(-2^N)V=vM^{-1}(-2^N)v$ reduces this to a uniform bound for $vM^{-1}(-2^N)v$.
Since $0$ is a regular point of $H$, Proposition~\ref{propo of inver of M at 0}(1) gives
$$
M^{-1}(-2^N)=QD_0Q+O\!\left(\frac{1}{|\ln 2^N|}\right)
\quad\text{in }\mcaB(0,0)\quad\text{as }N\to-\infty.
$$
As $v$ is bounded, this gives the required uniform bound for $2^N<4\delta$.
\end{proof}

\begin{proof}[Proof of Lemma~\ref{lem:D0-free-difference}]
Set $\mu=2^N$. By \eqref{eq:zero-transforms},
\begin{equation}\label{eq:zero-diff-transform}
D_{N,\vartheta}^\pm(t,x)
=\int_0^\infty e^{-it\lambda}\vartheta_N(\lambda)D_N^\pm(\lambda,x)\,d\lambda.
\end{equation}
Since $D_N^\pm(\lambda)=\mcaR_0^\pm(\lambda)-R_0(-\mu)$ and $h$ is even,
the Fourier representation of the free resolvent gives
$$
D_N^\pm(\lambda,x)=\lim_{\varepsilon\downarrow0}
\frac1{(2\pi)^2}\int_{\T^2}e^{-ix\cdot\xi}
\left(\frac1{h(\xi)-\lambda\mp i\mu\varepsilon}-\frac1{h(\xi)+\mu}\right)d\xi.
$$
Setting $\lambda=\mu s$ and using $\vartheta_N(\mu s)=\vartheta(s)$, we obtain
$$
D_{N,\vartheta}^\pm(t,x)
=\lim_{\varepsilon\downarrow0}\frac{\mu}{(2\pi)^2}
\int_\R\int_{\T^2}e^{-i\mu ts-ix\cdot\xi}\vartheta(s)
\left(\frac1{h(\xi)-\mu s\mp i\mu\varepsilon}-\frac1{h(\xi)+\mu}\right)d\xi\,ds.
$$
Next, set $\xi=\sqrt\mu\,y$ and write
$$
\tau=\mu t,\qquad X=\sqrt\mu\,x,\qquad
\T_\mu^2=[-\pi/\sqrt\mu,\pi/\sqrt\mu]^2,\qquad
p_\mu(y)=\mu^{-1}h(\sqrt\mu\,y).
$$
Since $d\xi=\mu\,dy$ and $h(\sqrt\mu\,y)=\mu p_\mu(y)$, we have
\begin{equation}\label{eq:zero-diff-scaled}
D_{N,\vartheta}^\pm(t,x)=\frac{\mu}{(2\pi)^2}\int_\R\int_{\T_\mu^2}
e^{-i\tau s-iX\cdot y}\vartheta(s)
\left(\frac1{p_\mu(y)-s\mp i0}-\frac1{p_\mu(y)+1}\right)dy\,ds.
\end{equation}
Here we used \eqref{eq:G-boundary-limit} with $\varphi=\vartheta_N$ to interchange
the limit as $\varepsilon\downarrow0$ and the $\lambda$-integral in \eqref{eq:zero-diff-transform}.
Since $\mu q_N(x)=1+|X|$, the desired estimate \eqref{eq:zero-free-bound} takes the form
\begin{equation}\label{eq:zero-diff-target}
|D_{N,\vartheta}^\pm(t,x)|\lesssim_{\vartheta,L}
\frac{\mu}{1+|X|}\left(1+\frac{|\tau|}{1+|X|}\right)^{-L}.
\end{equation}

The first fraction in \eqref{eq:zero-diff-scaled} is singular at $p_\mu(y)=s$.
To locate this singularity, note that for $y\in\T_\mu^2$ the inequality
$2|\theta|/\pi\leq|\sin\theta|\leq|\theta|$ with
$\theta=\sqrt\mu\,y_j/2\in[-\pi/2,\pi/2]$ gives
$$
\frac4{\pi^2}|y|^2\leq p_\mu(y)
=\frac4\mu\sum_{j=1}^2\sin^2\!\left(\frac{\sqrt\mu\,y_j}{2}\right)
\leq |y|^2.
$$
Since $\operatorname{supp}\vartheta\subset(1/4,4)$, we have $1/2<|y|<\pi$ on the singular set.
We isolate this set in a fixed annulus. There we will write the singular factor as a time integral
and apply stationary phase in $y$. The remaining term decays rapidly by integration by parts in $s$ and $y$.
Accordingly, choose $\rho\in C_0^\infty((1/8,8))$ with $\rho=1$ on $[1/4,4]$ and write
$$
D_{N,\vartheta}^\pm(t,x)
=D_{N,\vartheta}^{\pm,1}(t,x)+D_{N,\vartheta}^{\pm,2}(t,x),
$$
where
$$
\begin{aligned}
D_{N,\vartheta}^{\pm,1}(t,x)
&:=\frac{\mu}{(2\pi)^2}\int_\R\int_{\T_\mu^2}
e^{-i\tau s-iX\cdot y}\vartheta(s)\rho(p_\mu(y))
\left(\frac1{p_\mu(y)-s\mp i0}-\frac1{p_\mu(y)+1}\right)dy\,ds,\\
D_{N,\vartheta}^{\pm,2}(t,x)
&:=\frac{\mu}{(2\pi)^2}\int_\R\int_{\T_\mu^2}
e^{-i\tau s-iX\cdot y}\vartheta(s)(1-\rho(p_\mu(y)))
\left(\frac1{p_\mu(y)-s\mp i0}-\frac1{p_\mu(y)+1}\right)dy\,ds.
\end{aligned}
$$

\noindent Thus, the estimate \eqref{eq:zero-diff-target} for $D_{N,\vartheta}^\pm$ reduces to the corresponding
estimates for $D_{N,\vartheta}^{\pm,1}$ and $D_{N,\vartheta}^{\pm,2}$. We treat the simpler term $D_{N,\vartheta}^{\pm,2}$ first.

\smallskip
\noindent\textbf{(1) Estimate for $D_{N,\vartheta}^{\pm,2}$.}
Note that the integrand is nonsingular since $\rho=1$ in a neighborhood of $\operatorname{supp}\vartheta$.
More precisely, $|p_\mu(y)-s|\asymp 1+p_\mu(y)\asymp\langle y\rangle^2$
on the support of $\vartheta(s)(1-\rho(p_\mu(y)))$.
We may therefore omit $\mp i0$ and combine the two fractions to obtain
$$
D_{N,\vartheta}^{\pm,2}(t,x)=\frac{\mu}{(2\pi)^2}
\int_\R\int_{\T_\mu^2}e^{-i\tau s-iX\cdot y}a_\mu(s,y)\,dy\,ds
=:\frac{\mu}{(2\pi)^2}\widehat a_\mu(\tau,X),
$$
where
$$
a_\mu(s,y)=\vartheta(s)(1-\rho(p_\mu(y)))
\frac{1+s}{(p_\mu(y)-s)(p_\mu(y)+1)}.
$$
Subtracting $R_0(-\mu)$ cancels the leading term $1/p_\mu(y)$ for large $|y|$. Hence
$$
|a_\mu(s,y)|\lesssim\mathbf1_{\operatorname{supp}\vartheta}(s)\langle y\rangle^{-4},
\qquad
|D_{N,\vartheta}^{\pm,2}(t,x)|
\lesssim\mu\|a_\mu\|_{L^1(\R\times\T_\mu^2)}
\lesssim\mu\int_{\R^2}\langle y\rangle^{-4}\,dy\lesssim\mu.
$$
This avoids the logarithmic loss $\int_{\T_\mu^2}\langle y\rangle^{-2}\,dy\asymp|\ln\mu|$.
Next, we show that for every integer $M\geq1$,
\begin{equation}\label{eq:zero-diff-rapid}
|D_{N,\vartheta}^{\pm,2}(t,x)|\lesssim_M\mu(1+|\tau|+|X|)^{-M}.
\end{equation}
For $M\geq L$, this gives the desired bound in \eqref{eq:zero-diff-target}, since
$$
|D_{N,\vartheta}^{\pm,2}(t,x)|
\lesssim_M\frac{\mu}{(1+|X|)^M}
\left(1+\frac{|\tau|}{1+|X|}\right)^{-M}
\leq\frac{\mu}{1+|X|}\left(1+\frac{|\tau|}{1+|X|}\right)^{-L}.
$$
To prove \eqref{eq:zero-diff-rapid}, we estimate $\widehat a_\mu(\tau,X)$ by repeated integration by parts.
Choose an integer $k$ with $2k\geq M$ and set
$\mcaL=1-\partial_s^2-\partial_{y_1}^2-\partial_{y_2}^2$.
Then
$$
\mcaL e^{-i\tau s-iX\cdot y}=(1+\tau^2+|X|^2)e^{-i\tau s-iX\cdot y}.
$$
The amplitude $a_\mu$ is compactly supported in $s$, and both $a_\mu$
and $e^{-iX\cdot y}$ are $2\pi/\sqrt\mu$-periodic in each $y_j$ since
$X=\sqrt\mu\,x$ with $x\in\Z^2$. Thus, no boundary terms arise.
Integrating by parts, we obtain
$$
\widehat a_\mu(\tau,X)
=\frac1{(1+\tau^2+|X|^2)^k}
\int_\R\int_{\T_\mu^2}e^{-i\tau s-iX\cdot y}\mcaL^ka_\mu(s,y)\,dy\,ds
$$
and hence
$$
|\widehat a_\mu(\tau,X)|
\leq\frac{\|\mcaL^ka_\mu\|_{L^1(\R\times\T_\mu^2)}}{(1+\tau^2+|X|^2)^k}
\lesssim_k\frac1{(1+\tau^2+|X|^2)^k}
\sum_{j+|\alpha|\leq2k}
\|\partial_s^j\partial_y^\alpha a_\mu\|_{L^1(\R\times\T_\mu^2)}.
$$
It therefore suffices to show that
$$
\sup_{\mu=2^N<4\delta}
\|\partial_s^j\partial_y^\alpha a_\mu\|_{L^1(\R\times\T_\mu^2)}<\infty
\qquad\text{for all }j\geq0\text{ and all multi-indices }\alpha.
$$

For this purpose, write $a_\mu(s,y)=A(s,p_\mu(y))$, where
$$
A(s,r)=\frac{\vartheta(s)(1+s)(1-\rho(r))}{(r-s)(r+1)},\qquad r\geq0.
$$
By the chain rule, $\partial_s^j\partial_y^\alpha a_\mu$ is a finite linear combination of terms of the form
$$
(\partial_s^j\partial_r^k A)(s,p_\mu(y))
\prod_{\ell=1}^k\partial_y^{\gamma_\ell}p_\mu(y),
\qquad |\gamma_\ell|\geq1,\quad \sum_{\ell=1}^k\gamma_\ell=\alpha,
$$
where $k=0$ and the product equals $1$ if $\alpha=0$.
We shall show that, uniformly in $\mu$,
\begin{align*}
|\partial_s^j\partial_r^k A(s,r)|
&\lesssim_{j,k}\mathbf1_{\operatorname{supp}\vartheta}(s)(1+r)^{-2-k},
&&r\geq0,\tag{\theequation a}\label{eq:zero-diff-A-derivatives}\\
|\partial_y^\gamma p_\mu(y)|
&\lesssim_\gamma\langle y\rangle^{2-|\gamma|},
&&y\in\T_\mu^2.\tag{\theequation b}\label{eq:zero-diff-p-derivatives}
\end{align*}
Since $1+p_\mu(y)\asymp\langle y\rangle^2$, these two estimates bound each term by
$$
C_{j,\alpha}\mathbf1_{\operatorname{supp}\vartheta}(s)
\langle y\rangle^{-4-2k}\prod_{\ell=1}^k\langle y\rangle^{2-|\gamma_\ell|}
=C_{j,\alpha}\mathbf1_{\operatorname{supp}\vartheta}(s)
\langle y\rangle^{-4-|\alpha|}.
$$
This gives the required uniform $L^1$ bounds for all derivatives of $a_\mu$.

To prove \eqref{eq:zero-diff-A-derivatives}, note that $\vartheta(s)(1-\rho(r))$ vanishes near $r=s$.
Thus, $A$ extends smoothly by zero across $r=s$, and the estimate follows by compactness for $0\leq r\leq8$.
For $r\geq8$, $\rho(r)=0$ and $r-s\geq r/2$ on $\operatorname{supp}\vartheta$.
Using $\partial_s^a\partial_r^b(r-s)^{-1}=(-1)^b(a+b)!(r-s)^{-1-a-b}$ in the product rule, we obtain
$$
\begin{aligned}
|\partial_s^j\partial_r^k A(s,r)|
&\lesssim_{j,k}\mathbf1_{\operatorname{supp}\vartheta}(s)
\sum_{a=0}^j\sum_{b=0}^k(1+r)^{-1-a-b}(1+r)^{-1-(k-b)}\\
&\lesssim_{j,k}\mathbf1_{\operatorname{supp}\vartheta}(s)(1+r)^{-2-k}.
\end{aligned}
$$

For $|\gamma|\leq2$, \eqref{eq:zero-diff-p-derivatives} follows from $p_\mu(y)\leq |y|^2$,
$\partial_{y_j}p_\mu(y)=2\mu^{-1/2}\sin(\sqrt\mu\,y_j)$ and
\mbox{$|\partial_{y_j}^2p_\mu(y)|\leq2$}, with the mixed second derivatives zero.
For $|\gamma|\geq3$, we use $\mu\langle y\rangle^2\leq\mu+2\pi^2$ to get
$$
|\partial_y^\gamma p_\mu(y)|
=\mu^{|\gamma|/2-1}|(\partial^\gamma h)(\sqrt\mu\,y)|
\lesssim_\gamma\mu^{(|\gamma|-2)/2}
\lesssim_\gamma\langle y\rangle^{2-|\gamma|}.
$$
This proves \eqref{eq:zero-diff-rapid}. We now turn to $D_{N,\vartheta}^{\pm,1}$, which contains the singularity.

\smallskip
\noindent\textbf{(2) Estimate for $D_{N,\vartheta}^{\pm,1}$.}
Since $p_\mu(y)\asymp |y|^2$ and $\operatorname{supp}\rho\subset(1/8,8)$,
the support of $\rho\circ p_\mu$ lies in a fixed annulus
$c_0\leq|y|\leq C_0$. Write $D_{N,\vartheta}^{\pm,1}=I_1^\pm-I_2$, where
$$
\begin{aligned}
I_1^\pm(t,x)&=\frac{\mu}{(2\pi)^2}\int_\R\int_{\T_\mu^2}
e^{-i\tau s-iX\cdot y}\frac{\vartheta(s)\rho(p_\mu(y))}{p_\mu(y)-s\mp i0}\,dy\,ds,\\
I_2(t,x)&=\frac{\mu}{(2\pi)^2}\widehat\vartheta(\tau)
\int_{\T_\mu^2}e^{-iX\cdot y}\frac{\rho(p_\mu(y))}{p_\mu(y)+1}\,dy.
\end{aligned}
$$
Note that $\widehat\vartheta$ is rapidly decreasing and, by \eqref{eq:zero-diff-p-derivatives},
all derivatives of $\rho(p_\mu)/(p_\mu+1)$ are uniformly bounded on the annulus.
Thus, integration by parts in $y$ gives, for every integer $M\geq1$,
$$
|I_2(t,x)|\lesssim_M\mu\langle\tau\rangle^{-M}\langle X\rangle^{-M}
\lesssim_M\mu(1+|\tau|+|X|)^{-M}.
$$

For $I_1^\pm$, we first establish the representation
\begin{equation}\label{eq:zero-diff-half}
I_1^\pm(t,x)=\pm i\mu\int_{\{\pm\sigma>0\}}
\widehat\vartheta(\tau-\sigma)\mcaI_\mu(\sigma,X)\,d\sigma,
\end{equation}
where
$$
\mcaI_\mu(\sigma,X):=\frac1{(2\pi)^2}\int_{\T_\mu^2}
e^{-i(X\cdot y+\sigma p_\mu(y))}\rho(p_\mu(y))\,dy.
$$
Indeed, for $\varepsilon>0$, let $I_{1,\varepsilon}^\pm$ be the integral obtained by replacing
$\mp i0$ with $\mp i\varepsilon$ in $I_1^\pm$. The identity
$$
\frac1{p_\mu(y)-s\mp i\varepsilon}
=\pm i\int_{\{\pm\sigma>0\}}e^{-\varepsilon|\sigma|}e^{-i\sigma(p_\mu(y)-s)}\,d\sigma
$$
and Fubini's theorem give
$$
\begin{aligned}
I_{1,\varepsilon}^\pm(t,x)
&=\frac{\pm i\mu}{(2\pi)^2}\int_\R\int_{\T_\mu^2}\int_{\{\pm\sigma>0\}}
e^{-\varepsilon|\sigma|-i(\tau-\sigma)s-i(X\cdot y+\sigma p_\mu(y))}
\vartheta(s)\rho(p_\mu(y))\,d\sigma\,dy\,ds\\
&=\pm i\mu\int_{\{\pm\sigma>0\}}e^{-\varepsilon|\sigma|}
\left(\int_\R e^{-i(\tau-\sigma)s}\vartheta(s)\,ds\right)\mcaI_\mu(\sigma,X)\,d\sigma.
\end{aligned}
$$
The inner integral equals $\widehat\vartheta(\tau-\sigma)$.
Since $|\mcaI_\mu(\sigma,X)|\lesssim1$ and $\widehat\vartheta\in\mcaS(\R)$,
dominated convergence gives \eqref{eq:zero-diff-half} as $\varepsilon\downarrow0$.

We next prove the following key estimate.
\begin{equation}\label{eq:zero-diff-kernel}
|\mcaI_\mu(\sigma,X)|\lesssim_L
\frac{1}{1+|X|}\left(1+\frac{|\sigma|}{1+|X|}\right)^{-L}.
\end{equation}
Once \eqref{eq:zero-diff-kernel} is established, we obtain \eqref{eq:zero-diff-target} as follows.
To transfer the decay in $\sigma$ to $\tau$, we use
$$
1+\frac{|\tau|}{1+|X|}
\leq\left(1+\frac{|\sigma|}{1+|X|}\right)(1+|\tau-\sigma|).
$$
Substituting \eqref{eq:zero-diff-kernel} into \eqref{eq:zero-diff-half} and setting $v=\tau-\sigma$, we obtain
$$
|I_1^\pm(t,x)|\lesssim_L
\frac{\mu}{1+|X|}\left(1+\frac{|\tau|}{1+|X|}\right)^{-L}
\int_\R(1+|v|)^L|\widehat\vartheta(v)|\,dv.
$$
The integral is finite. The estimate for $I_2$ with $M=L$ gives the same decay,
so $D_{N,\vartheta}^{\pm,1}=I_1^\pm-I_2$ satisfies the required bound.
Together with \eqref{eq:zero-diff-rapid} for $D_{N,\vartheta}^{\pm,2}$, this proves
\eqref{eq:zero-diff-target} and hence \eqref{eq:zero-free-bound}.
For $L=2$ we obtain $|D_{N,\vartheta}^\pm(t,x)|\lesssim_\vartheta W_{q_N(x)}(t)$.
The last assertion follows from $\int_\R W_q(t)\,dt=2$ for every $q>0$.

To prove \eqref{eq:zero-diff-kernel}, consider the phase $\Phi(y)=X\cdot y+\sigma p_\mu(y)$. We have
$$
\nabla\Phi(y)=X+\sigma\nabla p_\mu(y),\qquad
\nabla p_\mu(y)=\frac2{\sqrt\mu}
\big(\sin(\sqrt\mu\,y_1),\sin(\sqrt\mu\,y_2)\big)=2y+O(\mu|y|^3).
$$
On this annulus $0<c\leq|\nabla p_\mu|\leq C$ uniformly in $\mu$, so a critical point requires $c|\sigma|\leq|X|\leq C|\sigma|$.

By the reverse triangle inequality,
$$
\begin{aligned}
|\nabla\Phi(y)|&\geq |X|-C|\sigma|\geq \tfrac12|X|
&&\text{if } |X|\geq 2C|\sigma|,\\
|\nabla\Phi(y)|&\geq c|\sigma|-|X|\geq \tfrac c2|\sigma|
&&\text{if } |X|\leq \tfrac c2|\sigma|.
\end{aligned}
$$
In both ranges $|\nabla\Phi|\gtrsim R:=|X|+|\sigma|$, and \eqref{eq:zero-diff-p-derivatives}
bounds the derivatives of $\Phi/R$ and $\rho\circ p_\mu$ uniformly for $R\geq1$.
Nonstationary phase for $R\geq1$ and the trivial bound for $R<1$ give, for every integer $M\geq1$,
$$
|\mcaI_\mu(\sigma,X)|\lesssim_M (1+R)^{-M}
\leq\begin{cases}
(1+|X|)^{-M},& |X|\geq 2C|\sigma|,\\
(1+|\sigma|)^{-M},& |X|\leq \tfrac c2|\sigma|.
\end{cases}
$$
Taking $M=L$ gives \eqref{eq:zero-diff-kernel}, whose right-hand side is $(1+|X|)^{L-1}(1+R)^{-L}$.

In the remaining range $\tfrac c2|\sigma|<|X|<2C|\sigma|$, we have $1+|X|\asymp1+|\sigma|$.
The trivial bound suffices for $|\sigma|<1$. For $|\sigma|\geq1$, the normalized phase
$\Phi(y)/\sigma=p_\mu(y)+(X/\sigma)\cdot y$ satisfies
$$
\nabla_y^2(\Phi/\sigma)=\nabla^2p_\mu(y)
=2\operatorname{diag}\big(\cos(\sqrt\mu\,y_1),\cos(\sqrt\mu\,y_2)\big)\geq I
$$
on a fixed box containing the annulus for small $\mu$. Thus, any critical point is unique and nondegenerate.
Since $|X/\sigma|\leq2C$, the derivatives of $\Phi/\sigma$ and $\rho\circ p_\mu$ are uniformly bounded.
Two-dimensional stationary phase gives $|\mcaI_\mu(\sigma,X)|\lesssim|\sigma|^{-1}$,
which proves \eqref{eq:zero-diff-kernel} and completes the proof.
\end{proof}

\endgroup
\subsection{ Estimate for $\mcaD_1(t)$}\label{sec:interior-D1}

\begingroup
\abovedisplayskip=4pt plus 1pt minus 2pt
\belowdisplayskip=4pt plus 1pt minus 2pt
\abovedisplayshortskip=1pt plus 1pt minus 1pt
\belowdisplayshortskip=3pt plus 1pt minus 1pt
We now prove \eqref{eq:decay-center}. By \eqref{gt and Djt},
$$
\mcaD_1(t,n,m)
=\sum_{\pm}\int_0^4 e^{-it(4\pm\lambda)}
\xi_1^\pm(\lambda)(\mcaR_V^+-\mcaR_V^-)(4\pm\lambda,n,m)\,d\lambda.
$$
Making the substitutions $u=4+\lambda$ in the ``$+$'' term and $u=4-\lambda$ in the ``$-$'' term, we obtain
$$
\mcaD_1(t,n,m)
=\int_\R e^{-itu}\chi(u)(\mcaR_V^+-\mcaR_V^-)(u,n,m)\,du,
$$
where $\chi\in C_0^\infty((0,8))$ is given by
$$
\chi(u):=
\begin{cases}
\xi_1^-(4-u),&0<u<4,\\
1,&u=4,\\
\xi_1^+(u-4),&4<u<8.
\end{cases}
$$
It follows from \eqref{eq:boundary-symmetric-resolvent} that
$$
\mcaD_1(t,n,m)=\big(\mcaD_{11}+\mcaD_{12}^--\mcaD_{12}^+\big)(t,n,m),
$$
where
$$
\begin{aligned}
\mcaD_{11}(t,n,m)
&:=\int_\R e^{-it\lambda}\chi(\lambda)
(\mcaR_0^+-\mcaR_0^-)(\lambda,n,m)\,d\lambda,\\
\mcaD_{12}^\pm(t,n,m)
&:=\int_\R e^{-it\lambda}\chi(\lambda)
\big[\mcaR_0^\pm(\lambda)v\big(\mcaM^\pm(\lambda)\big)^{-1}
v\mcaR_0^\pm(\lambda)\big](n,m)\,d\lambda.
\end{aligned}
$$

For the free term, Stone's formula gives
$$
\mcaD_{11}(t,n,m)
=2\pi i\big(e^{it\Delta}\chi(-\Delta)\big)(n,m).
$$
By \mbox{\cite[Theorem~3]{SK05}}, we have the free dispersive estimate
\begin{equation}\label{eq:d1-free}
\|e^{it\Delta}\|_{\ell^1(\Z^2)\to\ell^\infty(\Z^2)}
\lesssim\langle t\rangle^{-2/3},\qquad t\in\R.
\end{equation}
To obtain the same decay for $\mcaD_{11}$, it suffices to show that
$\chi(-\Delta)\in\mcaB(\ell^1(\Z^2))$. By Fourier inversion,
$$
\big(\chi(-\Delta)f\big)(n)
=\frac{1}{(2\pi)^2}(K_\chi*f)(n),\qquad
K_\chi(n):=\int_{\T^2}e^{in\cdot\xi}\chi(h(\xi))\,d\xi.
$$
Since $\chi\circ h\in C^\infty(\T^2)$, its Fourier coefficients decay rapidly and $K_\chi\in\ell^1(\Z^2)$.
Young's inequality gives the desired boundedness. Hence, by \eqref{eq:d1-free},
\begin{equation}\label{eq:d11-decay}
\sup_{n,m\in\Z^2}|\mcaD_{11}(t,n,m)|
\lesssim\|e^{it\Delta}\|_{\ell^1\to\ell^\infty}
\|\chi(-\Delta)\|_{\ell^1\to\ell^1}
\lesssim |t|^{-\frac23},\qquad |t|\to\infty.
\end{equation}

\abovedisplayskip=10pt plus 4pt minus 3pt
\belowdisplayskip=10pt plus 4pt minus 3pt
\abovedisplayshortskip=6pt plus 3pt minus 2pt
\belowdisplayshortskip=8pt plus 3pt minus 2pt
For $\mcaD_{12}^\pm$, the logarithmic singularity of the free resolvent again precludes
the $L^1$ bound in time used for $\mcaG_2^\pm$.
Recall that at zero, subtracting $R_0(-2^N)$ removes the leading logarithm from both boundary values on $\lambda\asymp 2^N$.
At $4$ the logarithmic coefficients have opposite signs
(compare \eqref{free expansion at 0} and \eqref{R0 expan at 4}).
The logarithm therefore persists in the free jump, so no common subtraction can remove it
from both boundary values.

To see how the sign affects the decay, we write both terms as time integrals. For $\varepsilon>0$,
$$
R_0(\lambda\pm i\varepsilon)
=(-\Delta-\lambda\mp i\varepsilon)^{-1}
=\pm i\int_0^\infty e^{-\varepsilon r}
e^{\pm ir\lambda}e^{\pm ir\Delta}\,dr.
$$
Applying this formula to both free resolvents and using Fubini's theorem, we obtain
\begin{equation}\label{integral representation of D12}
\begin{aligned}
\mcaD_{12}^\pm(t,n,m)
&=\lim_{\varepsilon\downarrow0}\int_\R e^{-it\lambda}\chi(\lambda)
\big[R_0(\lambda\pm i\varepsilon)v(\mcaM^\pm(\lambda))^{-1}v
R_0(\lambda\pm i\varepsilon)\big](n,m)\,d\lambda\\
&=-\lim_{\varepsilon\downarrow0}\int_{(0,\infty)^2}e^{-\varepsilon(r+s)}
\big\langle b^\pm\big(t\mp(r+s)\big)e^{\pm is\Delta}\delta_m,
e^{\mp ir\Delta}\delta_n\big\rangle_{\ell^2(\Lambda)}\,ds\,dr,
\end{aligned}
\end{equation}
where
\begin{equation}\label{eq:d12-b-def}
b^\pm(u):=\int_\R e^{-iu\lambda}\chi(\lambda)
v(\mcaM^\pm(\lambda))^{-1}v\,d\lambda.
\end{equation}

\begin{proposition}\label{prop:d1-pieces}
{\rm
Let $H=-\Delta+V$, where $V$ is real-valued and $\Lambda=\operatorname{supp}V$
is finite. Suppose that $4$ is a regular point of $H$. Then, as $|t|\to\infty$,
\begin{equation}\label{eq:d12-decay}
\sup_{n,m\in\Z^2}|\mcaD_{12}^\pm(t,n,m)|
=\begin{cases}
O\big(|t|^{-\frac23}\big),&\pm t>0,\\[2pt]
O\big(|t|^{-1}\ln^2|t|\big),&\pm t<0.
\end{cases}
\end{equation}
Thus, combining this estimate with \eqref{eq:d11-decay} for $\mcaD_{11}$, we obtain
$$
\sup_{n,m\in\Z^2}|\mcaD_1(t,n,m)|
=O\big(|t|^{-\frac23}\big),\qquad |t|\to\infty.
$$
}
\end{proposition}

To prove the perturbation estimate \eqref{eq:d12-decay}, it is key to analyze $b^\pm$.
To this end, we make the change of variables $\lambda=4+\omega$ in \eqref{eq:d12-b-def} and obtain
$$
b^\pm(u)=e^{-4iu}\int_{\R}e^{-iu\omega}\chi_4(\omega)
v(\mcaM^\pm(4+\omega))^{-1}v\,d\omega,
$$
where $\chi_4(\omega):=\chi(4+\omega)$, $\operatorname{supp}\chi_4\subset(-2\delta,2\delta)$ and $\chi_4=1$ for $|\omega|\leq\delta$. By Proposition~\ref{propo of inverse of M at 4}(1), we obtain
\begin{equation}\label{eq:d12-b-split}
b^\pm(u)=e^{-4iu}\big(C^\pm\widehat{\chi_4}(u)+\producthat{\chi_4\mcaE^\pm}(u)\big)
=:e^{-4iu}\big(b_c^\pm(u)+b_{\mcaE}^\pm(u)\big),
\end{equation}
where $C^\pm:=v\mcaQ\mcaD_0^\pm\mcaQ v$ and
$$
\mcaE^\pm(\omega):=v(\mcaM^\pm(4+\omega))^{-1}v-C^\pm
\quad(0<|\omega|<2\delta),\qquad \mcaE^\pm(0):=0.
$$
Since $\chi_4\in C_0^\infty(\R)$, $b_c^\pm$ decays rapidly in $u$.
Thus, the key step is to estimate $b_{\mcaE}^\pm$.

\pagebreak
\abovedisplayskip=4pt plus 1pt minus 2pt
\belowdisplayskip=4pt plus 1pt minus 2pt
\abovedisplayshortskip=1pt plus 1pt minus 1pt
\belowdisplayshortskip=3pt plus 1pt minus 1pt
\begin{samepage}
\begin{lemma}\label{lem:d12-threshold}
{\rm
Let $\varphi\in C_0^\infty((-2,2))$ satisfy $0\leq\varphi\leq1$ and $\varphi=1$ on $[-1,1]$.
For $0<\mu<\delta/2$, set $\varphi_\mu(\omega):=\varphi(\omega/\mu)$ and decompose
$$
b_{\mcaE}^\pm(u)=b_{\rm near}^\pm(u)+b_{\rm far}^\pm(u),\qquad
b_{\rm near}^\pm(u):=\producthat{\varphi_\mu\mcaE^\pm}(u),\qquad
b_{\rm far}^\pm(u):=\producthat{(\chi_4-\varphi_\mu)\mcaE^\pm}(u).
$$
Then, uniformly for $0<\mu<\delta/2$,
$$
\int_\R\|b_{\rm far}^\pm(u)\|_{\mcaB(\ell^2(\Lambda))}\,du
+\sup_{u\in\R}\langle u\rangle\,\|b_{\rm far}^\pm(u)\|_{\mcaB(\ell^2(\Lambda))}
\lesssim 1
$$
and
$$
\int_\R\|b_{\rm near}^\pm(u)\|_{\mcaB(\ell^2(\Lambda))}\,du
+\sup_{u\in\R}\langle u\rangle\,\|b_{\rm near}^\pm(u)\|_{\mcaB(\ell^2(\Lambda))}
\lesssim\frac{1}{-\ln\mu}.
$$
As a consequence,
$$
\int_\R\|b^\pm(u)\|_{\mcaB(\ell^2(\Lambda))}\,du\lesssim1,\qquad
\|b^\pm(u)\|_{\mcaB(\ell^2(\Lambda))}\lesssim\langle u\rangle^{-1},\qquad u\in\R.
$$
}
\end{lemma}
\end{samepage}
\endgroup
The proof of Lemma~\ref{lem:d12-threshold} will be given at the end of this subsection.

\begin{proof}[Proof of Proposition~\ref{prop:d1-pieces}]
Since $\chi$ is real-valued, the identities
$(\mcaR_0^\pm(\lambda))^*=\mcaR_0^\mp(\lambda)$ and
$(\mcaM^\pm(\lambda))^*=\mcaM^\mp(\lambda)$ imply
$\mcaD_{12}^\pm(-t)=\big(\mcaD_{12}^\mp(t)\big)^*$.
Thus, it suffices to consider $t\geq2$, with the roles of the two signs reversed for negative times.
We begin with the simpler case of $\mcaD_{12}^-(t)$.

\smallskip
\begingroup
\abovedisplayskip=4pt plus 1pt minus 2pt
\belowdisplayskip=4pt plus 1pt minus 2pt
\abovedisplayshortskip=1pt plus 1pt minus 1pt
\belowdisplayshortskip=3pt plus 1pt minus 1pt
\noindent\textbf{(1) Estimate for $\mcaD_{12}^-(t)$.}
Since $t+r+s>0$ for $r,s\geq0$, Lemma~\ref{lem:d12-threshold} gives
$$
\|b^-(t+r+s)\|_{\mcaB(\ell^2(\Lambda))}\lesssim\frac{1}{t+r+s}
\leq\frac{1}{\sqrt{t+r}\sqrt{t+s}}.
$$
Thus, by \eqref{integral representation of D12} and the Cauchy--Schwarz
inequality in $\ell^2(\Lambda)$,
\begin{equation}\label{eq:d1-separated}
\begin{aligned}
|\mcaD_{12}^-(t,n,m)|
&\lesssim\int_{(0,\infty)^2}
\frac{\|e^{-is\Delta}\delta_m\|_{\ell^2(\Lambda)}\|e^{ir\Delta}\delta_n\|_{\ell^2(\Lambda)}}{\sqrt{t+s}\sqrt{t+r}}\,ds\,dr\\
&=\left(\int_0^\infty\frac{\|e^{-is\Delta}\delta_m\|_{\ell^2(\Lambda)}}{\sqrt{t+s}}\,ds\right)
\left(\int_0^\infty\frac{\|e^{ir\Delta}\delta_n\|_{\ell^2(\Lambda)}}{\sqrt{t+r}}\,dr\right).
\end{aligned}
\end{equation}
To estimate the two factors, note that
$|(e^{\pm is\Delta}\delta_m)(j)|=|\mcaK_1(s,m-j)|$ for $j\in\Lambda$.
Hence Lemma~\ref{lem:app-Ka}(1) gives, for every $S>0$,
\begin{equation}\label{eq:d1-dyadic}
\int_S^{2S}\|e^{\pm is\Delta}\delta_m\|_{\ell^2(\Lambda)}\,ds
\leq\int_S^{2S}\|e^{\pm is\Delta}\delta_m\|_{\ell^1(\Lambda)}\,ds
=\sum_{j\in\Lambda}\int_S^{2S}|\mcaK_1(s,m-j)|\,ds
\lesssim_\Lambda 1.
\end{equation}
This estimate, together with the unitarity of $e^{\pm is\Delta}$ on $\ell^2(\Z^2)$, gives, uniformly in $m\in\Z^2$,
\begingroup
\predisplaypenalty=0
\begin{align}
\int_0^\infty\frac{\|e^{\pm is\Delta}\delta_m\|_{\ell^2(\Lambda)}}{\sqrt{t+s}}\,ds
&=\left(\int_0^1+\int_1^t+\int_t^\infty\right)
\frac{\|e^{\pm is\Delta}\delta_m\|_{\ell^2(\Lambda)}}{\sqrt{t+s}}\,ds\notag\\
&\leq\frac1{\sqrt t}\left(1+\sum_{k=0}^{[\log_2 t]}
\int_{2^k}^{2^{k+1}}\|e^{\pm is\Delta}\delta_m\|_{\ell^2(\Lambda)}\,ds
+\sum_{k=0}^\infty 2^{-k/2}
\int_{2^kt}^{2^{k+1}t}\|e^{\pm is\Delta}\delta_m\|_{\ell^2(\Lambda)}\,ds\right)\notag\\
&\lesssim\frac{1}{\sqrt t}\left(1+\sum_{k=0}^{[\log_2 t]}1+\sum_{k=0}^\infty 2^{-k/2}\right)
\lesssim\frac{\ln(2+t)}{\sqrt t}.\label{eq:d1-weighted}
\end{align}
\endgroup
Applying \eqref{eq:d1-weighted} to both factors in \eqref{eq:d1-separated} gives
$$
\sup_{n,m\in\Z^2}|\mcaD_{12}^-(t,n,m)|
\lesssim\frac{\ln^2(2+t)}{t}\lesssim t^{-1}\ln^2 t,\qquad t\geq2.
$$

\medskip
\noindent\textbf{(2) Estimate for $\mcaD_{12}^+(t)$.}
The argument $t-r-s$ of $b^+$ vanishes on $r+s=t$. We therefore introduce
$$
E_t:=\big\{(r,s)\in(0,\infty)^2:t/2\leq r+s\leq2t\big\}
$$
and split \eqref{integral representation of D12} as
$$
\begin{aligned}
\mcaD_{12}^+(t,n,m)
&=-\lim_{\varepsilon\downarrow0}
\left(\int_{E_t^c}+\int_{E_t}\right)e^{-\varepsilon(r+s)}
\langle b^+(t-r-s)e^{is\Delta}\delta_m,e^{-ir\Delta}\delta_n\rangle_{\ell^2(\Lambda)}\,dr\,ds\\
&=:\mcaD_{12}^{+,1}(t,n,m)+\mcaD_{12}^{+,2}(t,n,m).
\end{aligned}
$$

On $E_t^c$, we have $|t-r-s|\geq(t+r+s)/3$. Applying Lemma~\ref{lem:d12-threshold} as in the estimate for
$\mcaD_{12}^-(t,n,m)$ gives
$$
\sup_{n,m\in\Z^2}|\mcaD_{12}^{+,1}(t,n,m)|
\lesssim t^{-1}\ln^2(2+t)\lesssim t^{-2/3}.
$$

On $E_t$, we observe that
$$
\frac{t}{4}\leq\frac{r+s}{2}\leq\max\{r,s\}\leq r+s\leq 2t,
$$
so at least one of $r$ and $s$ is comparable to $t$. We split $E_t$ into
$$
E_t^{(1)}:=\{(r,s)\in E_t:r\geq s\},\qquad
E_t^{(2)}:=\{(r,s)\in E_t:r<s\}.
$$
By symmetry, it suffices to consider $E_t^{(1)}$. Indeed, $-\Delta$ is real and self-adjoint, so
$(\mcaR_0^\pm(\lambda))^*=\mcaR_0^\mp(\lambda)=\overline{\mcaR_0^\pm(\lambda)}$.
Since $U$, $v$ and $\chi$ are real, $(b^+(u))^*=b^-(-u)=\overline{b^+(u)}$.
Using $e^{-is\Delta}\delta_k=\overline{e^{is\Delta}\delta_k}$, we obtain
$$
\langle b^+(t-r-s)e^{is\Delta}\delta_m,e^{-ir\Delta}\delta_n\rangle
=\langle e^{is\Delta}\delta_m,(b^+(t-r-s))^*e^{-ir\Delta}\delta_n\rangle
=\langle b^+(t-r-s)e^{ir\Delta}\delta_n,e^{-is\Delta}\delta_m\rangle.
$$
Thus, interchanging $r$ and $s$ maps $E_t^{(2)}$ onto $E_t^{(1)}$ up to a null set and exchanges $n$ and $m$.

On $E_t^{(1)}$, we have $t/4\leq r\leq2t$ and $0<s\leq t$. We divide the argument into two cases.

\smallskip
\noindent\underline{\textbf{Case (i) \boldmath$s\geq t/8$.}}
Then $r,s\asymp t$. Since $\Lambda$ is finite, \eqref{eq:d1-free} gives
$$
\|e^{-ir\Delta}\delta_n\|_{\ell^2(\Lambda)}
\leq |\Lambda|^{1/2}\|e^{-ir\Delta}\delta_n\|_{\ell^\infty(\Z^2)}
\lesssim_\Lambda r^{-2/3}\lesssim t^{-2/3}.
$$
Hence, using \eqref{eq:d1-dyadic} on $[t/8,t/4]$, $[t/4,t/2]$ and $[t/2,t]$ and Lemma~\ref{lem:d12-threshold}, we obtain
$$
\begin{aligned}
&\left|\int_{E_t^{(1)}\cap\{s\geq t/8\}}
\langle b^+(t-r-s)e^{is\Delta}\delta_m,e^{-ir\Delta}\delta_n\rangle_{\ell^2(\Lambda)}\,dr\,ds\right|\\
&\quad\lesssim t^{-2/3}\int_{t/8}^t\|e^{is\Delta}\delta_m\|_{\ell^2(\Lambda)}
\left(\int_{t/4}^{2t}\|b^+(t-r-s)\|_{\mcaB(\ell^2(\Lambda))}\,dr\right)ds\\
&\quad\lesssim t^{-2/3}\int_\R\|b^+(u)\|_{\mcaB(\ell^2(\Lambda))}\,du
\lesssim t^{-2/3}.
\end{aligned}
$$

\smallskip
\begin{samepage}
\noindent\underline{\textbf{Case (ii) \boldmath$0<s<t/8$.}}
In this case $t/2-s\leq r\leq2t-s$, so $3t/8\leq r\leq2t$.
The argument in (i) would now give an extra factor of $\ln(2+t)$.
To avoid this loss, we write
$$
\int_{E_t^{(1)}\cap\{0<s<t/8\}}
\langle b^+(t-r-s)e^{is\Delta}\delta_m,e^{-ir\Delta}\delta_n\rangle_{\ell^2(\Lambda)}\,dr\,ds
=\mcaI_t(b_c^+)+\mcaI_t(b_{\mcaE}^+),
$$
where $b_c^+$ and $b_{\mcaE}^+$ are defined in \eqref{eq:d12-b-split}, and
$$
\mcaI_t(q):=\int_0^{t/8}\int_{t/2-s}^{2t-s}e^{-4i(t-r-s)}
\langle q(t-r-s)e^{is\Delta}\delta_m,e^{-ir\Delta}\delta_n\rangle_{\ell^2(\Lambda)}\,dr\,ds.
$$

\end{samepage}
\noindent\makebox[\parindent][c]{$\bullet$}\textbf{The estimate of \boldmath$\mcaI_t(b_c^+)$.}
To this end, we introduce $\zeta\in C_0^\infty((1/4,3))$ with $0\leq\zeta\leq1$
and $\zeta=1$ on $[3/8,2]$. Then $\zeta(r/t)=1$ for $t/2-s\leq r\leq2t-s$.
Outside this interval, $|t-r-s|\geq(t+r+s)/3$.
Since $b_c^+(u)=C^+\widehat{\chi_4}(u)$ and $\chi_4\in C_0^\infty(\R)$, we have
$\|b_c^+(u)\|_{\mcaB(\ell^2(\Lambda))}\lesssim\langle u\rangle^{-1}$.
Extending the $r$-integration as in the estimate for $\mcaD_{12}^{+,1}$ and using the Fourier translation formula, we obtain
$$
\mcaI_t(b_c^+)=\int_0^{t/8}\int_0^\infty\zeta(r/t)\widehat\chi(t-r-s)
\langle C^+e^{is\Delta}\delta_m,e^{-ir\Delta}\delta_n\rangle_{\ell^2(\Lambda)}\,dr\,ds
+O(t^{-1}\ln^2(2+t)).
$$
We may also extend the $s$-integration to $(0,\infty)$.
For $t/8\leq s\leq4t$, the argument in (i) gives $O(t^{-2/3})$ since $r\asymp t$
on the support of $\zeta(r/t)$ and $\widehat\chi\in L^1(\R)$.
For $s>4t$, the estimate on $E_t^c$ gives $O(t^{-1}\ln^2(2+t))$. Thus,
$$
\mcaI_t(b_c^+)=\int_0^\infty\zeta(r/t)
\langle T_m(t-r),e^{-ir\Delta}\delta_n\rangle_{\ell^2(\Lambda)}\,dr+O(t^{-2/3}),
$$
where
$$
T_m(u):=C^+\left(\int_0^\infty\widehat\chi(u-s)e^{is\Delta}\,ds\right)\delta_m.
$$
We next claim that
\begin{equation}\label{eq:d1-Tm-global}
\sup_{m\in\Z^2}\int_\R\|T_m(u)\|_{\ell^2(\Lambda)}\,du\lesssim1.
\end{equation}
This estimate, together with $\|e^{-ir\Delta}\delta_n\|_{\ell^2(\Lambda)}\lesssim t^{-2/3}$ on the support of $\zeta(r/t)$, gives $|\mcaI_t(b_c^+)|\lesssim t^{-2/3}$.

To~prove~\eqref{eq:d1-Tm-global}, we extend the $s$-integration to $\R$ and set
\begin{equation}\label{eq:d1-Tm-full}
T_m^{\rm full}(u):=C^+\left(\int_\R\widehat\chi(u-s)e^{is\Delta}\,ds\right)\delta_m.
\end{equation}
Writing $T_m=(T_m-T_m^{\rm full})+T_m^{\rm full}$ for $u>0$ gives
$$
\int_\R\|T_m(u)\|_{\ell^2(\Lambda)}\,du
\leq\int_{-\infty}^0\|T_m(u)\|_{\ell^2(\Lambda)}\,du
+\int_0^\infty\|T_m(u)-T_m^{\rm full}(u)\|_{\ell^2(\Lambda)}\,du
+\int_0^\infty\|T_m^{\rm full}(u)\|_{\ell^2(\Lambda)}\,du.
$$
The first term involves $u<0<s$. In the second, the contributions from $s>0$ cancel, leaving only $s<0<u$.
Using Minkowski's inequality and $\|e^{is\Delta}\delta_m\|_{\ell^2(\Lambda)}\leq1$, we see that their sum is bounded uniformly in $m$ by
$$
\|C^+\|_{\mcaB(\ell^2(\Lambda))}\int_{\{us<0\}}|\widehat\chi(u-s)|\,ds\,du.
$$
Set $w=u-s$. Then $us<0$ becomes $u(u-w)<0$, which gives $0<u<w$ if $w>0$ and $w<u<0$ if $w<0$.
Both intervals have length $|w|$. Thus, by Tonelli's theorem and the rapid decay of $\widehat\chi$,
$$
\int_{\{us<0\}}|\widehat\chi(u-s)|\,ds\,du
=\int_0^\infty\!|\widehat\chi(w)|\left(\int_0^w 1\,du\right)dw
+\int_{-\infty}^0\!|\widehat\chi(w)|\left(\int_w^0 1\,du\right)dw
=\int_\R |w|\,|\widehat\chi(w)|\,dw<\infty.
$$

\begin{samepage}
For the last term, set $e_\Lambda(\xi)=(e^{ik\cdot\xi})_{k\in\Lambda}$ and
$a(\xi)=\chi(h(\xi))C^+e_\Lambda(\xi)$.
Substituting $\lambda=u-s$ in \eqref{eq:d1-Tm-full} and applying Fourier inversion for the self-adjoint operator $-\Delta$ gives
$$
T_m^{\rm full}(u)
=C^+e^{iu\Delta}\left(\int_\R\widehat\chi(\lambda)e^{-i\lambda\Delta}\,d\lambda\right)\delta_m
=2\pi C^+\Big(\big(e^{iu\Delta}\chi(-\Delta)\delta_m\big)\big|_\Lambda\Big)
=2\pi\big(\mcaK_{a_j}(u,m)\big)_{j\in\Lambda},
$$
\end{samepage}
where $a_j$ is the $j$-th component of $a$. The cutoff $\chi$ vanishes at the energies $0$ and $8$. At the two saddle points,
$$
(C^+e_\Lambda)(\pi e_k)=v\mcaQ\mcaD_0^+\mcaQ v_k=0,\qquad k=1,2.
$$
Thus, every $a_j$ vanishes at all four critical points of $h$.
Applying Lemma~\ref{lem:app-Ka}(2) to each scalar~amplitude~gives
$$
\sup_{m\in\Z^2}\int_0^\infty\|T_m^{\rm full}(u)\|_{\ell^2(\Lambda)}\,du
\leq\sup_{m\in\Z^2}\int_0^\infty\|T_m^{\rm full}(u)\|_{\ell^1(\Lambda)}\,du
\leq 2\pi\sum_{j\in\Lambda}\sup_{m\in\Z^2}\int_\R|\mcaK_{a_j}(u,m)|\,du\lesssim_\Lambda 1.
$$
This proves \eqref{eq:d1-Tm-global}.

\bigskip
\noindent\makebox[\parindent][c]{$\bullet$}\textbf{The estimate of \boldmath$\mcaI_t(b_{\mcaE}^+)$.}
Set $\rho_t=t^{-1/12}$ and $\mu=20\rho_t$. For $t$ sufficiently large, $2\mu<\delta$.
By Lemma~\ref{lem:d12-threshold},
$$
\mcaI_t(b_{\mcaE}^+)=\mcaI_t(b_{\rm near}^+)+\mcaI_t(b_{\rm far}^+),
\qquad b_\nu^+=\widehat{A_\nu^+},\quad \nu\in\{{\rm near},{\rm far}\},
$$
where
$$
A_{\rm near}^+:=\varphi_\mu\mcaE^+,\qquad
A_{\rm far}^+:=(\chi_4-\varphi_\mu)\mcaE^+=(1-\varphi_\mu)\chi_4\mcaE^+.
$$
Since $\chi_4=1$ on $\operatorname{supp}\varphi_\mu$, the supports satisfy
$$
\operatorname{supp} A_{\rm near}^+\subseteq\{|\omega|\leq2\mu\},\qquad
\operatorname{supp} A_{\rm far}^+\subseteq\{\mu\leq|\omega|<2\delta\}.
$$
For $0\leq s\leq t/8$, $\sqrt{t+s}\leq\sqrt{2t}$, so \eqref{eq:d1-weighted} and the estimate for $b_{\rm near}^+$ in Lemma~\ref{lem:d12-threshold} give
$$
|\mcaI_t(b_{\rm near}^+)|\lesssim t^{-2/3}
\left(\int_0^{t/8}\|e^{is\Delta}\delta_m\|_{\ell^2(\Lambda)}\,ds\right)
\left(\int_\R\|b_{\rm near}^+(u)\|_{\mcaB(\ell^2(\Lambda))}\,du\right)
\lesssim t^{-2/3}\frac{\ln(2+t)}{-\ln\mu}
\lesssim t^{-2/3}.
$$

For the far term, Lemma~\ref{lem:d12-threshold} gives, uniformly in $\mu$,
$$
\int_\R\|b_{\rm far}^+(u)\|_{\mcaB(\ell^2(\Lambda))}\,du\lesssim1,\qquad
\|b_{\rm far}^+(u)\|_{\mcaB(\ell^2(\Lambda))}\lesssim\langle u\rangle^{-1}.
$$
Using the second bound to extend the $r$-integration as for $\mcaI_t(b_c^+)$, we obtain
$$
\mcaI_t(b_{\rm far}^+)=\int_0^{t/8}\int_0^\infty\zeta(r/t)e^{-4i(t-r-s)}
\langle b_{\rm far}^+(t-r-s)e^{is\Delta}\delta_m,e^{-ir\Delta}\delta_n\rangle_{\ell^2(\Lambda)}\,dr\,ds
+O(t^{-1}\ln^2(2+t)).
$$
\par
\begin{samepage}
\noindent Combining the first bound with \eqref{eq:d1-free} alone would still cost a factor of $\ln(2+t)$.
To gain decay in $r$, set $\gamma(\theta)=\varphi(\cos\theta/\rho_t)$ and $\gamma_k=\gamma(\xi_k)$. We write
$$
1=\underbrace{(1-\gamma_1)}_{\alpha_1}
 +\underbrace{\gamma_1(1-\gamma_2)}_{\alpha_2}
 +\underbrace{\gamma_1\gamma_2}_{\alpha_3}.
$$
Since $\overline{(e^{-ir\Delta}\delta_n)(j)}=\mcaK_1(r,j-n)$, \eqref{eq:app-Ka} gives
$\mcaI_t(b_{\rm far}^+)=\mcaJ_1+\mcaJ_2+\mcaJ_3+O(t^{-1}\ln^2(2+t))$, where
$$
\mcaJ_\ell:=\sum_{j\in\Lambda}\int_0^{t/8}\int_0^\infty
\zeta(r/t)e^{-4i(t-r-s)}\big(b_{\rm far}^+(t-r-s)e^{is\Delta}\delta_m\big)(j)
\mcaK_{\alpha_\ell}(r,j-n)\,dr\,ds.
$$
\end{samepage}
For $r\asymp t$, consider $\alpha_2$ first. Separating variables as in Subsection~\ref{app:Ka}, we obtain
$$
\mcaK_{\alpha_2}(r,k)=e^{-4ir}K_{k_1}^{\gamma}(r)K_{k_2}^{1-\gamma}(r),\qquad
K_p^b(r):=\frac1{2\pi}\int_{-\pi}^{\pi}e^{-ip\theta+2ir\cos\theta}b(\theta)\,d\theta.
$$
For the phase $\Phi(\theta)=-p\theta+2r\cos\theta$, we have
$|\Phi''|=2r|\cos\theta|$ and $|\Phi'''|=2r|\sin\theta|$.
On the support of $1-\gamma$, we have $|\Phi''|\geq 2r\rho_t$.
For $b=\gamma$ or $1$, we use the second derivative on $\{|\cos\theta|\geq1/2\}$
and the third on its complement. Since $\int_\T|\gamma'|\leq 2\|\varphi'\|_{L^1}$,
Lemma~\ref{lem:app-vdc} applied on each interval gives
$$
|K_p^{1-\gamma}(r)|\lesssim(r\rho_t)^{-1/2},\qquad
|K_p^\gamma(r)|+|K_p^1(r)|\lesssim r^{-1/3}.
$$
Similarly, $\mcaK_{\alpha_1}(r,k)=e^{-4ir}K_{k_1}^{1-\gamma}(r)K_{k_2}^1(r)$.
Thus, for $\ell=1,2$,
$$
\sup_{k\in\Z^2}|\mcaK_{\alpha_\ell}(r,k)|\lesssim(r\rho_t)^{-1/2}r^{-1/3}
\lesssim t^{-19/24}.
$$
Since $r\asymp t$ on the support of $\zeta(r/t)$, it follows from \eqref{eq:d1-weighted} that
$$
|\mcaJ_1|+|\mcaJ_2|\lesssim t^{-19/24}\ln(2+t)
\int_\R\|b_{\rm far}^+(u)\|_{\mcaB(\ell^2(\Lambda))}\,du\lesssim t^{-2/3}.
$$

For $\mcaJ_3$, we use $b_{\rm far}^+=\widehat{A_{\rm far}^+}$, \eqref{eq:app-Ka} and Fubini's theorem to obtain
$$
\begin{aligned}
\mcaJ_3
&=\frac{1}{(2\pi)^2}\sum_{j\in\Lambda}
\int_0^{t/8}\int_\R\int_{\T^2}
e^{-i(t-s)(4+\omega)+i(n-j)\cdot\xi}
\big(A_{\rm far}^+(\omega)e^{is\Delta}\delta_m\big)(j)\,\alpha_3(\xi)\\
&\qquad\qquad{}\times
\left(\int_0^\infty e^{ir(4+\omega-h(\xi))}\zeta(r/t)\,dr\right)
\,d\xi\,d\omega\,ds.
\end{aligned}
$$
We note that for $\omega\in\operatorname{supp}A_{\rm far}^+$ and $\xi\in\operatorname{supp}\alpha_3$, we have
$|\omega|\geq\mu=20\rho_t$ and $\max_k|\cos\xi_k|\leq2\rho_t$, and~so
$$
|h(\xi)-4|\leq2(|\cos\xi_1|+|\cos\xi_2|)\leq8\rho_t,\qquad
|4+\omega-h(\xi)|\geq|\omega|-|h(\xi)-4|\geq12\rho_t.
$$
The rapid decay of $\widehat\zeta$ therefore gives, for every integer $N\geq1$,
$$
\left|\int_0^\infty e^{ir(4+\omega-h(\xi))}\zeta(r/t)\,dr\right|
=\big|t\,\widehat\zeta\big(t(h(\xi)-4-\omega)\big)\big|
\lesssim_N t(1+t|4+\omega-h(\xi)|)^{-N}\lesssim_N t(t\rho_t)^{-N}.
$$
Taking $N=2$ gives $t(t\rho_t)^{-2}=t^{-5/6}$. Since $|1-\varphi_\mu|\leq1$, we have
$\|A_{\rm far}^+\|_{L^1}\leq\|\chi_4\mcaE^+\|_{L^1}\lesssim1$. Thus, by \eqref{eq:d1-weighted}, the finiteness of $\Lambda$ and $|\alpha_3|\leq1$, we obtain
$$
|\mcaJ_3|\lesssim t^{-5/6}\ln(2+t)
\int_\R\|A_{\rm far}^+(\omega)\|_{\mcaB(\ell^2(\Lambda))}\,d\omega
\lesssim t^{-2/3}.
$$
This proves $|\mcaI_t(b_{\rm far}^+)|\lesssim t^{-2/3}$ and completes (ii).
Combining the estimates for (i), (ii), and $E_t^c$, we obtain
\begin{equation*}
\sup_{n,m\in\Z^2}|\mcaD_{12}^+(t,n,m)|\lesssim t^{-2/3},
\qquad t\geq2.
\qedhere
\end{equation*}
\endgroup
\end{proof}

Combining \eqref{eq:d11-decay} and \eqref{eq:d12-decay} with the decomposition
of $\mcaD_1(t)$ proves \eqref{eq:decay-center}.
Since \eqref{eq:decay-g} and \eqref{eq:decay-ends} follow from
Propositions~\ref{prop:G-components} and~\ref{prop:zero-dyadic}, respectively,
this completes the proof of Theorem~\ref{thm:kernel-decay}.

\begin{remark}\label{rem:finite-support-decay}
{\rm
We remark that the finite support $\Lambda$ of $V$ is crucial in the proof of Proposition~\ref{prop:d1-pieces}.
It allows us to apply the free dispersive estimate \eqref{eq:d1-free} to the kernel on $\Lambda\times\Lambda$ and its translates, since
$$
\|e^{it\Delta}\|_{\mcaB(\ell^2(\Lambda))}
\asymp_\Lambda\max_{j,k\in\Lambda}|(e^{it\Delta})(j,k)|
\leq\|e^{it\Delta}\|_{\ell^1\to\ell^\infty}
\lesssim\langle t\rangle^{-2/3}.
$$
}
\end{remark}

We conclude this section with the proof of Lemma~\ref{lem:d12-threshold}.
\begingroup
\abovedisplayskip=10pt plus 3pt minus 2pt
\belowdisplayskip=10pt plus 3pt minus 2pt
\abovedisplayshortskip=5pt plus 2pt minus 1pt
\belowdisplayshortskip=7pt plus 2pt minus 1pt
\begin{proof}[Proof of Lemma~\ref{lem:d12-threshold}]
We first record two estimates for $\mcaE^\pm$ near $\omega=0$.
The limiting absorption principle (Lemma~\ref{LAP-theorem}(ii)) and the expansion in Proposition~\ref{propo of inverse of M at 4}(1) yield
\begin{equation}\label{eq:d12-E-expansion}
\mcaE^\pm(\omega)=C_1^\pm p(\omega)+O\bigl((p(\omega))^2\bigr)
\qquad\text{as }\omega\to0,
\end{equation}
where $p(\omega):=(-\ln|\omega|)^{-1}$, $p(0):=0$ and $C_1^\pm$ is a fixed operator in $\mcaB(\ell^2(\Lambda))$. Moreover, \eqref{R0 expan at 4} and Proposition~\ref{propo of inverse of M at 4}(1) give
$$
(\mcaM^\pm)'(4+\omega)=\omega^{-1}vE_0^\pm v+O(-\ln|\omega|),\qquad
(\mcaM^\pm(4+\omega))^{-1}=\mcaQ\mcaD_0^\pm\mcaQ+O(p(\omega)).
$$
Since $vE_0^\pm v=\mp i\|V\|_{\ell^1}(P_1+P_2)/(4\pi)$,
$\mcaQ vE_0^\pm v=vE_0^\pm v\mcaQ=0$. Differentiating the inverse gives
\begin{equation}\label{eq:d12-E-derivative}
\begin{aligned}
|\omega|\,\|(\mcaE^\pm)'(\omega)\|_{\mcaB(\ell^2(\Lambda))}
&\lesssim \|(\mcaM^\pm(4+\omega))^{-1}vE_0^\pm v(\mcaM^\pm(4+\omega))^{-1}\|+|\omega|(-\ln|\omega|)\\
&\lesssim (p(\omega))^2+|\omega|(-\ln|\omega|)\lesssim (p(\omega))^2.
\end{aligned}
\end{equation}

\smallskip
\noindent\textbf{(1) Estimate for $\boldsymbol{b_{\rm far}^\pm}$.}
Since $2\mu<\delta$, we have $A_{\rm far}^\pm:=(\chi_4-\varphi_\mu)\mcaE^\pm=(1-\varphi_\mu)\chi_4\mcaE^\pm$.
By \eqref{eq:d12-E-expansion} and \eqref{eq:d12-E-derivative}, $\chi_4\mcaE^\pm$ is continuous at zero and its derivative is integrable there.
Using $\|\varphi_\mu'\|_{L^1}=\|\varphi'\|_{L^1}$, we obtain
$$
\|A_{\rm far}^\pm\|_{L^1}+\|(A_{\rm far}^\pm)'\|_{L^1}
\leq\|\chi_4\mcaE^\pm\|_{L^1}+\|(\chi_4\mcaE^\pm)'\|_{L^1}
+\|\varphi'\|_{L^1}\|\chi_4\mcaE^\pm\|_{L^\infty}\lesssim1.
$$
Estimating directly for $|u|\leq1$ and integrating by parts once for $|u|>1$ gives
$\|b_{\rm far}^\pm(u)\|_{\mcaB(\ell^2(\Lambda))}\lesssim\langle u\rangle^{-1}$ uniformly in $\mu$.

For the $L^1$ bound, we indicate the cutoff scale by a second subscript.
Fix $\mu_*=\delta/4$. By Lemma~\ref{LAP-theorem}(ii) and the finite support of $V$,
$\mcaE^\pm(\omega)=V-V\mcaR_V^\pm(4+\omega)V-C^\pm$ is $C^2$ for $0<|\omega|<2\delta$.
The amplitude $(\chi_4-\varphi_{\mu_*})\mcaE^\pm$ is therefore $C^2$ and compactly supported away from zero.
Two integrations by parts give $\|b_{{\rm far},\mu_*}^\pm(u)\|\lesssim\langle u\rangle^{-2}$.
Since $b_{\mcaE}^\pm$ is independent of the cutoff scale,
$$
b_{{\rm far},\mu}^\pm=b_{{\rm far},\mu_*}^\pm+b_{{\rm near},\mu_*}^\pm-b_{{\rm near},\mu}^\pm.
$$
Applying the estimate proved in (2) below at $\mu_*$ and $\mu$ gives
$\|b_{{\rm far},\mu}^\pm\|_{L^1}\lesssim1$ uniformly in $\mu$.

\smallskip
\noindent\textbf{(2) Estimate for $\boldsymbol{b_{\rm near}^\pm}$.}
Set $\Phi_\mu^\pm:=\varphi_\mu\mcaE^\pm$, so that $b_{\rm near}^\pm=\widehat{\Phi_\mu^\pm}$.
\par
\begingroup
\abovedisplayskip=5pt plus 2pt minus 1pt
\belowdisplayskip=5pt plus 2pt minus 1pt
\abovedisplayshortskip=2pt plus 1pt
\belowdisplayshortskip=4pt plus 1pt minus 1pt
\textbf{(a)} For $|u|\leq1$, \eqref{eq:d12-E-expansion} gives
$\|b_{\rm near}^\pm(u)\|\leq\|\Phi_\mu^\pm\|_{L^1}\lesssim\mu p(2\mu)\lesssim p(\mu)$.
For $|u|>1$, integrating by parts on $(-\infty,-\varepsilon)$ and $(\varepsilon,\infty)$ gives
\begin{equation}\label{eq:d12-Phi-parts}
iu\int_{|\omega|>\varepsilon}e^{-iu\omega}\Phi_\mu^\pm(\omega)\,d\omega
=e^{-iu\varepsilon}\Phi_\mu^\pm(\varepsilon)-e^{iu\varepsilon}\Phi_\mu^\pm(-\varepsilon)
+\int_{|\omega|>\varepsilon}e^{-iu\omega}(\Phi_\mu^\pm)'(\omega)\,d\omega.
\end{equation}
Since $\operatorname{supp}\varphi_\mu'\subseteq\{\mu\leq|\omega|\leq2\mu\}$ and
$\|\varphi_\mu'\|_{L^\infty}\lesssim\mu^{-1}$, the product rule together with
\eqref{eq:d12-E-expansion} and \eqref{eq:d12-E-derivative} yields
$$
\int_\R\|(\Phi_\mu^\pm)'(\omega)\|_{\mcaB(\ell^2(\Lambda))}\,d\omega
\lesssim\frac1\mu\int_{\mu\leq|\omega|\leq2\mu}p(\omega)\,d\omega
+\int_0^{2\mu}\frac{p(\omega)^2}{\omega}\,d\omega
\lesssim p(2\mu)\lesssim p(\mu).
$$
Letting $\varepsilon\downarrow0$ on both sides of \eqref{eq:d12-Phi-parts}
and using \eqref{eq:d12-E-expansion}, we obtain
$$
|u|\,\|b_{\rm near}^\pm(u)\|_{\mcaB(\ell^2(\Lambda))}
=\left\|\int_\R e^{-iu\omega}(\Phi_\mu^\pm)'(\omega)\,d\omega\right\|_{\mcaB(\ell^2(\Lambda))}
\leq\int_\R\|(\Phi_\mu^\pm)'(\omega)\|_{\mcaB(\ell^2(\Lambda))}\,d\omega\lesssim p(\mu).
$$

\textbf{(b)} For the Fourier $L^1$ estimate, let $\mu_j=2^{-j}\mu$, $\phi_j=\varphi_{\mu_j}$ and
$\psi_j=\phi_j-\phi_{j+1}$ for $j\geq0$. For $\omega\neq0$,
$$
\varphi_\mu(\omega)=\phi_0(\omega)
=\lim_{N\to\infty}\big(\phi_0(\omega)-\phi_{N+1}(\omega)\big)
=\lim_{N\to\infty}\sum_{j=0}^N\psi_j(\omega)
=\sum_{j\geq0}\psi_j(\omega).
$$
This identity, combined with $\mcaE^\pm(0)=0$, gives
\begin{equation}\label{eq:d12-Phi-split}
\Phi_\mu^\pm
=\sum_{j\geq0}\psi_j\mcaE^\pm
=\sum_{j\geq0}\psi_j\big(\mcaE^\pm-C_1^\pm p(\mu_j)+C_1^\pm p(\mu_j)\big)
=C_1^\pm\sum_{j\geq0}p(\mu_j)\psi_j+\sum_{j\geq0}\Psi_j^\pm,
\end{equation}
where $\Psi_j^\pm:=\psi_j\big(\mcaE^\pm-C_1^\pm p(\mu_j)\big)$.
Since $\mcaE^\pm$ is bounded near zero and $p(\mu_j)\leq p(\mu)$,
$$
p(\mu_j)\|\psi_j\|_{L^1}+\|\Psi_j^\pm\|_{L^1(\R;\mcaB(\ell^2(\Lambda)))}
\lesssim\|\psi_j\|_{L^1}\lesssim\mu_j.
$$
Thus, both series converge absolutely in $L^1$ with respect to $\omega$.
Taking Fourier transforms, we obtain
$$
b_{\rm near}^\pm(u)
=C_1^\pm\int_\R e^{-iu\omega}\sum_{j\geq0}p(\mu_j)\psi_j(\omega)\,d\omega
+\sum_{j\geq0}\widehat{\Psi_j^\pm}(u).
$$

For the first term, shifting the index in the sum containing $\phi_{j+1}$ gives
$$
\sum_{j=0}^N p(\mu_j)\psi_j
=\sum_{j=0}^N p(\mu_j)\phi_j-\sum_{j=1}^{N+1}p(\mu_{j-1})\phi_j
=p(\mu)\phi_0+\sum_{j=1}^N\big(p(\mu_j)-p(\mu_{j-1})\big)\phi_j-p(\mu_N)\phi_{N+1}.
$$
Thus, taking Fourier transforms gives
$$
\int_\R e^{-iu\omega}\sum_{j=0}^N p(\mu_j)\psi_j(\omega)\,d\omega
=p(\mu)\widehat{\phi_0}(u)
+\sum_{j=1}^N\big(p(\mu_j)-p(\mu_{j-1})\big)\widehat{\phi_j}(u)
-p(\mu_N)\widehat{\phi_{N+1}}(u).
$$
By scaling, $\widehat{\phi_j}(u)=\mu_j\widehat\varphi(\mu_j u)$ and
$\|\widehat{\phi_j}\|_{L^1}=\|\widehat\varphi\|_{L^1}$. As $p(\mu_j)\downarrow0$, the right-hand side has $L^1$ norm at most
$$
\Bigl(p(\mu)+\sum_{j=1}^N\big(p(\mu_{j-1})-p(\mu_j)\big)+p(\mu_N)\Bigr)
\|\widehat\varphi\|_{L^1}=2p(\mu)\|\widehat\varphi\|_{L^1}.
$$
By $L^1$ convergence in $\omega$, taking $N\to\infty$ gives pointwise convergence in $u$. Fatou's lemma yields
\begin{equation}\label{eq:d12-Fatou}
\int_\R\Bigl|\int_\R e^{-iu\omega}\sum_{j\geq0}p(\mu_j)\psi_j(\omega)\,d\omega\Bigr|\,du
\leq 2p(\mu)\|\widehat\varphi\|_{L^1}\lesssim p(\mu).
\end{equation}

\abovedisplayskip=5pt plus 2pt minus 1pt
\belowdisplayskip=5pt plus 2pt minus 1pt
\abovedisplayshortskip=2pt plus 1pt
\belowdisplayshortskip=4pt plus 1pt minus 1pt
For the second term, we first note that
\begin{equation}\label{eq:d12-Psi-norms}
\|\Psi_j^\pm(u)\|_{\mcaB(\ell^2(\Lambda))}
\leq\|\Psi_j^\pm(u)\|
\leq\sqrt{|\Lambda|}\,\|\Psi_j^\pm(u)\|_{\mcaB(\ell^2(\Lambda))},
\end{equation}
where $\Psi_j^\pm(u;k,l)$ denotes the kernel of $\Psi_j^\pm(u)$ and
$$
\|\Psi_j^\pm(u)\|:=\Bigl(\sum_{k,l\in\Lambda}|\Psi_j^\pm(u;k,l)|^2\Bigr)^{1/2}.
$$

\noindent Assuming \eqref{eq:d12-Psi-norms}, which we prove below, we combine its first inequality with Cauchy--Schwarz and Plancherel's theorem to obtain
$$
\begin{aligned}
\int_\R\|\widehat{\Psi_j^\pm}(u)\|_{\mcaB(\ell^2(\Lambda))}\,du
&\leq\int_\R\|\widehat{\Psi_j^\pm}(u)\|\,du\\
&=\int_\R\langle u\rangle^{-1}\langle u\rangle\|\widehat{\Psi_j^\pm}(u)\|\,du
\lesssim\bigg(\sum_{k,l\in\Lambda}\int_\R(1+u^2)|\widehat{\Psi_j^\pm}(u;k,l)|^2\,du\bigg)^{1/2}\\
&=\sqrt{2\pi}\,\bigg(\sum_{k,l\in\Lambda}\int_\R
\bigl(|\Psi_j^\pm(x;k,l)|^2+|\partial_x\Psi_j^\pm(x;k,l)|^2\bigr)\,dx\bigg)^{1/2}.
\end{aligned}
$$

\noindent Note that $\mu_j/2\leq|\omega|\leq2\mu_j$ on $\operatorname{supp}\psi_j$, so that
$$
|p(\omega)-p(\mu_j)|=p(\omega)p(\mu_j)\big|\ln(|\omega|/\mu_j)\big|\lesssim p(\mu_j)^2.
$$
Using $|\psi_j'|\lesssim\mu_j^{-1}$ and the bounds on $\mcaE^\pm$ and its derivative, we obtain
$$
\|\Psi_j^\pm\|_{L^\infty(\R;\mcaB(\ell^2(\Lambda)))}
+\mu_j\|(\Psi_j^\pm)'\|_{L^\infty(\R;\mcaB(\ell^2(\Lambda)))}\lesssim p(\mu_j)^2.
$$
\abovedisplayskip=7pt plus 3pt minus 1pt
\belowdisplayskip=7pt plus 3pt minus 1pt
\abovedisplayshortskip=4pt plus 2pt minus 1pt
\belowdisplayshortskip=5pt plus 2pt minus 1pt
Applying the Fourier estimate to $\Psi_j^\pm(\mu_j\,\cdot)$ and using the second inequality in \eqref{eq:d12-Psi-norms} gives
$$
\begin{aligned}
\left(\int_\R\|\widehat{\Psi_j^\pm}(u)\|_{\mcaB(\ell^2(\Lambda))}\,du\right)^2
&\lesssim \frac{1}{\mu_j}\sum_{k,l\in\Lambda}\int_\R
\big(|\Psi_j^\pm(x;k,l)|^2+\mu_j^2|\partial_x\Psi_j^\pm(x;k,l)|^2\big)\,dx\\
&\leq\frac{|\Lambda|}{\mu_j}\int_{\mu_j/2\leq|x|\leq2\mu_j}
\big(\|\Psi_j^\pm(x)\|_{\mcaB(\ell^2(\Lambda))}^2+\mu_j^2\|(\Psi_j^\pm)'(x)\|_{\mcaB(\ell^2(\Lambda))}^2\big)\,dx
\\
&\lesssim p(\mu_j)^4.
\end{aligned}
$$
Thus,
$$
\int_\R\|\widehat{\Psi_j^\pm}(u)\|_{\mcaB(\ell^2(\Lambda))}\,du\lesssim p(\mu_j)^2.
$$
Since $p(\mu_{j-1})-p(\mu_j)=(\ln2)p(\mu_{j-1})p(\mu_j)\geq(\ln2)p(\mu_j)^2$ for $j\geq1$, we separate the $j=0$ term and sum over $j\geq1$ to obtain
$$
\sum_{j\geq0}\int_\R\|\widehat{\Psi_j^\pm}(u)\|_{\mcaB(\ell^2(\Lambda))}\,du
\lesssim\sum_{j\geq0}p(\mu_j)^2
\leq p(\mu)^2+\frac{p(\mu)}{\ln2}\lesssim p(\mu).
$$
Applying this bound and \eqref{eq:d12-Fatou} to the Fourier transform of \eqref{eq:d12-Phi-split}, we obtain
$$
\int_\R\|b_{\rm near}^\pm(u)\|_{\mcaB(\ell^2(\Lambda))}\,du
\lesssim p(\mu)=\frac{1}{-\ln\mu}.
$$

It remains to prove \eqref{eq:d12-Psi-norms}. For $\|f\|_{\ell^2(\Lambda)}=1$, Cauchy--Schwarz gives
$$
\|\Psi_j^\pm(u)f\|_{\ell^2(\Lambda)}^2
=\sum_{k\in\Lambda}\left|\sum_{l\in\Lambda}\Psi_j^\pm(u;k,l)f(l)\right|^2
\leq\sum_{k,l\in\Lambda}|\Psi_j^\pm(u;k,l)|^2.
$$
Taking the supremum over all such $f$ proves the first inequality. For the second, we have
\begin{equation*}
\sum_{k,l\in\Lambda}|\Psi_j^\pm(u;k,l)|^2
=\sum_{l\in\Lambda}\|\Psi_j^\pm(u)\delta_l\|_{\ell^2(\Lambda)}^2
\leq\sum_{l\in\Lambda}\|\Psi_j^\pm(u)\|_{\mcaB(\ell^2(\Lambda))}^2\|\delta_l\|_{\ell^2(\Lambda)}^2
=|\Lambda|\,\|\Psi_j^\pm(u)\|_{\mcaB(\ell^2(\Lambda))}^2.
\qedhere
\end{equation*}
\par\endgroup
\end{proof}
\endgroup

\section{An alternative characterization of threshold states}\label{sec of charac}
In this section, we provide the proofs of Lemmas \ref{another chara of zero reson}
and \ref{anothe char of 4 resonan}, thereby giving an alternative characterization
of the threshold states at $0$ and $4$ in terms of the
projection subspaces $S_j\ell^2(\Z^2)$ and
$\mcaS_j\ell^2(\Z^2)$, respectively. 
\subsection{Proof of Lemma \ref{another chara of zero reson}}\label{subsec of cha at 0}
\begin{lemma}\label{lemma of decom of B0vf}
{\rm Let $H=-\Delta+V$ with
$|V(n)|\lesssim\langle n\rangle^{-\beta}$
for some $\beta>6$. If $f\in\ell^2(\Z^2)$ satisfies $\langle f,v\rangle=0$,
then there exists $\alpha>1$ such that
\begin{equation}\label{B0vf1}
(B_0vf)(n)=\frac{1}{2\pi}\sum\limits_{j=1}^{2}\left<f,J_jv\right>\frac{n_j}{\left<n\right>^2}+\psi(n),\qquad |\psi(n)|\lesssim\left<n\right>^{-\alpha}.
\end{equation}
Therefore, $B_0vf\in\ell^p(\Z^2)$ for all $2<p\leq\infty$.
    }
\end{lemma}
The proof of this lemma will be provided at the end of this subsection.

\begin{proof}[Proof of Lemma {\rm\ref{another chara of zero reson}}]
{\bf{(1)}~``$\bm{\Longrightarrow}$"} Let $f\in S_1\ell^2(\Z^2)$.
Since $QTf=0$ and $P+Q=I$, the definition of $P$ gives
\begin{equation}\label{Tf c0v} (U+vB_0v)f=Tf=PTf=c_0v,\qquad c_0=\|V\|^{-1}_{\ell^1}\left<Tf,v\right>.
\end{equation}
Set $\phi:=c_0-B_0vf$.
Multiplying \eqref{Tf c0v} by $U$ and using $U^2=I$,
we obtain $f=Uv\phi$ and hence $vf=V\phi$.
Since
$\langle f,v\rangle=0$, 
Lemma \ref{lemma of decom of B0vf} yields $B_0vf\in \underset{2<p\leq\infty} {\bigcap}\ell^{p}(\Z^2)$. Moreover, $-\Delta B_0=\delta_0$ gives
$$H\phi=(-\Delta+V)\phi=\Delta B_0vf+V\phi=-vf+vf=0.$$ 
\vskip0.1cm
``$\bm{\Longleftarrow}$" Suppose that there exists $\phi=c+\varphi$ such that $H\phi=0$, where $\varphi\in\underset{2<p\leq\infty} {\bigcap}\ell^{p}(\Z^2)$. Let $f:=Uv\phi$. We claim that 
$$f\in S_1\ell^2(\Z^2)\quad {\rm and} \quad \phi=c_0-B_0vf,\quad c_0=\|V\|^{-1}_{\ell^1}\left<Tf,v\right>
.$$

(i) \underline{$\left<f,v\right>=0$.} Choose $\eta\in C_0^\infty(\R^2)$ such that
$\eta=1$ on $\{|x|\leq1\}$ and
$\eta=0$ on $\{|x|>2\}$, and set $$ F(\delta)=\sum\limits_{n\in\Z^2}V(n)\phi(n)\eta(\delta n),\qquad\delta>0.$$ 
On one hand, since $V\phi\in\ell^1(\Z^2)$, by Lebesgue's dominated convergence theorem, 
\begin{equation*}
\left<f,v\right>=\sum\limits_{n\in\Z^2}V(n)\phi(n)=\sum\limits_{n\in\Z^2}V(n)\phi(n)\lim\limits_{\delta\rightarrow0}\eta(\delta n)=\lim\limits_{\delta\rightarrow0} F(\delta). 
\end{equation*}
On the other hand, for any $0<\delta<1$, using $V\phi=\Delta\phi$ and shifting
the summation indices, we obtain
\begin{equation*}
F(\delta)=\sum\limits_{n\in\Z^2}(\Delta\varphi)(n)\eta(\delta n)=\sum\limits_{n\in\Z^2}\varphi(n)(\Delta G_{\delta})(n),\qquad G_{\delta}(n):=\eta(\delta n).
\end{equation*}
 By means of the differential mean value theorem, we derive
 \begin{equation*}
  (\Delta G_{\delta})(n)=\delta^2\Big((\partial^2_1\eta)(\delta(n_1+\Theta_1),\delta n_2)+(\partial^2_2\eta)(\delta n_1,\delta(n_2+\Theta_2))\Big),\quad \Theta_j\in[0,2].  
 \end{equation*}
 Therefore, using H\"{o}lder's inequality and the support of $\eta$, we obtain
 \begin{equation*}
  |F(\delta)| \lesssim \delta^{\frac{2}{p}}\|\varphi\|_{\ell^p}\quad{\rm for\ some}\  p\in (2,\infty),  
 \end{equation*}
 which implies that $\lim\limits_{\delta\rightarrow0}F(\delta)=0$. Hence $\left<f,v\right>=0$.
\vskip0.1cm
(ii) \underline{$QTf=0$.} By (i) and Lemma \ref{lemma of decom of B0vf},
$B_0vf\in\ell^\infty(\Z^2)$.
Moreover, $H\phi=0$ and $-\Delta B_0=\delta_0$ give  $\Delta(\phi+B_0vf)
    =V\phi-vf=0.$ Thus, $\phi+B_0vf$ is bounded and discrete harmonic.
By \cite{BLMS22}, it is constant, so $\phi=\widetilde c-B_0vf$ for some $\widetilde c\in\C$.
Consequently, 
\begin{equation*}
    Tf=Uf+vB_0vf
    =v(\phi+B_0vf)
    =\widetilde c\,v.
\end{equation*}
Taking the inner product with $v$, we obtain $\widetilde{c}=\|V\|^{-1}_{\ell^1}\left<Tf,v\right>$. It follows that $QTf=0$.
Together with (i), this proves that
$f\in S_1\ell^2(\Z^2)$ and $\phi=c_0-B_0vf$.
\vskip0.2cm
{\bf{(2)}} ``$\bm{\Longrightarrow}$" Let $f\in S_2\ell^2(\Z^2)$. Then $f\in S_1\ell^2(\Z^2)$ and $Tf=0$. By (1), $\exists~\phi=-B_0vf\in \ell^p(\Z^2)$ for any $2<p\leq\infty$, such that $H\phi=0$.
\vskip0.1cm
``$\bm{\Longleftarrow}$" Suppose that
$\phi\in\bigcap\limits_{2<p\leq\infty}\ell^p(\Z^2)$
satisfies $H\phi=0$, and set $f:=Uv\phi$.
By part (1), $f\in S_1\ell^2(\Z^2)$ and
$\phi=c_0-B_0vf$. Hence, $c_0=\phi+B_0vf\in \underset{2<p\leq\infty} {\bigcap}\ell^{p}(\Z^2)$, which forces $c_0=0$. Thus, $Tf=PTf=c_0v=0$, and hence
$f\in S_2\ell^2(\Z^2)$.
\vskip0.2cm
{\bf{(3)}} ``$\bm{\Longrightarrow}$" Let $f\in S_3\ell^2(\Z^2)$.
Since $f\in S_2\ell^2(\Z^2)$, part (2) implies that
$\phi:=-B_0vf$ satisfies $H\phi=0$. Combining \eqref{B0vf1} and $\left<f,J_jv\right>=0$ for $j=1,2$, we further obtain $\phi=-B_0vf=-\psi\in\ell^2(\Z^2).$ 
\vskip0.1cm
``$\bm{\Longleftarrow}$"
Suppose that $\phi\in\ell^2(\Z^2)$ satisfies $H\phi=0$,
and set $f:=Uv\phi$.
Since $\ell^2(\Z^2)\subseteq\ell^p(\Z^2)$ for every
$2<p\leq\infty$, by part (2), $f\in S_2\ell^2(\Z^2)$ and $\phi=-B_0vf$.
Lemma \ref{lemma of decom of B0vf} therefore gives
\begin{equation*}
\phi(n)=-\sum\limits_{j=1}^{2}c_j\frac{n_j}{\left<n\right>^2}-\psi(n),\qquad c_j=\frac{1}{2\pi}\left<f,J_jv\right>,\qquad \psi\in\ell^2(\Z^2).
\end{equation*}
Thus,
\begin{equation*}
\varphi(n):=(c_1n_1+c_2n_2)\left<n\right>^{-2}=-\psi(n)-\phi(n)\in\ell^2(\Z^2).
\end{equation*}
Suppose that $(c_1,c_2)\neq(0,0)$, and set 
$$u:=\lambda^{-1}(c_1,c_2),\qquad \lambda:=\sqrt{|c_1|^2+|c_2|^2}>0.$$
Define $\mcaD:=\{n\neq0:|u\cdot n|\geq\frac{1}{2}|n|\}$. $M_0\geq1$ and $C_R:=\{n\in \mcaD:R\leq |n|< R+1\}$. Then we have
\begin{equation*}
\sum\limits_{\mcaD\cap\{|n|\geq M_0\}}|\varphi(n)|^2=\sum\limits_{R=M_0}^{+\infty}\sum\limits_{n\in C_R}|\varphi(n)|^2=\sum\limits_{R=M_0}^{+\infty}\sum\limits_{n\in C_R}\frac{|\lambda u\cdot n|^2}{\left<n\right>^4}\gtrsim \lambda^2\sum\limits_{R=M_0}^{+\infty}R\cdot \frac{1}{R^2}=+\infty.
\end{equation*}
In the last inequality we used $|C_R|\asymp R$.
This contradicts $\varphi\in\ell^2(\Z^2)$.
Hence $c_1=c_2=0$, and therefore
$f\in S_3\ell^2(\Z^2)$.
\end{proof}
\begin{proof}[{\rm\bf{ Proof of Lemma \ref{lemma of decom of B0vf}}}]
Recall from Remark \ref{remark of free resolvent expansion} that $B_0(n)=\mathscr{B}(n)+C$. Since $\left<f,v\right>=0$, we have $B_0vf=\mathscr{B}vf$. It therefore suffices to establish the following
asymptotic expansion for sufficiently large $|n|$:
\begin{equation}\label{nbig phi0vf}
    (\mathscr{B}vf)(n)=\frac{1}{2\pi}\sum\limits_{j=1}^{2}\left<f,J_jv\right>\frac{n_j}{\left<n\right>^2}+\varphi(n), \qquad |\varphi(n)|\lesssim\left<n\right>^{-\alpha},\quad \alpha>1. 
\end{equation}
Now assume that $|n|\geq4$. Using $\left<f,v\right>=0$, $\mathscr{B}(0)=0$ and \eqref{relation of mathscrB and g0}, we obtain
\begin{align*}
    &(\mathscr{B}vf)(n)=\sum\limits_{m\in\Z^2}\big(\mathscr{B}(n-m)-G_d(n)\big)(vf)(m)\\
    &=\sum\limits_{m\neq n}\big(\mathscr{B}(n-m)-G_d(n-m)\big)(vf)(m)+\sum\limits_{m\neq n}\big(G_d(n-m)-G_d(n)\big)(vf)(m)-G_d(n)v(n)f(n)\\
&=:\Phi_1(n)+\Phi_2(n)+\Phi_3(n).
\end{align*}
Since $G_d(n)=-\frac{1}{2\pi}\big(\ln|n|+\gamma+\frac{1}{2}\ln8\big)$, the decay assumption on $V$ yields
\begin{equation}\label{Phi3}
    |\Phi_3(n)|\lesssim \left<n\right>^{-\frac{\beta}{2}+1}.
\end{equation}
For $\Phi_1(n)$, it follows from
\eqref{relation of mathscrB and g0} that 
\begin{equation*}
    |\Phi_1(n)|\lesssim \big(\Phi*|vf|\big)(n), \qquad \Phi(n)={\bm 1}_{\{n\neq0\}}(n)|n|^{-2}.
\end{equation*}
We decompose
\begin{equation*}
\big(\Phi*|vf|\big)(n)=\Big(\sum\limits_{|m|\leq |n|/2}+\sum\limits_{\substack{|m|> |n|/2\\m\neq n}}\Big)\frac{1}{|n-m|^2}|v(m)f(m)|=:G_1(n)+G_2(n).
\end{equation*}
 Since $|n-m|\asymp|n|$ for $|m|\leq|n|/2$, we have
 $|G_1(n)|\lesssim \left<n\right>^{-2}.$ For $G_2(n)$,
H\"{o}lder's inequality yields
 \begin{align*}
    |G_2(n)|^2&\lesssim \sum\limits_{m\in D}|n-m|^{-4}\left<m\right>^{-\beta},\qquad D=\{m\neq n:|m|>|n|/2\},\\
&\lesssim\left<n\right>^{-\beta}\Big(\sum\limits_{1\leq|n-m|\leq|n|/4}+\sum\limits_{\substack{m\in D\\ |n-m|>|n|/4}}|m|^{-4}\Big)\lesssim\left<n\right>^{2-\beta}.
 \end{align*} 
Consequently,
\begin{equation}\label{Phi1}
     |\Phi_1(n)|\lesssim \left<n\right>^{\max\{-2,1-\beta/2\}}.
 \end{equation}
 For $\Phi_2(n)$, we first decompose $\Phi_2(n)$ into the following three parts:
 \begin{equation}\label{Phi2}
     \Phi_2(n)= -\frac{1}{2\pi}\sum\limits_{j=1}^{3}\sum\limits_{m\in R_j}(\ln|n-m|-\ln|n|)v(m)f(m)=:-\frac{1}{2\pi}\sum\limits_{j=1}^{3}\Phi_{2j}(n),
 \end{equation}
 where $R_1=\{m\neq n:0<|n-m|\leq2\}$, and
 $$R_2=\{m\neq n: |n-m|>2,|m|\geq|n|/8\},\qquad
     R_3=\{m\neq n: |n-m|>2,|m|<|n|/8\}.$$
Since $\beta>6$, we can choose $2<\varepsilon_1<\beta/2-1$ and $1<\varepsilon_2<\beta/2-2$, such that 
\begin{equation}\label{phi21}
    |\Phi_{21}(n)|\lesssim \sum\limits_{m\in R_1}(1+\ln|n|)|v(m)f(m)|\lesssim\left<n\right>^{1-\varepsilon_1}\big\|\left<m\right>^{-\beta/2+\varepsilon_1}\big\|_{\ell^2}\cdot\|f\|_{\ell^2}\lesssim\left<n\right>^{1-\varepsilon_1},
\end{equation}
and 
\begin{equation}\label{phi22}
    |\Phi_{22}(n)|\leq\sum\limits_{m\in R_2}\big|\ln|n-m|-\ln |n|\big|\cdot|v(m)f(m)|\lesssim\sum\limits_{m\in R_2}\left<m\right>^{-\beta/2+1}|f(m)|\lesssim\left<n\right>^{-\varepsilon_2}.
\end{equation}
For $j=3$, we rewrite
\begin{equation*}
    \Phi_{23}(n)=\frac{1}{2}\sum\limits_{m\in R_3}\ln\Big(\frac{|n-m|}{|n|}\Big)^2v(m)f(m)=\frac{1}{2}\sum\limits_{m\in R_3}\ln\Big(1+\frac{|m|^2}{|n|^2}-2\frac{n\cdot m}{|n|^2}\Big)v(m)f(m).
\end{equation*}
Let $h(n,m)=\frac{|m|^2}{|n|^2}-2\frac{n\cdot m}{|n|^2}$. Since $|m|\leq\frac{|n|}{8}$, we have $|h(n,m)|\leq1/2$. By Taylor expansion, 
\begin{equation*}
\ln\big(1+h(n,m)\big)=h(n,m)+h^2(n,m)\rho{(h(n,m))},\quad |\rho{(h(n,m))}|\leq \mcaC\ {\rm for}\ |h(n,m)|\leq1/2.
\end{equation*}
Therefore, we further derive
\begin{align}\label{phi23}
\begin{split}
    \Phi_{23}(n)
 &=-\sum\limits_{m\in \Z^2}\frac{n\cdot m}{\left<n\right>^2}v(m)f(m)-\sum\limits_{m\in \Z^2}\frac{n\cdot m}{|n|^2\left<n\right>^2}v(m)f(m)+\sum\limits_{m\in \Z^2\setminus R_3}\frac{n\cdot m}{|n|^2}v(m)f(m)\\
 &\quad+\frac{1}{2}\sum\limits_{m\in R_3}\Big(\frac{|m|^2}{|n|^2}-2\frac{n\cdot m}{|n|^2}\Big)^2\rho(h(n,m))\Big)v(m)f(m)+\frac{1}{2}\sum\limits_{m\in R_3}\frac{|m|^2}{|n|^2}v(m)f(m)\\
&=:-\sum\limits_{j=1}^{2}\left<f,J_jv\right> \frac{n_j}{\left<n\right>^2}+\psi_{23}(n).
\end{split}
\end{align}
Here $|\psi_{23}(n)|\lesssim\left<n\right>^{-2}$ follows from the definition of $R_3$ and the decay condition of $V$. Hence, combining \eqref{Phi3}--\eqref{phi23}, the desired \eqref{nbig phi0vf} is proven.
\end{proof}
\subsection{Proof of Lemma {\rm\ref{anothe char of 4 resonan}}}
\begin{lemma}\label{lemma of further property of S1}
{\rm Let $H=-\Delta+V$ with $|V(n)|\lesssim \left<n\right>^{-\beta}$ for some $\beta>6$. Denote $$\Gamma_4=\{\xi\in\T^2:h(\xi)=4\}.$$
Assume that $f\in S_1\ell^2(\Z^2)$. Then $\mcaF vf|_{\Gamma_4}=0$ and
$F^\pm_0vf\in\ell^2(\Z^2)$. 
    }
\end{lemma}
\begin{proof}
(1) Let $g=vf$. Since $\beta>6$, it follows that $g\in\ell^{2,s}(\Z^2)$ for $3<s\leq \beta/2$. By the Sobolev embedding theorem, we obtain $\mcaF{g}\in C^{2}(\T^2)$. We claim that $\mcaF{g}|_{\Gamma_4}=0$. Assuming this claim for the moment, we conclude that there exists $q(\xi)\in C(\T^2)$ such that $(\mcaF{g})(\xi)=(h(\xi)-4)q(\xi)$. Hence, for any $\varepsilon>0$, 
\begin{equation*}
\mcaF({R_0(4\pm i\varepsilon)g})(\xi)-q(\xi)=\frac{(\mcaF{g})(\xi)}{h(\xi)-4\mp i\varepsilon}-q(\xi)=\frac{\pm i\varepsilon q(\xi)}{h(\xi)-4\mp i\varepsilon}.
\end{equation*}
 For any $\sigma>0$, since $q\in C(\T^2)$, by Lebesgue's dominated convergence theorem, it yields that
\begin{equation*}
    \|R_0(4\pm i\varepsilon)g-\mcaF^{-1}{q}\|^2_{\ell^{2,-\sigma}}\leq \|R_0(4\pm i\varepsilon)g-\mcaF^{-1}{q}\|^2_{\ell^2}=\int_{\T^2}\frac{\varepsilon^2|q(\xi)|^2}{(h(\xi)-4)^2+\varepsilon^2}d\xi\to 0,\quad \varepsilon\to 0.
\end{equation*}
On the other hand, since $\left<f,v_k\right>=0$ for $k=1,2$, we have
$E^\pm_0g=0$. Taking $\omega=\pm i\varepsilon$
in \eqref{R0 expan at 4}, we obtain
 \begin{equation*}
R_0(4\pm i\varepsilon)g=F^\pm_0g+r(\varepsilon)g\quad \text{in}\quad \ell^{2,-\sigma}(\Z^2),\qquad \varepsilon\to0, 
\end{equation*}
where $\|r(\varepsilon)\|_{\mcaB(\sigma,-\sigma)}=O(\varepsilon|\ln\varepsilon|)$ for some $3<\sigma\leq \beta/2$. Consequently, 
\begin{equation*}
    \|R_0(4\pm i\varepsilon)g-F^\pm_0g\|_{\ell^{2,-\sigma}}\leq \|r(\varepsilon)g\|_{\ell^{2,-\sigma}}\lesssim \varepsilon|\ln\varepsilon|\|g\|_{\ell^{2,\sigma}}\to 0,\qquad \varepsilon\to0.
\end{equation*}
Comparing the two limits in $\ell^{2,-\sigma}(\Z^2)$, we conclude that $F^\pm_0 g=\mcaF^{-1}q\in\ell^2(\Z^2)$. 
\vskip0.1cm
{\emergencystretch=2em (2) We now return to the claim $\mcaF g|_{\Gamma_4}=0$.  Since $f\in\mcaS_1\ell^2(\Z^2)$, it follows that $\mcaF{g}(\pi e_k)=(2\pi)^{-1}\left<f,v_k\right>=0$ for $k=1,2$. Therefore, it remains to show $\mcaF{g}(\xi)=0$ for any $\xi\in\Gamma_4^{\rm reg}$, where 
  $$\Gamma_4^{\rm reg}=\{\xi\in\Gamma_4:\nabla h(\xi)\neq0\}.$$} 
 Indeed, let $\xi_0\in\Gamma_4^{\rm reg}$. Since $\nabla h(\xi_0)\neq0$, there exist a neighborhood $U(\xi_0)$ of $\xi_0$ and a constant $c(\xi_0)>0$, such that $|(\nabla h)(\xi)|\geq c(\xi_0)>0$ for all $\xi\in U(\xi_0)$. Choose an open neighborhood $U_1$ of $\xi_0$ such that $\overline{U_1}\subset U(\xi_0)$, and take $ \varphi\in C_0^\infty(U(\xi_0))$ satisfying $0\leq\varphi\leq1$ and $\varphi\equiv1\  \text{on}\  U_1.$ Then
\begin{equation*}
    0\leq \int_{\T^2}\frac{\varepsilon\varphi(\xi)|\mcaF{g}(\xi)|^2d\xi}{(h(\xi)-4)^2+\varepsilon^2}\leq\int_{\T^2}\frac{\varepsilon|\mcaF{g}(\xi)|^2d\xi}{(h(\xi)-4)^2+\varepsilon^2}=\varepsilon\|R_0(4\pm i\varepsilon)g\|^2_{\ell^2}\to0 ,\quad\varepsilon\to0,
\end{equation*}
where we used the fact that $\mcaQ\mcaT^\pm f=0$ and
\begin{equation*}
0=\operatorname{Im}\left<\mcaT^\pm f,f\right>=\operatorname{Im}\left<F^\pm_0g,g\right>= \pm\lim\limits_{\varepsilon>0,\varepsilon\to0}\varepsilon\| R_0(4\pm i\varepsilon)g\|^2_{\ell^2}.
\end{equation*}
This combined with coarea formula, yields that
\begin{align*}
0&=\lim\limits_{\varepsilon>0,\varepsilon\to0}\int_{\T^2}\frac{\varepsilon\varphi(\xi)|(\mcaF{g})(\xi)|^2d\xi}{(h(\xi)-4)^2+\varepsilon^2}=\lim\limits_{\varepsilon>0,\varepsilon\to0}\int_{\R}\frac{\varepsilon}{\lambda^2+\varepsilon^2}\int_{\Gamma_{4+\lambda}}\frac{\varphi(\xi)|(\mcaF{g})(\xi)|^2}{|\nabla h(\xi)|}d\sigma_{4+\lambda}(\xi)d\lambda\\
&=\pi \int_{\Gamma_4}\frac{\varphi(\xi)|(\mcaF{g})(\xi)|^2}{|\nabla h(\xi)|}d\sigma_{4}(\xi).
\end{align*}
Consequently, the continuity of $\mcaF{g}$ implies that $(\mcaF{g})(\xi)=0$ on $\Gamma_4\cap \{\varphi(\xi)>0\}$. In particular, since $\varphi(\xi_0)=1>0$, it follows that $(\mcaF{g})(\xi_0)=0$. Therefore, $\mcaF{g}|_{\Gamma_4}=0$.
\end{proof}
\begin{remark}\label{remark of more cancelation}
{\rm Interestingly, we further observe that the vanishing of $\mcaF g$ on
$\Gamma_4$ implies $(\partial_j\mcaF g)(\pi e_k)=0$ for any $j,k\in\{1,2\}$. Consequently,
\begin{equation*}
\left<f,J_jv_k\right>=0\qquad \text{for any}~j,k\in\{1,2\}.
\end{equation*}
To see this, we consider $(\partial_j\mcaF g)(\pi e_2)$
as an example. In the domain $\T^2=(-\pi,\pi]^2$,
the set $\Gamma_4$ is given by
$$
\Gamma_4
=\bigl\{\xi\in(-\pi,\pi]^2:|\xi_1|+|\xi_2|=\pi\bigr\}.
$$
The two line segments meeting at $(0,\pi)$ from the left and right
are parametrized by $(t,\pi+t)$ for $-\pi<t\leq0$ and
$(s,\pi-s)$ for $0\leq s\leq \pi$, respectively.
Since $\mcaF g|_{\Gamma_4}=0$, expanding $\mcaF g$
at $(0,\pi)$ along each segment gives
$$
\begin{aligned}
0=(\mcaF g)(t,\pi+t)
&=t\big(
    (\partial_1\mcaF g)(0,\pi)+(\partial_2\mcaF g)(0,\pi)
  \big)+O(t^2),
  && t\to0^-,\\
0=(\mcaF g)(s,\pi-s)
&=s\big(
    (\partial_1\mcaF g)(0,\pi)-(\partial_2\mcaF g)(0,\pi)
  \big)+O(s^2),
  && s\to0^+.
\end{aligned}
$$
Hence, $(\partial_j\mcaF g)(0,\pi)=0$ for $j=1,2$.
    }
\end{remark}
Moreover, we remark that the assumption
$f\in\mcaS_1\ell^2(\Z^2)$ in Lemma
\ref{lemma of further property of S1}
can be weakened.
Indeed, under the same decay assumption on $V$,
the same conclusion holds whenever the equation
$(-\Delta-4)u=vf$ admits an $\ell^2(\Z^2)$ solution.
More precisely, we have the following corollary.
\begin{corollary}\label{corollary}
{\rm Let $H=-\Delta+V$, where $|V(n)|\lesssim \left<n\right>^{-\beta}$ for some $\beta>6$, and let $f\in\ell^2(\Z^2)$. Suppose that $u\in\ell^2(\Z^2)$ satisfies 
$(-\Delta-4)u=vf$.
Then $\mcaF vf|_{\Gamma_4}=0$ and $u=F^\pm_0vf$.
    }
\end{corollary}
\begin{proof}
Taking the discrete Fourier transform of
$(-\Delta-4)u=vf$, we obtain $(h(\xi)-4)(\mcaF u)(\xi)=(\mcaF vf)(\xi)$. By the decay assumption on $V$ and the Sobolev
embedding theorem, we have
$\mcaF{vf}\in C^1(\T^2)$.
It follows from the proof of Proposition A.3
in \cite{CHY26} that $\mcaF vf|_{\Gamma_4}=0$. In particular, $\left<f,v_k\right>=2\pi(\mcaF vf)(\pi e_k)=0$ for $k=1,2$. Thus, the argument in the proof of
Lemma \ref{lemma of further property of S1}(1)
yields $u=F^\pm_0vf$.
\end{proof}
\begin{proof}[Proof of Lemma {\rm\ref{anothe char of 4 resonan}}]
Without loss of generality,  in this proof, we assume that $v_1$ and $v_2$
are linearly independent. Indeed, if they are linearly
dependent, then $v_2=\pm v_1$, and the argument can be
adapted straightforwardly to this simpler case.
\vskip0.1cm
    {\bf{(1)}} ``$\bm{\Longrightarrow}$" Let $f\in\mcaS_1\ell^2(\Z^2)$ and $\widetilde{v}_2=v_2-\|V\|^{-1}_{\ell^1}\left<v_2,v_1\right>v_1$. Then $\mcaQ\mcaT^\pm f=0$ and $\{v_1,\widetilde{v}_2\}$ consists of an orthogonal basis of $\mcaP\ell^2(\Z^2)$.
    Using $\mcaQ\mcaT^\pm f=0$ and $\mcaP+\mcaQ=I$, we have
    \begin{align*}
    (U+vF^\pm_0v)f&=\mcaT^\pm f=\mcaP \mcaT^\pm f=\|V\|^{-1}_{\ell^1}\left<\mcaP\mcaT^\pm f,v_1\right>v_1+\|\widetilde{v}_2\|^{-2}_{\ell^2}\left<\mcaP\mcaT^\pm f,\widetilde{v}_2\right>\widetilde{v}_2=c_1v_1+c_2v_2,
    \end{align*}
where 
\begin{equation}\label{c1c2}
c_1=\|V\|^{-1}_{\ell^1}\big(\left<\mcaP\mcaT^{\pm}f,v_1\right>-c_2\left<v_2,v_1\right>\big),\qquad c_2=\|\widetilde{v}_2\|^{-2}_{\ell^2}\left<\mcaP\mcaT^{\pm}f,\widetilde{v}_2\right>.
\end{equation}
Multiplying both sides by $U$, we obtain
$$
f=Uv
\left(c_1(-1)^{n_1}+c_2(-1)^{n_2}
-(F_0^\pm vf)(n)\right).
$$
Let $\phi(n)=c_1(-1)^{n_1}+c_2(-1)^{n_2}
-(F_0^\pm vf)(n)$. By Lemma \ref{lemma of further property of S1}, $F_0^\pm vf\in\ell^2(\Z^2)$, we have $\phi\in\mcaB$. Moreover, since $vf=V\phi$ and $(\Delta+4)F^\pm_0=-\delta_0$, we have
\begin{equation*}
    (H-4)\phi=(-\Delta-4+V)\phi=(\Delta+4)F_0^\pm vf+V\phi=-vf+vf=0.
\end{equation*}
``$\bm{\Longleftarrow}$" Suppose that $\phi\in\mcaB$ and $H\phi=4\phi$. Then there exists $\widetilde{c}_1,\widetilde{c}_2\in\C$ and $u\in\ell^2(\Z^2)$ such that $\phi(n)=\widetilde{c}_1(-1)^{n_1}+\widetilde{c}_2(-1)^{n_2}+u(n)$. Let $f=Uv\phi$. Since $H\phi=4\phi$, it follows that $$(-\Delta-4)u=(-\Delta-4)\phi=-V\phi=-vf.$$
By Corollary \ref{corollary}, we have $\mcaF vf|_{\Gamma_4}=0$ and $u=-F^\pm_0vf$. In particular, since $\pi e_k\in\Gamma_4$ for $k=1,2$, we obtain  $\left<f,v_k\right>=2\pi(\mcaF vf)(\pi e_k)=0$.
This shows that $f\in\mcaQ\ell^2(\Z^2)$. Moreover, 
\begin{equation*}
    \mcaT^\pm f=(U+vF^\pm_0v)f=v\phi-vu=\widetilde{c}_1v_1+\widetilde{c}_2v_2.
\end{equation*}
This yields $\mcaQ\mcaT^\pm f=0$, $\widetilde{c}_1=c_1$ and $\widetilde{c}_2=c_2$ with $c_1,c_2$ defined in \eqref{c1c2}. Hence, $f\in\mcaS_1\ell^2(\Z^2)$ and 
\begin{equation*}
\phi(n)=c_1(-1)^{n_1}+c_2(-1)^{n_2}
-(F_0^\pm vf)(n).
\end{equation*}
\vskip0.1cm
{\bf{(2)}} ``$\bm{\Longrightarrow}$" Let $f\in\mcaS_2\ell^2(\Z^2)$. Then $f\in\mcaS_1\ell^2(\Z^2)$ and $\mcaT^\pm f=0$. It follows from (1) that there exists $\phi=-F^\pm_0vf\in\ell^2(\Z^2)$ such that $H\phi=4\phi$. 
\vskip0.1cm
``$\bm{\Longleftarrow}$" Suppose that $\phi\in\ell^2(\Z^2)$ such that $H\phi=4\phi$. Let $f=Uv\phi$. Then $(-\Delta-4)\phi=-V\phi=-vf.$ It follows from (1)``$\bm{\Longleftarrow}$" that $\phi=-F^\pm_0vf$, $f\in\mcaS_1\ell^2(\Z^2)$ and $\mcaT^\pm f=0$. Therefore $f\in\mcaS_2\ell^2(\Z^2)$. This completes the proof.
\end{proof}

\appendix
\section{Auxiliary estimates}\label{app:auxiliary}

This appendix collects the auxiliary estimates for oscillatory integrals and time weights
used in Section~\ref{sec:pointwise-decay} to prove the $\ell^1$--$\ell^\infty$ decay bound
in Theorem~\ref{pointwise decay theorem}.

\subsection{Estimates for oscillatory integrals}\label{app:Ka}

\begin{lemma}\label{lem:app-vdc}
{\rm
(van der Corput, \cite[Chapter~VIII, (6), p.~334]{Ste93})
Let $J$ be a compact interval, $k\geq1$ an integer and $\phi\in C^k(J;\R)$.
Suppose that $|\phi^{(k)}(\theta)|\geq\rho>0$ on $J$ and, if $k=1$,
that $\phi'$ is monotone. Then for every $b\in C^1(J)$,
$$
\left|\int_J e^{i\phi(\theta)}b(\theta)\,d\theta\right|
\lesssim_k \rho^{-1/k}
\left(\|b\|_{L^\infty(J)}+\int_J|b'(\theta)|\,d\theta\right).
$$
}
\end{lemma}

\begin{lemma}\label{lem:app-Ka}
{\rm
For $a\in C^\infty(\T^2)$, $s\in\R$ and $m=(m_1,m_2)\in\Z^2$, define
\begin{equation}\label{eq:app-Ka}
\mcaK_a(s,m):=\frac{1}{(2\pi)^2}\int_{\T^2}
e^{-im\cdot\xi-ish(\xi)}a(\xi)\,d\xi,
\qquad h(\xi)=4-2\cos\xi_1-2\cos\xi_2.
\end{equation}
Then the following estimates hold.

\smallskip
\noindent\textbf{(1)} For every $S>0$,
\begin{equation}\label{eq:app-Ka-dyadic}
\sup_{m\in\Z^2}\int_S^{2S}|\mcaK_a(s,m)|\,ds\lesssim_a 1.
\end{equation}

\smallskip
\noindent\textbf{(2)} Suppose that $a$ vanishes at every critical point of $h$.
Then
\begin{equation}\label{eq:app-Ka-min}
\int_S^{2S}|\mcaK_a(s,m)|\,ds
\lesssim_a\min\left\{\frac{S}{\left<m\right>},\frac{\left<m\right>}{S}\right\},\qquad S\geq1.
\end{equation}
In particular,
\begin{equation}\label{eq:app-Ka-L1}
\sup_{m\in\Z^2}\int_\R|\mcaK_a(s,m)|\,ds\lesssim_a 1.
\end{equation}

\smallskip
\noindent\textbf{(3)} Suppose that $|h(\xi)-4|\geq d$ on
$\operatorname{supp}a$ for some $d>0$. Then
\begin{equation}\label{eq:app-Ka-away}
\sup_{m\in\Z^2}|\mcaK_a(s,m)|\lesssim_{a,d}\langle s\rangle^{-5/6},
\qquad s\in\R.
\end{equation}
}
\end{lemma}

\begin{proof}
\textbf{(1)} Since $a\in C^\infty(\T^2)$, we have the Fourier expansion (see \cite[Corollary~3.3.10(a)]{Gra14})
\begin{equation}\label{eq:app-Ka-series}
a(\xi)=\sum_{k\in\Z^2}\alpha_k e^{ik\cdot\xi},\qquad
\sum_{k\in\Z^2}|\alpha_k|<\infty.
\end{equation}
Thus, by \eqref{eq:app-Ka},
$$
\mcaK_a(s,m)=\sum_{k\in\Z^2}\alpha_k \mcaK_1(s,m-k).
$$
It suffices to consider $a\equiv1$. Separating variables, we obtain
$$
\mcaK_1(s,m)=e^{-4is}K_{m_1}(s)K_{m_2}(s),\qquad
K_\ell(s):=\frac{1}{2\pi}\int_{-\pi}^{\pi}
e^{-i\ell\theta+2is\cos\theta}\,d\theta,\quad \ell\in\Z.
$$
By the Cauchy--Schwarz inequality, it remains to show that
\begin{equation}\label{eq:app-K1-dyadic}
\sup_{\ell\in\Z}\int_S^{2S}|K_\ell(s)|^2\,ds\lesssim 1.
\end{equation}

Set $\phi(\theta)=-\ell\theta+2s\cos\theta$ and split the integral over $\T$ into the regions
$\{|\sin\theta|\leq1/2\}$ and $\{|\sin\theta|\geq1/2\}$.
On the first region, $|\cos\theta|\geq\sqrt3/2$, so $|\phi''(\theta)|\geq\sqrt3\,s$.
Applying Lemma~\ref{lem:app-vdc} on each component gives
$$
\Bigl|\int_{|\sin\theta|\leq1/2}e^{i\phi(\theta)}\,d\theta\Bigr|
\lesssim s^{-1/2},\qquad
\int_S^{2S}\Bigl|\int_{|\sin\theta|\leq1/2}e^{i\phi(\theta)}\,d\theta\Bigr|^2ds
\lesssim\int_S^{2S}\frac{ds}{s}=\ln 2.
$$
On the second region, we pair $\theta$ with $-\theta$. Setting $y=2\cos\theta$ and $D=[-\sqrt3,\sqrt3]$ gives
$$
\int_{|\sin\theta|\geq1/2}e^{i\phi(\theta)}\,d\theta
=2\int_{\pi/6}^{5\pi/6}e^{2is\cos\theta}\cos(\ell\theta)\,d\theta
=\int_D e^{isy}\frac{2\cos(\ell\arccos(y/2))}{\sqrt{4-y^2}}\,dy.
$$
Since $4-y^2\geq1$ on $D$, Plancherel's theorem gives
$$
\int_S^{2S}\Bigl|\int_{|\sin\theta|\geq1/2}e^{i\phi(\theta)}\,d\theta\Bigr|^2ds
\leq 2\pi\int_D\frac{4\cos^2(\ell\arccos(y/2))}{4-y^2}\,dy\leq8\pi|D|
$$
uniformly in $\ell$. Combining the two bounds proves \eqref{eq:app-K1-dyadic} and hence (1).

\medskip
\noindent\textbf{(2)} We first deduce \eqref{eq:app-Ka-L1} from \eqref{eq:app-Ka-min}.
Fix $m$ and choose an integer $N\geq0$ with $2^N\leq\left<m\right><2^{N+1}$. Then
$$
\int_1^\infty|\mcaK_a(s,m)|\,ds
=\sum_{q=0}^\infty\int_{2^q}^{2^{q+1}}|\mcaK_a(s,m)|\,ds
\lesssim_a\frac{1}{\left<m\right>}\sum_{q=0}^N 2^q
+\left<m\right>\sum_{q=N+1}^\infty 2^{-q}
\lesssim \frac{2^N}{\left<m\right>}+\frac{\left<m\right>}{2^N}\lesssim1.
$$
The bound on $[0,1]$ follows from $|\mcaK_a(s,m)|\lesssim\|a\|_\infty$.
For negative times, use $\mcaK_a(-s,m)=\overline{\mcaK_{\bar a}(s,-m)}$ and
observe that $\bar a$ satisfies the same cancellation condition.

We now prove \eqref{eq:app-Ka-min}. For $c\in C^\infty(\T^2)$,
integration by parts on $\T^2$ gives
\begin{equation}\label{eq:app-Ka-ibp}
\mcaK_{\partial_j c}(s,m)=im_j \mcaK_c(s,m)+is\mcaK_{c\,\partial_jh}(s,m),
\qquad j=1,2.
\end{equation}

\smallskip
\noindent\textit{Case 1.} $1\leq S\leq\left<m\right>$.
If $m=0$, then $S=1$ and \eqref{eq:app-Ka-dyadic} suffices.
Otherwise, choose $j$ such that
$|m_j|\geq |m|/\sqrt2\geq\left<m\right>/2$. Taking $c=a$ in
\eqref{eq:app-Ka-ibp}, we obtain
$$
\mcaK_a(s,m)=\frac{1}{im_j}\mcaK_{\partial_j a}(s,m)
-\frac{s}{m_j}\mcaK_{a\,\partial_j h}(s,m).
$$
Applying \eqref{eq:app-Ka-dyadic} to both amplitudes yields
$$
\int_S^{2S}|\mcaK_a(s,m)|\,ds
\leq\frac{1}{|m_j|}\int_S^{2S}|\mcaK_{\partial_j a}(s,m)|\,ds
+\frac{2S}{|m_j|}\int_S^{2S}|\mcaK_{a\,\partial_j h}(s,m)|\,ds
\lesssim_a \frac{1+S}{|m_j|}\lesssim\frac{S}{\left<m\right>}.
$$

\smallskip
\noindent\textit{Case 2.} $S\geq\left<m\right>$.
The cancellation hypothesis allows us to write
\begin{equation}\label{eq:app-Ka-factor}
a(\xi)=\sum_{k=1}^2 c_k(\xi)\,\partial_k h(\xi),
\qquad c_1,c_2\in C^\infty(\T^2).
\end{equation}
Indeed, set
$$
b(\xi)=\cos^2(\xi_1/2)\,a(0,\xi_2)+\sin^2(\xi_1/2)\,a(\pi,\xi_2),\qquad
c_1=\frac{a-b}{2\sin\xi_1},\qquad c_2=\frac{b}{2\sin\xi_2}.
$$
By construction, $a-b=0$ when $\sin\xi_1=0$. As $a$ vanishes on $\{0,\pi\}^2$, we also have
$b=0$ when $\sin\xi_2=0$. Since the zeros of sine are simple, both quotients extend smoothly
to $\T^2$. Now \eqref{eq:app-Ka-factor} follows from $\partial_k h=2\sin\xi_k$.

Applying \eqref{eq:app-Ka-ibp} in the $k$-th coordinate with $c=c_k$ gives
$$
\mcaK_a(s,m)=\sum_{k=1}^2\left(
\frac{1}{is}\mcaK_{\partial_k c_k}(s,m)-\frac{m_k}{s}\mcaK_{c_k}(s,m)\right).
$$
Since $|m_k|\leq\left<m\right>$, \eqref{eq:app-Ka-dyadic} now yields
$$
\int_S^{2S}|\mcaK_a(s,m)|\,ds
\leq\frac1S\sum_{k=1}^2\left(
\int_S^{2S}|\mcaK_{\partial_k c_k}(s,m)|\,ds
+|m_k|\int_S^{2S}|\mcaK_{c_k}(s,m)|\,ds\right)
\lesssim_a\frac{\left<m\right>}{S}.
$$
This completes the proof of \eqref{eq:app-Ka-min}.

\medskip
\noindent\textbf{(3)} Since $|\mcaK_a(s,m)|\lesssim\|a\|_\infty$, it suffices to consider $|s|\geq1$.
For $\xi\in\operatorname{supp}a$, we note that
$$
d\leq|h(\xi)-4|=2|\cos\xi_1+\cos\xi_2|
\leq4\max\{|\cos\xi_1|,|\cos\xi_2|\},
$$
and hence $\max\{|\cos\xi_1|,|\cos\xi_2|\}\geq d/4$. Choose
$\gamma\in C^\infty(\T)$ with $0\leq\gamma\leq1$ and
$$
\gamma(\theta)=
\begin{cases}
0,&|\cos\theta|\leq d/8,\\
1,&|\cos\theta|\geq d/4.
\end{cases}
$$
Since $(1-\gamma(\xi_1))(1-\gamma(\xi_2))=0$ on $\operatorname{supp}a$,
we have
$$
a(\xi)=\underbrace{a(\xi)\gamma(\xi_1)}_{a_1(\xi)}
+\underbrace{a(\xi)(1-\gamma(\xi_1))\gamma(\xi_2)}_{a_2(\xi)},
\qquad
\operatorname{supp}a_j\subseteq\{|\cos\xi_j|\geq d/8\},\quad j=1,2.
$$

Expanding $a$ as in \eqref{eq:app-Ka-series} and separating variables, we obtain
$$
\begin{aligned}
\mcaK_{a_1}(s,m)&=e^{-4is}\sum_{k\in\Z^2}\alpha_k
K_{m_1-k_1}^{\gamma}(s)\,K_{m_2-k_2}^{1}(s),\\
\mcaK_{a_2}(s,m)&=e^{-4is}\sum_{k\in\Z^2}\alpha_k
K_{m_1-k_1}^{1-\gamma}(s)\,K_{m_2-k_2}^{\gamma}(s),
\end{aligned}
$$
where
$$
K_\ell^b(s):=\frac{1}{2\pi}\int_{-\pi}^{\pi}
e^{-i\ell\theta+2is\cos\theta}b(\theta)\,d\theta,\qquad K_\ell^1(s)=K_\ell(s).
$$
Taking $m=(\ell,\ell)$ in the product formula from (1) and using the free dispersive estimate \eqref{eq:d1-free}, we obtain
$$
|K_\ell(s)|^2=|\mcaK_1(s,(\ell,\ell))|
=|(e^{is\Delta}\delta_0)(\ell,\ell)|\lesssim |s|^{-2/3},
\qquad\text{so}\quad |K_\ell(s)|\lesssim |s|^{-1/3}.
$$
For $\phi(\theta)=-\ell\theta+2s\cos\theta$, we have
$\phi''(\theta)=-2s\cos\theta$ and $\phi'''(\theta)=2s\sin\theta$.
On $\{|\cos\theta|\geq d/8\}$, which contains $\operatorname{supp}\gamma$, we have $|\phi''|\geq d|s|/4$.
Applying Lemma~\ref{lem:app-vdc} with $k=2$ on each component of this set gives
$$
|K_\ell^\gamma(s)|\lesssim (d|s|)^{-1/2}
\big(\|\gamma\|_\infty+\|\gamma'\|_{L^1(\T)}\big)\lesssim_d |s|^{-1/2}
$$
uniformly in $\ell$. Since $K_\ell^{1-\gamma}=K_\ell-K_\ell^\gamma$ and $|s|\geq1$,
we also have $|K_\ell^{1-\gamma}(s)|\lesssim_d |s|^{-1/3}$.
Substituting these bounds into the two series gives
\begin{equation*}
|\mcaK_a(s,m)|\leq |\mcaK_{a_1}(s,m)|+|\mcaK_{a_2}(s,m)|
\lesssim_d\sum_{k\in\Z^2}|\alpha_k|\,|s|^{-1/2}|s|^{-1/3}
\lesssim_{a,d}|s|^{-5/6}.
\qedhere
\end{equation*}
\end{proof}

\subsection{Estimates for time weights}\label{app:time-weights}

\begin{lemma}\label{lem:time-weights}
{\rm
Let $W_q(t)=q/(q+|t|)^2$ for $q>0$, and let
$q_N(x)=2^{-N}+2^{-N/2}|x|$ for $N\in\Z$ and $x\in\Z^2$.
Then the following statements hold.

\smallskip
\noindent\textbf{(1)} For every $q>0$, $\|W_q\|_{L^1(\R)}=2$.

\smallskip
\noindent\textbf{(2)} For all $p,q>0$ and $t\in\R$,
$$
(W_p*W_q)(t)\lesssim W_{\max\{p,q\}}(t).
$$
\noindent\textbf{(3)} For every $\delta>0$ and $|t|\geq1$,
$$
\sup_{x\in\Z^2}\sum_{2^N<4\delta}W_{q_N(x)}(t)\lesssim |t|^{-1},
$$
with a constant independent of $\delta$.
}
\end{lemma}

\begin{proof}
\textbf{(1)} The substitution $s=t/q$ gives
$$
\int_\R W_q(t)\,dt=2\int_0^\infty\frac{ds}{(1+s)^2}=2.
$$
\noindent\textbf{(2)} By symmetry, we may assume that $p\leq q$. The triangle inequality gives
$$
q+|t|=q+|s+(t-s)|\leq q+|s|+|t-s|\leq(p+|s|)+(q+|t-s|).
$$
Squaring both sides and using $(a+b)^2\leq2(a^2+b^2)$, we obtain
$$
(q+|t|)^2\leq 2\big((p+|s|)^2+(q+|t-s|)^2\big).
$$
Combining this inequality with $p\leq q$, we obtain
$$
\begin{aligned}
W_p(s)W_q(t-s)
&=\frac{pq(q+|t|)^2}{(q+|t|)^2(p+|s|)^2(q+|t-s|)^2}
\leq 2W_q(t)\left(\frac{p}{(p+|s|)^2}+\frac{p}{(q+|t-s|)^2}\right)\\
&\leq 2W_q(t)\left(\frac{p}{(p+|s|)^2}+\frac{q}{(q+|t-s|)^2}\right)\\
&=2W_q(t)\big(W_p(s)+W_q(t-s)\big).
\end{aligned}
$$
Integrating in $s$ and applying (1) gives
$(W_p*W_q)(t)\leq8W_q(t)$, which proves (2).

\smallskip
\noindent\textbf{(3)} Fix $x\in\Z^2$ and write $q_N=q_N(x)$. Since
$$
q_{N+1}=2^{-(N+1)}+2^{-(N+1)/2}|x|
=\frac12\,2^{-N}+\frac1{\sqrt2}\,2^{-N/2}|x|
\leq\frac1{\sqrt2}q_N\leq q_N,
$$
we have
$$
\frac1{|t|+q_{N+1}}-\frac1{|t|+q_N}
=\frac{q_N-q_{N+1}}{(|t|+q_{N+1})(|t|+q_N)}
\geq\frac{(1-2^{-1/2})q_N}{(|t|+q_N)^2}
=(1-2^{-1/2})W_{q_N}(t).
$$
Since $q_N\to0$ as $N\to+\infty$ and $q_N\to\infty$ as $N\to-\infty$, summing the differences gives
$$
\begin{aligned}
\sum_{2^N<4\delta}W_{q_N(x)}(t)
&\leq\sum_{N\in\Z}W_{q_N(x)}(t)
\leq\frac{1}{1-2^{-1/2}}\sum_{N\in\Z}
\left(\frac{1}{|t|+q_{N+1}}-\frac{1}{|t|+q_N}\right)\\
&=\frac{1}{1-2^{-1/2}}
\left(\lim_{N\to+\infty}\frac{1}{|t|+q_{N+1}}
-\lim_{N\to-\infty}\frac{1}{|t|+q_N}\right)\\
&
=\frac{1}{(1-2^{-1/2})|t|}.
\end{aligned}
$$
This bound is independent of $x$ and $\delta$.
\end{proof}

\normalem
\medskip
\noindent\textbf{Acknowledgements.}
The authors were supported in part by the National Natural Science
Foundation of China (NSFC) under grants 12671120 and 12531005. They thank
Professor Avy Soffer for his interest and insightful discussions.



\medskip
\noindent\textbf{Declaration of AI Use.}
The resolvent expansions and weighted $\ell^2$ estimates and their proofs come entirely from our
original manuscript. In proving the $\ell^1\to\ell^\infty$ estimate for
finitely supported potentials, we drew on ideas suggested by ChatGPT. We worked through every step of the argument ourselves and
organized the proof according to our own understanding. After completing
the proof, we continued our discussions with ChatGPT and found a way to
obtain sharp $\ell^1\to\ell^\infty$ estimates for more general decaying
potentials, covering all types of threshold resonance. Owing to the technical complexity of the proofs, we will present these extensions in a separate paper. We take full responsibility for the contents of both the present paper and the forthcoming paper on these extensions.

\end{document}